\documentclass[11pt]{article}

\usepackage{amsmath}
\usepackage{slashed}
\usepackage{amssymb}
\usepackage{amsfonts}
\usepackage{amsthm}
\usepackage{amsxtra}
\usepackage{bm}
\usepackage{array}
\usepackage{mathrsfs}
\usepackage{tikz}
\usepackage{tikz-cd}
\usepackage{stmaryrd}
\usepackage[all,cmtip]{xy}
\usepackage{graphicx}
\usepackage[colorlinks=true, allcolors=blue]{hyperref}
\usepackage[toc,page]{appendix}
\usepackage{packages/quiver}
\usepackage[normalem]{ulem}
\usepackage[dvipsnames]{xcolor}

\usetikzlibrary{arrows.meta}

\usepackage[english]{babel}

\usepackage[letterpaper,top=2cm,bottom=2cm,left=3cm,right=3cm,marginparwidth=1.75cm]{geometry}

\DeclareMathOperator{\textsing}{sing}
\DeclareMathOperator{\textprin}{prin}
\DeclareMathOperator{\textex}{ex}

\newcommand{\SO}{\mathrm{SO}}

\newcommand{\U}{\mathrm{U}}
\newcommand{\SU}{\mathrm{SU}}

\newcommand{\Ker}{\mathrm{Ker}}

\newcommand{\End}{\mathrm{End}}

\newcommand{\Ad}{\mathrm{Ad}}

\newcommand{\R}{\mathbb{R}}

\newcommand{\vol}{\mathrm{vol}}

\newcommand{\sing}{Z_{\textsing}}
\newcommand{\prin}{Z_{\textprin}}
\newcommand{\ex}{Z_{\textex}}
\newcommand{\dsing}{d_{\textsing}}
\newcommand{\st}{\mathrm{St}}

\newcommand{\mb}[1]{\mathbf{#1}}
\newcommand{\bb}[1]{\mathbb{#1}}

\newcommand{\pard}[2]{\frac{\partial #1}{\partial #2}}

\newcommand{\ho}{\left(\frac{d}{dt} -\Delta \right)}
\newcommand{\ddt}[1]{\frac{ d #1}{dt}}
\newcommand{\ip}[2]{\left \langle #1 , #2 \right\rangle}

\newcommand{\ra}{\rightarrow}
\newcommand{\on}[1]{{\operatorname{#1}}}
\newcommand{\ov}[1]{{\overline{#1}}}
\newcommand{\n}{\nabla}
\newcommand{\e}{\epsilon}
\renewcommand{\d}{\delta}
\renewcommand{\t}{\theta}

\newcommand{\blue}[1]{{\color{blue} #1}}

\newcommand{\nw}[1]{\blue{#1}}

\newlength{\wdth}

\theoremstyle{plain}
\newtheorem{theorem}{Theorem}[section]

\theoremstyle{definition}
\newtheorem{definition}[theorem]{Definition}
\newtheorem{example}[theorem]{Example}

\theoremstyle{plain}

\newtheorem{assumption}{Assumption}

\newtheorem{corollary}[theorem]{Corollary}

\newtheorem{lemma}[theorem]{Lemma}

\newtheorem{proposition}[theorem]{Proposition}

\newtheorem{maintheorem}{Main Theorem}

\theoremstyle{remark}

\newtheorem{remark}[theorem]{Remark}

\title{Singularities of Cohomogeneity-One Lagrangian Mean Curvature Flow}
\author{Ben Lambert, Albert Wood}
\date{}

\begin{document}

\maketitle

\begin{abstract}
We characterise singularities of almost-calibrated cohomogeneity-one Lagrangian mean curvature flow in arbitrary Calabi--Yau manifolds with a compact Lie group action, under bounded geometry, area growth and curvature growth assumptions. 

We show that finite-time singularities can only occur along a singular orbit belonging to a discrete family of singular orbits in the moment map level set containing the initial Lagrangian submanifold. Furthermore, we show that after a continuous rescaling centred at the singular space-time point, each local singular space-time component of the flow converges to a unique special Lagrangian singularity model. This model splits as the product of the tangent space of the singular orbit and an explicitly described symmetric Lawlor neck-like special Lagrangian.

Our results apply to flows in a wide range of Calabi--Yau manifolds, including the Stenzel metric and the Gibbons--Hawking Ansatz.
\end{abstract}

\setcounter{tocdepth}{1} 
\tableofcontents

\section{Introduction}

Given a Calabi--Yau manifold $(M^{2n},g,J, \omega, \Omega)$, a \textit{Lagrangian} submanifold is a half-dimensional submanifold on which the K\"ahler form $\omega$ vanishes. By work of Smoczyk \cite{Smoczyk1996}, the class of Lagrangian submanifolds in a Calabi--Yau manifold is preserved by the mean curvature flow: a phenomenon now referred to as \textit{Lagrangian mean curvature flow} (\textit{LMCF} for short). A series of conjectures by Thomas--Yau \cite{Thomas2002a}, Joyce \cite{joyce_conjectures_2015} and Li \cite{li_thomasyau_2025} has posited that under a suitable stability condition, LMCF should converge to a representative volume-minimising \textit{special Lagrangian} submanifold, under the natural \textit{almost-calibrated} condition. Indeed the flow has been successfully employed by Collins--Jacob--Lin \cite{Collins2019} to find special Lagrangian fibrations in log Calabi--Yau manifolds. However, the flow often encounters \textit{singularities}, where the curvature blows up and there is no smooth continuation of the flow. Careful study of these singularities is of key importance to resolving the conjectures.

In this work, we study singularities of \textit{cohomogeneity-one} flows. Precisely, if $M^{2n}$ is equipped with an action of a compact connected Lie group $G$, we consider Lagrangians which are invariant under the $G$-action with generically $(n-1)$-dimensional orbits. Under additional assumptions on the asymptotic geometry, our main results roughly state:

\begin{center}
    \emph{An almost-calibrated cohomogeneity-one $G$--invariant LMCF $L_t$ can only form singularities along one of a certain discrete set of singular orbits of the group action, which are determined by the initial condition $L_0$. Furthermore, a continuous rescaling of the flow converges to a special Lagrangian $\Lambda$, which splits as $\Lambda = \mathcal{T} \times \check\Lambda$ with $\mathcal{T}$ the tangent space of the orbit and $\check\Lambda$ an explicitly described symmetric special Lagrangian model. The blowup model $\Lambda$ is uniquely determined by the geometry of the group action at the singular orbit.}
\end{center}

For the precise statements, see Main Theorems \ref{thm-main}, \ref{thm-maintypei} and \ref{thm-maintypeii}.

Key developments on the structure of singularities for general LMCF were initiated by Wang \cite{Wang2001} and Neves \cite{neves_singularities_2010,Neves2007, Neves2010b}. Singularity models for LMCF have since been studied in work of the second author \cite{wood_singularities_2024}, the first author, Lotay and Schulze \cite{LambertLotaySchulze}, Lotay--Schulze--Székelyhidi \cite{LotaySchulzeSzekelyhidi1, LotaySchulzeSzekelyhidi2} and Székelyhidi \cite{Szekelyhidi}.

\paragraph{Cohomogeneity-one Lagrangian mean curvature flow.} Cohomogeneity-one LMCF has been studied before in more specific contexts, to provide examples of LMCF behaviour and evidence for the Thomas--Yau conjecture.  Lotay--Oliveira \cite{Lotay2020, Lotay2023} study $S^1$-invariant LMCF in the \textit{Gibbons-Hawking Ansatz}: a general Calabi--Yau 4-manifold with a hyper-K\"ahler $S^1$ action. In this context, they are able to show that singularities may only occur at the discrete singular points of the $S^1$ action, and the singularities are modelled on the $S^1$-invariant Lawlor neck in $\mathbb{C}^2$. In the work of Madnick and the second author \cite{Wood2022}, cohomogeneity-one flows in $\mathbb{C}^n$ with respect to a linear action of $G \leq \SU(n)$ were considered, under the additional restriction that the flow lies in the zero level set of the canonical moment map $\mu:\mathbb{C}^n \to \mathfrak{g}^*$. In that work, it was shown that any singularity must occur at the origin, and the singularity is modelled on an explicit $G$-invariant special Lagrangian. 

Our work may be seen as an extension of the LMCF singularity analysis of these examples to any cohomogeneity-one $G$-invariant LMCF in a general $G$-invariant Calabi--Yau manifold of arbitrary dimension. In particular our Main Theorems \ref{thm-main}, \ref{thm-maintypei} and \ref{thm-maintypeii} recover \cite[Theorem 1.1 a)]{Lotay2023} and \cite[Theorem 1.2]{Wood2022}.

In \cite{Lotay2020, Lotay2023, Wood2022}, the singularities of the group action were \textit{isolated points}. Furthermore, the geometry of the ambient Calabi--Yau manifold and of the group action were known explicitly, allowing direct study of a low-dimensional PDE describing a reduced flow. The challenge in generalising these results is in working with general group actions on a general Calabi-Yau manifold, where the geometry near the singular orbits is not known explicitly. In particular, singular orbits of a group action need not be isolated in general, as they are in the case of the Gibbons--Hawking Ansatz.

To overcome these difficulties, we work with Hamiltonian group actions $G \circlearrowright M$ which admit a \textit{moment map} $\mu:M \to \mathfrak{g}^*$ (see Section \ref{sec-momentmap} for a definition), and use the important fact that if $(L_t)_{t\in[0,T)}$ is a $G$-invariant LMCF, there exists $\xi \in \mathfrak{g}^*$ for which $L_t \subset \mu^{-1}(\xi)$. By studying the geometry of this level set in the case that $L$ is cohomogeneity-one, we prove that the singular orbits of the $G$-action on $\mu^{-1}(\xi)$ form a discrete set, in analogy with the examples above. We then prove that the second fundamental form of $L_t$ is bounded away from this set, so a singularity must occur at one of these singular orbits.

To understand the geometry of the flow as it forms a singularity at a singular orbit $\mathcal{O}$, we must understand the local geometry of the group action near $\mathcal{O}$. For this, we utilise an \textit{equivariant symplectic slice theorem}, which equivariantly identifies a neighbourhood of $z \in \mathcal{O}$ with a neighbourhood of the origin in $\mathbb{C}^n$ equipped with an action of an affine group $A := G_z \ltimes T_z\mathcal{O} \leq \SU(n)\ltimes \mathbb{C}^n$ (see Section \ref{sec-symplecticslice} for details). Using this local model and estimating our metric by the flat metric on $\mathbb{C}^n$, we can prove similar results to those of \cite{Wood2022} in $\mathbb{C}^n$.

Other important prior work on singularities and singularity models of equivariant LMCF includes that of Groh--Schwarz--Smoczyk--Zehmisch \cite{Groh2006}, Anciaux, Castro and Romon \cite{Anciaux2006, AnciauxCastroRomon2006, AnciauxRomon2009}, Konno \cite{Konno2017}, Savas-Halilaj--Smoczyk \cite{Savas-Halilaj2018}, Viana \cite{Viana2021} and Evans \cite{Evans2022}.

\paragraph{Statements of the Main Theorems.} We now state our main theorems precisely. Let $(M, g, J, \omega, \Omega)$ be a Calabi-Yau manifold, and consider a Hamiltonian group action of a compact, connected Lie group $G$ on $M$ with moment map $\mu:M \to \mathfrak{g}^*$ which preserves the Calabi--Yau structure (see Section \ref{sec:GrpAct} for information on group actions). Let $L \subset M$ be a smooth, embedded, connected, almost-calibrated cohomogeneity-one $G$-invariant Lagrangian submanifold, and consider the mean curvature flow $F : L \times [0,T) \to M$ starting at $L$. 

In order to apply monotonicity techniques in our proofs, we will work under the following geometric assumptions on our ambient manifold $M$ and mean curvature flow $L_t := F_t(L)$:
\begin{assumption}\label{ass-1} The following holds for our CY manifold $(M,g,J,\omega,\Omega)$ and flow $(L_t)_{t\in[0,T)}$:
    \begin{enumerate}
        \item $(M,g)$ has bounded geometry in the sense of Definition \ref{def-boundedgeometry},
        \item $L_t$ has bounded area ratios, in the sense of Definition \ref{def-boundedarearatios},
        \item $L_t$ has polynomial mean curvature growth, in the sense of Definition \ref{def-polynomialmcgrowth}.
    \end{enumerate}
\end{assumption}

By standard results (see Section \ref{sec-momentmap} for details), the flow $L_t$ lies in a connected component $Z$ of a moment map level set $\mu^{-1}(\xi)$ at a value $\xi$ fixed by the coadjoint action of $G$ on $\mathfrak{g}^*$; this level set is preserved by the $G$-action. The structure theory of Section \ref{sec-structure} implies that $Z$ splits as a disjoint union $Z = Z_{\textsing} \cup Z_{\textprin} \cup Z_{\text{ex}}$, where:
\begin{itemize}
        \item $\prin$ is an $(n+1)$-dimensional submanifold, is open, connected and dense in $Z$, and is foliated by $(n-1)$-dimensional principal orbits,
        \item  $\sing, \ex$ are collections of isolated singular and exceptional orbits respectively.
    \end{itemize}
$L$ itself may be divided into principal, singular and exceptional orbits; by cohomogeneity-one theory it has at most two singular or exceptional orbits. We denote the union of the set of principal orbits of $L$ by $L_{\textprin}$.

Our first theorem concerns embeddedness and the location of singularities for the flow.

\begin{maintheorem}[Location of Singularities] \label{thm-main}
Let $(M, g, J, \omega, \Omega)$ be a Calabi--Yau manifold equipped with a Hamiltonian action of a compact, connected Lie group $G$ preserving the Calabi--Yau structure. Let $F_t: L \times [0,T) \to M$ be a smooth mean curvature flow starting at a smooth, embedded, connected, almost-calibrated cohomogeneity-one Lagrangian submanifold $L$, and $Z$ the connected component of the level set $\mu^{-1}(\xi)$ for which $L \subset Z$, as above. Suppose that Assumption \ref{ass-1} holds, and that $F_t$ remains embedded outside of a compact set. Then:
\begin{enumerate}
    \item $F_t$ remains a $G$-equivariant embedding with image in $Z$ for all $t \in [0,T)$. For all $t \in [0,T)$, for $p \in L_{\textprin}$ we have $F_t(p) \in \prin$, and for $q \in L \setminus L_{\textprin}$ we have $F_t(q) = F_0(q) \in Z \setminus \prin$.
    \item $F_t$ forms a finite-time singularity at $(z,T)$ if and only if $z\in \sing$ and there exists $p \in L_{\textprin}$ such that the curve $F_t(p)$ reaches $z$ at time $T$. In this case, the singularity forms along the entire orbit $\mathcal{O}_z$ of $z$. 
    \item If $p \in L_{\textprin}$, then $F_t(p)$ cannot reach any exceptional orbit in finite time, i.e. there is no sequence of times $t_i \in [0,T)$ with $t_i \to t_\infty < \infty$ for which $F_{t_i}(p)\to w \in \ex$.
\end{enumerate}
\end{maintheorem}

\begin{remark}
Taking a quotient by $G$, the level set $Z$ becomes a 2 dimensional orbifold $Q := Z/G$ whose orbifold points $Q_{\text{orb}} = Q_{\textsing} \cup Q_{\textex} \subset Q$ correspond to the isolated singular and exceptional orbits in $Z$, and the Lagrangian mean curvature flow $(L_t)_{t\in [0,T)}$ becomes a one-parameter family of complete curves in $Q$ with boundary in $Q_{\text{orb}}$. Our Main Theorem \ref{thm-main} then says that the boundary of the curve remains fixed, that a finite-time flow singularity occurs precisely when the interior of the curve reaches $Q_{\textsing}$, and that the curve cannot reach $Q_{\textex}$ in finite time. This general picture should be compared with the particular case of the Gibbons-Hawking ansatz, as studied in the work of Lotay--Oliveira \cite{Lotay2020, Lotay2023}.
\end{remark}

\begin{remark}\label{rem-thm-main}
Our proof of Theorem \ref{thm-main} shows more -- if a singularity occurs at $(z,T)$ it must be that in a local spacetime neighbourhood, a local connected component of the flow reaches $(z,T)$ for the first time at time $T$. In particular, a singularity cannot form within a local connected component that contains $z$ at some time $t < T$. 
\end{remark}

\begin{remark} In our setting (unlike in many high-codimension flows) the assumption that embeddedness is preserved is a reasonable one. In Proposition \ref{prop:PreservationOfEmbeddedness} below we show that embeddedness is preserved in any compact cohomogeneity-one LMCF, and also in reasonable non-compact settings such as in asymptotically flat Calabi--Yau manifolds where the initial data is asymptotic to an embedded special Lagrangian cone.
\end{remark}

We now describe precisely the geometry of the singularity of the flow at the spacetime point $(z,T)$. To state our theorems precisely, we first give some facts about the induced affine action on the tangent space (see Section \ref{sec-structure} for details). Assume that the flow $F_t$ forms a singularity at the spacetime point $(z,T)$. At the singular point $z \in Z_{sing}$, the orbit $\mathcal{O}_z$ of $z$ is isotropic, and so the tangent space $T_z M$ admits an orthogonal decomposition as follows:
\begin{equation}\label{eq-introtangentspacedecomposition}
    T_zM = \mathcal{T} \oplus W \oplus V, \quad \mathcal{T} = T_z \mathcal{O}_z, \,\, W = J\mathcal{T},\,\, V = (\mathcal{T} \oplus J\mathcal{T})^\perp.
\end{equation}
This decomposition is invariant under the action of the stabiliser $G_z$ of $z$, so in particular $G_z$ acts on the complex subspace $V \subseteq T_z M$. This action is Hamiltonian with standard moment map $\mu_V: V \to \mathfrak{g}_z^*$ (see \eqref{eq-standardmomentmap}). This naturally extends to an \textit{affine action} of $A := G_z \ltimes \mathcal{T}$ on $T_z M$, where the linear space $\mathcal{T}$ acts by translations; this is also Hamiltonian with moment map $\mu_A: T_z M \to \mathfrak{a}^*$ (see \eqref{eq-affinemomentmap}). The level set $\mu^{-1}_A(0) = \mathcal{T} \times \mu_V^{-1}(0)$ is important to us as it describes the tangent cone of $Z \subset \mu^{-1}(\xi)$ at the point $z$; the blowup models of our flow at $z$ are therefore naturally subsets of $\mu_A^{-1}(0) \subset T_z M$, and indeed they inherit the product structure from $\mu_A^{-1}(0)$.

We now define our blowup models $\Sigma_{l,\overline\theta}$, $\Lambda_{l,\overline\theta} \subset \mu^{-1}_A(0) \subset T_z M$. As with the flow they are cohomogeneity-one, but now with respect to the affine action of $A$ on $T_z M$. In the case where $\mathcal{T}$ is trivial and $G = \SO(n)$ acting on $\mathbb{C}^n$, they are the famous \textit{Lawlor necks} of \cite{Lawlor1989}.

\begin{proposition}[Lawlor neck-like special Lagrangians in $T_z M$]\label{prop-splagsinTzM}
    Assume we are in the setting of Main Theorem \ref{thm-main}, let $z \in \sing$, consider the decomposition $T_z M = \mathcal{T} \oplus W \oplus V$ of \eqref{eq-introtangentspacedecomposition}, and let $v \in \mu^{-1}_V(0) \setminus \{0\} \subset V$. Define $P_v$ to be the complex line through $v$, which we identify with $\mathbb{C}$. Let $k \in \mathbb{Z}$ be the complex dimension of $V$.
    
    For $l \in\mathbb{Z}$ and $\overline\theta \in \mathbb{R}$, set
    \begin{align}
            \widetilde c_{l, \overline\theta}&:[0, \infty) \to \bb{C}, \quad \widetilde c_{l,\overline\theta}(r) := re^{i\left( \frac{\overline\theta}{k} + \frac{l\pi}{k}\right)},\label{eq-rayprofile} \\
            \widetilde l_{l, \overline\theta}&:\left( -\frac{\pi}{2k}, \frac{\pi}{2k}\right) \to \bb{C}, \quad \widetilde l_{l, \overline\theta}(\alpha) := \frac{1}{\sqrt[k]{\cos(k\alpha)}}e^{i\left( \alpha + \frac{\overline\theta}{k} - \frac{\pi}{2k} + \frac{l\pi}{k} \right)}.\label{eq-lawlorprofile}
    \end{align}
    Then we define 
    \begin{itemize}
        \item a Lagrangian cone $\Sigma_{l,\overline\theta}\subset\mu^{-1}_A(0)$ with Lagrangian angle $\overline\theta$, given by 
        \[\Sigma_{l,\overline\theta} \, = \mathcal{T} \times \check \Sigma_{l, \overline\theta} \, = \,  \mathcal{T} \times (G_z \cdot \widetilde c_{l, \overline\theta}) = A \cdot \widetilde c_{l,\overline\theta},\]        
        \item a smooth special Lagrangian $\Lambda_{l,\overline\theta}\subset\mu^{-1}_A(0)$ with Lagrangian angle $\overline\theta$, given by 
        \[\Lambda_{l,\overline\theta} \, = \, \mathcal{T} \times \check \Lambda_{l, \overline\theta} \, = \,  \mathcal{T} \times (G_z \cdot \widetilde l_{l, \overline\theta})= A \cdot \widetilde l_{l,\overline\theta}.\]
    \end{itemize}
    Up to scaling, a complete connected $A$-equivariant special Lagrangian in $\mu^{-1}_A(0)$ must be one of the above.
\end{proposition}

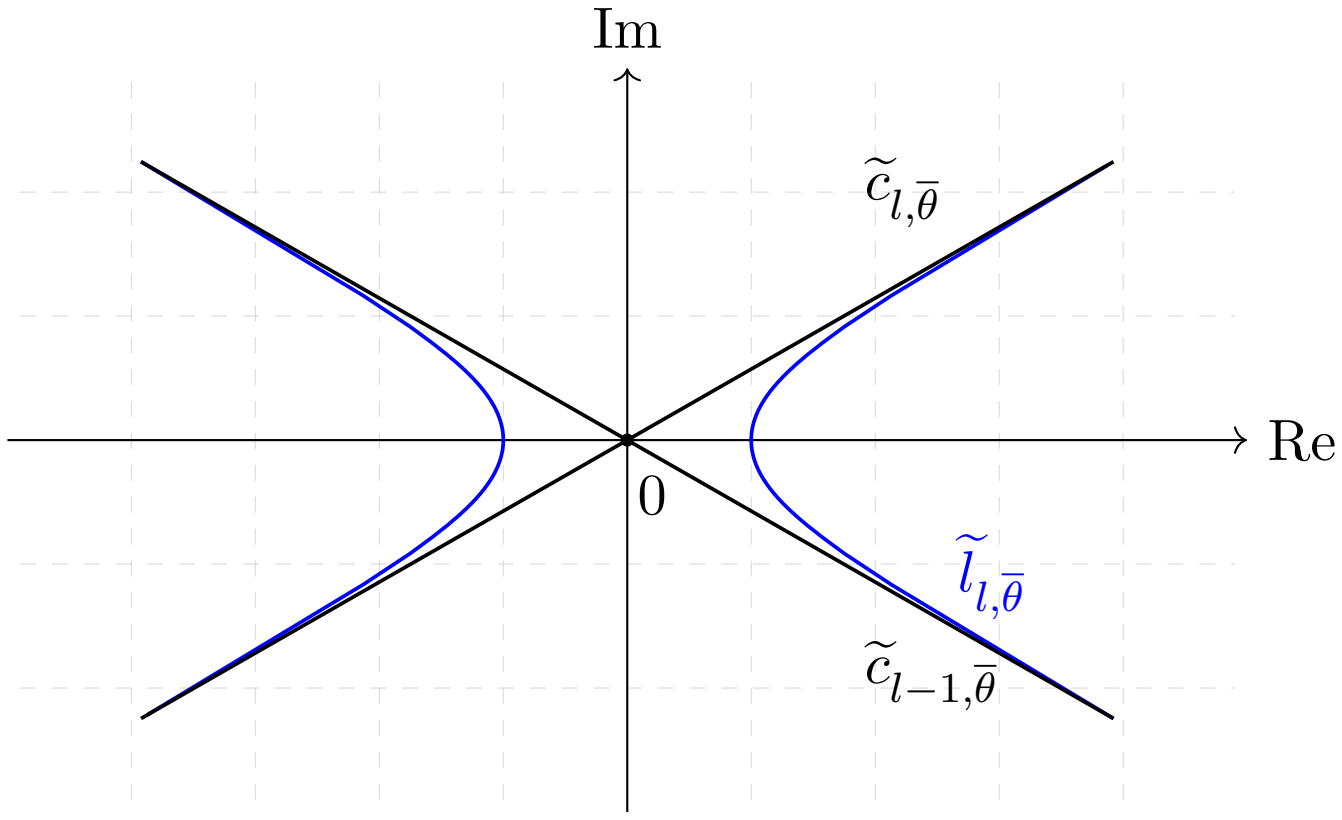
\begin{figure}[h]
\centering
\begin{tikzpicture}[
  profilelawlor/.style={
    draw=blue,
    line width=0.7pt
  },
  profileray/.style={
    draw=black,
    line width=0.7pt
  }
]

\def\profcurvex#1#2{
    cos(deg(#1))/(cos(deg(#2*#1))^(1/#2))
}
\def\profcurvey#1#2{
    sin(deg(#1))/(cos(deg(#2*#1))^(1/#2))
}

\begin{scope}[shift={(0,0)},scale=.82]

%Draw axes
\draw[help lines, color=gray!30, dashed] (-4.9,-2.9) grid (4.9,2.9);
\draw[->] (-5,0)--(5,0) node[right]{$\text{Re}$};
\draw[->] (0,-3)--(0,3) node[above]{$\text{Im}$};

%Draw profile curves
  \foreach \sgn in {-1,1}{
    \draw[profilelawlor]
      plot[
        domain=-0.52:0.52,
        samples=55,
        variable=\alp
      ]({\sgn*\profcurvex{\alp}{3}
        },
         {\sgn*\profcurvey{\alp}{3}
         });
    \draw[profileray]
    (0,0)--({\sgn*\profcurvex{0.52}{3}
        },
         {\sgn*\profcurvey{0.52}{3}
         })
    (0,0)--({\sgn*\profcurvex{-0.52}{3}
        },
         {\sgn*\profcurvey{-0.52}{3}
         });
    }

  \fill (0,0) circle[radius=1.5pt];
  \node[below=3pt] at (0.2,0) {$0$};
  \node[right, blue] at (2.5,-1.1) {$\widetilde l_{l, \overline\theta}$};
  \node[right, black] at (1.75,-1.9) {$\widetilde c_{l-1, \overline\theta}$};
  \node[right, black] at (1.75,2) {$\widetilde c_{l, \overline\theta}$};

\end{scope}
    
\end{tikzpicture}
\caption{The profile curves $\widetilde l_{l, \overline\theta}$ and $\widetilde c_{l-1, \overline\theta}\cup \widetilde c_{l, \overline\theta}$ in $\mathbb{C}$ of the Lawlor neck-like special Lagrangian $\Lambda_{l, \overline\theta}$ and its asymptotic cone $\Sigma_{l, \overline\theta}\cup \Sigma_{l-1, \overline\theta}$ respectively, in the particular case $k=3$, $l=0$, $\overline\theta = \frac{\pi}{2}$.}
\end{figure}

\begin{remark}
    For the Lagrangian angle of these special Lagrangians to be given by $\overline\theta$, the identification of $P_v$ with $\mathbb{C}$ must be chosen correctly, as in \cite{Wood2022}.
\end{remark}

Note that for different values of $l, \overline \theta$, the models are related to each other by multiplication with unit complex scalars:
\[\check\Sigma_{l,\overline\theta} = e^{\tfrac{i\pi}{k}}\check\Sigma_{l-1,\overline\theta},\quad  \check\Lambda_{l,\overline\theta} = e^{\tfrac{i\pi}{k}}\check\Lambda_{l-1,\overline\theta}.\]

We now state our results on blowup analysis of the singularity. Firstly, the Type I blowup (also known as the tangent flow) is unique and is a union of special Lagrangian cones of the form $\Sigma_{l-1, \overline\theta} \cup \Sigma_{l, \overline\theta}$.

\begin{maintheorem}[Type I Blowups]\label{thm-maintypei}
    Assume we are in the setting of Main Theorem \ref{thm-main}. Assume $L_t$ forms a singularity at $(z,T)$. 

    Then if $z \not\in L_0$, there exist a finite number of pairs $(l_j, 
    \overline\theta_j)_{j=1}^J$ (which need not be distinct) such that any sequence of Type I rescalings of $L_t$ at $(z,T)$ converges locally away from $\mathcal{T}$ in the smooth sheeted sense to 
    \[ \sum_{j=1}^J \left( \Sigma_{l_j-1, \overline\theta_j} \cup \Sigma_{l_{j}, \overline\theta_j} \right). \]
    If instead $z \in L_0$, then there exist pairs $(l_j, \overline\theta_j)_{j=1}^J$ and a pair $(l_*, \overline\theta_*)$ so that the above convergence is instead to
    \[ \Sigma_{l_*, \overline\theta_*} + \sum_{j=1}^J \left( \Sigma_{l_j-1, \overline\theta_j} \cup \Sigma_{l_{j}, \overline\theta_j} \right).\]
    In this case, the components $\Sigma_{l, \overline\theta}$ in the blowup are simply Lagrangian $n$-planes.
\end{maintheorem}
Note that in this theorem, the sum is meant in the sense of rectifiable varifolds, and so the limiting blowup may have components of non-unit multiplicity. For precise definitions of Type I rescalings and sheeted convergence, see Appendix \ref{app-blowups}.

\begin{remark}
    When constructing a Type I blowup, usually one extracts a subsequence of a rescaling sequence, and such limits are not known to be unique in general. In our work, we are able to prove that any rescaling sequence corresponding to a sequence of scaling factors $\lambda_i \to \infty$ converges to the same limiting Lagrangian cone. 
\end{remark}

Finally, focusing on a connected component of the flow near $z$, we perform a continuous rescaling in time and find that the singularity is modelled on the special Lagrangian $\Lambda_{l, \overline\theta}$.

\begin{maintheorem}[Model of the High Curvature Region]\label{thm-maintypeii}
Assume we are in the setting of {Main} Theorem \ref{thm-main}. Assume $L_t$ forms a singularity at $(z,T)$. 

Then there exists a neighbourhood $U$ of $z$ and $t_0 \in [0,T)$ such that the spacetime set $\bigcup_{t \in [t_0, T)} (L_t \cap U)\times \{t\}$ consists of finitely many connected components which are connected on time slices. Furthermore, given one such component $\Gamma$ which forms a singularity at $(z,T)$, and defining $\zeta(t): [t_0,T) \to \mathbb{R}_{\geq 0}$ to be the ambient distance of $\Gamma_t$ to $z$, we have locally smooth graphical convergence 
\begin{equation}\label{eq-introrescaling}
    \zeta(t)^{-1}\cdot \exp_z^{-1}(G_z \cdot \Gamma_t) \to_{t \to T} \Lambda_{l, \overline\theta}
\end{equation}
for some $l\in \mathbb{Z}$, $\overline\theta \in \mathbb{R}$.
\end{maintheorem}

\begin{remark}\label{rem-disconnectedstab}
    In the case where $G_z$ is connected, one may remove the $G_z$ in equation \eqref{eq-introrescaling}. If instead $G_z$ is disconnected, the connected component $\Gamma$ will not be invariant under $G_z$, and removing the $G_z$ from Equation \ref{eq-introrescaling} would produce instead a connected component of $\Lambda_{l, \overline\theta}$ invariant under the connected component of the identity $A^\circ$ in $A = G_z \ltimes \mathcal{T}$.
\end{remark}

Finally, we make some remarks on Assumption \ref{ass-1}. The first point of Assumption \ref{ass-1} is a very reasonable assumption on the ambient manifold. The second assumption follows from $L_0$ having bounded area ratios in reasonable circumstances, such as in the compact case or in the non-compact case with suitable asymptotic behaviour.  The third assumption may be seen to follow from mild conditions on the asymptotics of the moment map and orbits: Indeed, if we alternatively assume that
 \begin{itemize}
 \item $L_0$ has polynomial volume growth, 
 \item the second fundamental form of the $G$-orbits have at most polynomial blow-up,
\item the second fundamental form of $\mu^{-1}(\xi)$ has at most polynomial blow-up,
 \end{itemize}
then Assumption \ref{ass-1} part 3 is satisfied on $L_t$ for all time that the flow exists. This follows from our curvature estimates on $L_t$ in Proposition \ref{prop:CurvatureEstimate}, which still hold locally far from singularities. 

\paragraph{Structure of the paper.}
In Section \ref{sec-structure} we investigate the geometry of $Z$ and the orbits contained in $Z$. In particular, we use the equivariant symplectic slice theorem (see Theorem \ref{thm-symplecticslice} for the form used here) to understand the structure of level sets of the moment map in the neighbourhood of an orbit. This allows us to extract geometric estimates on the second fundamental forms of $Z$ and the orbits of the action within $Z$ in terms of the distance to a non-principal orbit. 

In Section \ref{sec-cohomone} we investigate almost calibrated cohomogeneity-one Lagrangians. The assumption of cohomogeneity-one implies that the second fundamental form of the Lagrangian simplifies into terms involving the mean curvature, and the second fundamental forms of $Z$ and its orbits. 

In Section \ref{sec-estimates}, by putting these properties together, we obtain a partial compactness result for the flow, in the form of curvature estimates dependent on the distance to singular orbits in $Z$. This shows that singularities can only occur at singular orbits.

In Section \ref{sec-proofs} we undertake a full analysis of singularities. First we are able to obtain a version of Neves' Theorem A \cite{Neves2007} in this non-flat cohomogeneity-one setting. We then complete the proof of Theorem \ref{thm-main}. We then turn our attention to space-time connected components of the flow. Our version of Neves \cite{Neves2007}, Theorem \ref{thm-theoremB}, indicates that connected components converge to specific special Lagrangian cones, and Proposition \ref{prop-splagsinTzM} indicates that there is (up to scaling) only one special Lagrangian with the same symmetries that is asymptotic to that cone. Putting these facts together, along with a careful rescaling argument, we obtain uniqueness of Type II blowup models, as stated in Theorem \ref{thm:TypeIIuniqueness}.

In Section \ref{sec:examples}, we observe that our results apply to a wide range of manifolds. In Section \ref{sec-linear}, we recover \cite[Theorem 1.2]{Wood2022} on singularities of cohomogeneity-one LMCF in flat Euclidean space, and extend it to cases where the Lagrangian lies in non-zero level sets of the moment map. In Section \ref{sec-GH} we consider the Gibbons--Hawking Ansatz, and recover \cite[Theorem 1.1 a)]{Lotay2023} of Lotay--Oliveira. Finally, in Section \ref{sec-Stenzel}, we apply our results in a novel setting of general dimension - the Stenzel metric and (in odd dimensions) its $\mathbb{Z}_2$ quotient. In each setting we describe where a singularity of cohomogeneity-one Lagrangian mean curvature flow may occur and describe the geometry of the singularity.

We include several useful appendices: Appendix \ref{app-affine} on affine actions and affine invariant Lagrangians, Appendix \ref{app-comparison} on comparison results in Riemannian geometry, Appendix \ref{app-monotonicity} on the Huisken monotonicity formula in a general Riemannian manifold and consequences, and Appendix \ref{app-blowups} on the definition of Type I blowups in mean curvature flow.

\paragraph{Acknowledgements.} We thank Jason Lotay, Chung-Jun Tsai, Wei-Bo Su and Jesse Madnick, whose interest and conversations were invaluable for the development of the ideas in this manuscript. The second author was partially supported by research grants from the Research Grants Council of the Hong Kong Special Administrative Region, China [Project No.: CUHK 14304121, CUHK 14305122 and CUHK 14307123].

\paragraph{AI statement.} No AI was used in the development or writing of this work.

\section{Preliminaries}

\subsection{Group Actions on Manifolds} \label{sec:GrpAct}

\indent \indent Let $G$ be a smooth, compact Lie group, with Lie algebra $\mathfrak{g} := T_e(G)$, and let $M$ be a smooth, connected manifold equipped with a smooth left $G$-action denoted by $\cdot$. We will often denote the left multiplication by $x \in G$, whether on $G$ or $M$, by $L_x$. For each point $z \in M$, denote by $\mathcal{O}_z \subset M$ the $G$-orbit of $z$, and $G_z \leq G$ the stabiliser subgroup. Since $G$ is compact, $G_z \leq G$ is a closed Lie subgroup, and $\mathcal{O}_z \subset M$ is a compact embedded submanifold diffeomorphic to $G/G_z$. 

For each point $z \in M$, and $X \in \mathfrak{g}$, we define the \textit{infinitesimal action}:
\begin{align*}
\rho_z \colon \mathfrak{g} \to T_zM, \quad \rho_z(X)\, := \, \frac{d}{dt}\bigg|_{t = 0} \exp (-tX) \cdot z.
\end{align*}
The image of $\rho_z$ is the tangent space to the orbit of $z$, and the kernel of $\rho_z$ is the Lie algebra of the stabiliser:
\begin{align*}
    \text{Im}(\rho_z) & = T_z\mathcal{O}_z,  \quad\quad \Ker(\rho_z)  = \mathfrak{g}_z = \text{Lie}(G_z).
\end{align*}
Varying the point $z\in M$ yields a map
$\rho \colon \mathfrak{g} \to \Gamma(TM)$, which is both $G$-equivariant and (by our sign convention) a Lie algebra homomorphism:
	\begin{align*}
	\rho(\text{Ad}_x(X)) & = (L_x)_*\rho(X), \quad \rho([X,Y]) = [\rho(X),\rho(Y)]. 
	\end{align*}
Temporarily denoting the group action by $\alpha:G \times M \to M$, the derivative of the action can be written in terms of $\rho$:
\begin{equation}\label{eq-derivativeofaction}
    d\alpha_{(x,z)}(X, V) \, = \, (L_x)_*\left(-\rho_z((L_{x^{-1}})_* X) + V\right)
\end{equation}

\indent Two stabiliser groups $G_z$ and $G_w$ are said to have the same \textit{isotropy type} if they are conjugate in $G$. For a stabiliser group $H$, we let $(H)$ denote its conjugacy class in $G$, and we write $(H) \leq (K)$ if $H$ is conjugate to a subgroup of $K$. Similarly, two $G$-orbits $\mathcal{O}_z$ and $\mathcal{O}_w$ are said to have the same \textit{orbit type} if $(G_z) = (G_w)$.

For any isotropy type $(H)$, we let $M_{(H)} \subset M$ denote the union of $G$-orbits in $M$ with isotropy type $(H)$.  The projection $M_{(H)} \to M_{(H)}/G$ is a fiber bundle with fiber $G/H$. Finally, a $G$-invariant submanifold $L \subset M$ is \textit{type $(H)$} if $L \subset M_{(H)}$, i.e. if all orbit types are the same in $L$. This condition ensures that the quotient $L/G$ is a smooth manifold.

By the principal orbit theorem, there exists an isotropy type $(H_{prin})$ known as the \textit{principal type} for which $M_{(H_{prin})}$ is open and dense in $M$; the corresponding orbits are known as \textit{principal orbits}. Orbits of a different type but the same dimension as those of principal type are known as \textit{exceptional orbits}, and those of lower dimension are known as \textit{singular orbits}. If the principal orbits are codimension one in $M$, then $M$ is said to be \textit{cohomogeneity-one}. The following proposition summarises the key properties of cohomogeneity-one manifolds:

\begin{proposition}\label{prop-cohomone}
    Let $G$ be a smooth, compact Lie group acting on a smooth, connected manifold $M$ with cohomogeneity one. Then, denoting the quotient map by $\pi: M \to M/G$ and the principal isotropy type by $(H)$:

    \begin{itemize}
        \item[a)] The quotient $M/G$ is a one-dimensional manifold, possibly with boundary.
        \item[b)] If $a \in M/G$, then the preimage $\pi^{-1}(a)$ is a principal orbit if $a \in \mathrm{int}(M/G)$ and a non-principal orbit if $a \in \partial (M/G)$.
        \item[c)] If $z \in M$ with $\pi(z) \in \partial (M/G)$, then the homogeneous space $G_z/H$ is a sphere.
    \end{itemize}
\end{proposition}

\subsection{Kähler and Calabi--Yau Manifolds, and Lagrangian Submanifolds}

\indent \indent Consider a Hermitian vector space $(V, g_V, J_V, \omega_V)$ of real dimension $2k$ for $k \geq 1$, where $g_V$ is a positive-definite inner product, $J_V \in \End(V)$ is a complex structure, and $\omega_V \in \Lambda^2(V^*)$ is the non-degenerate $2$-form given by $\omega_V(\mb{X},\mb{Y}) = g_V( J_V\mb{X}, \mb{Y})$ for $\mb{X},\mb{Y} \in V$. Then a subspace $W \subset V$ is called \textit{isotropic} if $JW \subset W^\perp$, \textit{coisotropic} if $JW \supset W^\perp$, and \textit{Lagrangian} if $W$ is both isotropic and coisotropic. Note that $W$ is Lagrangian if and only if $\omega_V|_W = 0$ and $\dim_\R(W) = k$.

A $(k,0)$-form $\Omega_V \in \Lambda^{k,0}(V^*)$ is said to be a \textit{complex volume form} on $V$ if
\begin{equation}
    \textstyle \frac{1}{k!}(\omega_V)^k = (-1)^{k(k-1)/2}\left(\frac{i}{2}\right)^k\,\Omega_V \wedge \overline{\Omega}_V.\label{eq-complexvolumeform}
\end{equation}
We note that complex volume forms are unique up to multiplication by a unit complex scalar. Given such an $\Omega_V$, it follows that for an oriented Lagrangian subspace $W \subset V$ there exists $\theta_W \in \mathbb{R}$ such that
\begin{equation}
    \Omega_V|_W = e^{i\theta_W}\,\text{vol}_W, \label{eq-lagangle}
\end{equation}
where $\text{vol}_W$ is a unit volume form for $W$.  The angle $\theta \in \mathbb{R}$ is called a \textit{Lagrangian angle} of $W$.

Now consider a Kähler manifold $(M^{2n}, g, J, \omega)$, with Levi-Civita connection $\overline \nabla$. On any immersed submanifold we denote the connection induced by $\ov{\n}$ by $\n$. 
An immersed submanifold $F:L \to M$ is \textit{Lagrangian} (resp., \textit{isotropic}, \textit{coisotropic}) if for each $z \in L$, the subspace $F_*(T_z L) \subseteq T_{F(z)}M$ is Lagrangian (resp., isotropic, coisotropic). If $F: L \to M$ is Lagrangian, then $J: TL \rightarrow T^\perp L$ is a bundle isometry. The mean curvature $\mb{H} \in \Gamma(T^\perp L)$ may then be represented by a 1-form:
\begin{equation}
    \alpha \in \Gamma(T^*L), \quad \alpha(\mb{X}) := g( \mb{H}, J\mb{X}) \,\, \text{ for }\mb{X}\in TL\label{def-alpha},
\end{equation}
and the second fundamental form by a fully symmetric 3-tensor:
\begin{equation}\label{eq-symmetricsff}
    h \in \text{Sym}^3(T^*L), \quad h(\mb X, \mb Y, \mb Z) \, := \, g(A(\mb X, \mb Y),\, J\mb Z) \, = \,  g( \overline\nabla_{\mb X} \mb Y,\, J\mb Z) \,\, \text{ for }\mb{X},\mb{Y},\mb{Z}\in TL.
\end{equation}
Finally, consider a Calabi--Yau manifold $(M^{2n}, g, J, \omega, \Omega)$, so that $(M^{2n}, \langle \cdot, \cdot \rangle, J, \omega)$ is a K\"ahler manifold and $\Omega \in \Omega^{n,0}(M)$ is a \textit{parallel holomorphic volume form}, i.e.\ satisfying $\overline \nabla \Omega = 0$. If $F \colon L \to M$ is an immersed oriented Lagrangian, and $\text{vol}_L$ a volume form for $L$, then by (\ref{eq-lagangle}) there exists $\phi \colon L \rightarrow S^1$ for which $F^*\Omega = \phi \cdot \text{vol}_L$. 

If there exists a function $\theta: L \rightarrow \mathbb{R}$ such that $\phi= e^{i\theta}$, then the Lagrangian is said to be \textit{zero-Maslov}; the function $\theta$ is known as a \emph{Lagrangian angle} for $L$, and the pair $(L,\theta)$ is known as a \textit{graded Lagrangian}. If the angle satisfies the stronger condition $\theta \in \left( -\frac{\pi}{2} +\epsilon_0, \, \frac{\pi}{2} - \epsilon_0 \right)$ for some $\varepsilon_0 > 0$, then we say $L$ is \textit{almost-calibrated}. An important property of $\theta$ is that it is a primitive for the mean curvature; explicitly if $\nabla$ is the induced Levi-Civita connection for $L$ then:
\begin{equation}
    d\theta = \alpha, \quad \quad J\nabla \theta = \mb H. \label{eq-jgradtheta}
\end{equation}
By this property, a Lagrangian is zero-Maslov precisely when the \textit{Maslov class} $[\alpha]$ vanishes (hence the name). A graded Lagrangian with constant angle $\overline \theta$ is called \textit{special Lagrangian} and must be homologically volume-minimising (see \cite{Harvey1982}).

\subsection{Hamiltonian K\"{a}hler Actions and $G$-invariant Lagrangians} \label{sec-momentmap}

\indent Let $(M^{2n}, g, J, \omega)$ be a connected K\"{a}hler manifold equipped with a smooth $G$-action, where $G$ is a compact connected Lie group. Let $\mathfrak{g}$ be the Lie algebra of $G$. 

The $G$-action on $M$ is \textit{K\"{a}hler} if it preserves the K\"{a}hler structure, i.e. for all $x \in G$:
\begin{align*}
L_x^*g & = g, & L_x^*J & = J, & L_x^*\omega  & = \omega.
\end{align*}
If the $G$-action is K\"{a}hler, the vector fields $\rho(X)$ are Killing, real-holomorphic, and symplectic:
\begin{align}
\mathscr{L}_{\rho(X)} g & = 0, & \mathscr{L}_{\rho(X)} J & = 0, &
\mathscr{L}_{\rho(X)} \omega & = 0.
\label{eq-killingfield}
\end{align}
The action is \textit{Hamiltonian} if there exists a smooth \textit{moment map} $\mu \colon M \to \mathfrak{g}^*$, which satisfies
\begin{align*}
    d\mu^X &= -\iota_{\rho(X)}\omega \, \iff \, J\overline \nabla\mu^X \, = \, \rho(X) && \text{ for all $X \in \mathfrak{g}$,}\\
    \mu(x \cdot z) &= \Ad_x^*(\mu(z)) && \text{ for all $x \in G$, $z \in M$,}
\end{align*}
where $\mu^X(\cdot) := \langle \mu(\cdot), \, X \rangle$. 

We say that a one-form $\lambda \in \Omega^1(M)$ is a \textit{Liouville form} if $d\lambda = \omega$. The existence of a $G$-invariant Liouville form implies that the action is Hamiltonian with a canonical choice of moment map:
\begin{lemma}\label{lem-momentliouville} Let $(M, g, J, \omega)$ be a Kähler manifold, and $\lambda \in \Omega^1(M)$ be a Liouville form. Consider a Kähler $G$-action on $M$ preserving $\lambda$. Then a moment map for the $G$-action is 
\begin{equation}
    \langle \mu(z),\, X\rangle \, = \, \lambda_z\circ \rho_z(X).
\end{equation}
\end{lemma}

Now fix a Kähler manifold $(M, g, J, \omega)$ and a Hamiltonian Kähler $G$-action on $M$ with moment map $\mu$. We first consider orbits, and note that the value of the moment map on orbits is constant precisely when the orbit is isotropic.

\begin{lemma}[\protect{\cite[\S 4 Lem.\ 4]{Pacini2002}}]\label{lem-orbitslevelset}
    Consider an orbit $\mathcal{O}_z \subset M$. The following are equivalent:
    \begin{itemize}
        \item[1.] $\mu$ is constant on the orbit $\mathcal{O}_z$.
        \item[2.] $\mathcal{O}_z$ is isotropic.
        \item[3.] $\mu(z) \in \mathfrak{g}^*$ is a \textit{central value}, i.e.\ fixed by the coadjoint action of $G$.
    \end{itemize}
\end{lemma}

We now consider the $G$-invariant Lagrangian submanifolds of $M^{2n}$. Lemma \ref{lem-orbitslevelset} implies that such submanifolds are constrained to lie in a level set of the moment map at a central value.

\begin{proposition}[\protect{\cite[Prop.\ 3.11]{Wood2022}}]\label{prop-levelsetcontainment}
If $L \subset M$ is a connected $G$-invariant immersed Lagrangian submanifold, then $L \subset \mu^{-1}(\xi)$ for a central value $\xi \in \mathfrak{g}^*$.
\end{proposition}

\begin{remark}\label{rem-semisimple2} Suppose $G$ is semisimple. The only central value of $\mathfrak{g}^*$ is $0$, therefore if $L \subset M$ is a $G$-invariant immersed Lagrangian submanifold, then $L \subset \mu^{-1}(0)$.
\end{remark}

There is also a converse to Proposition \ref{prop-levelsetcontainment}:

\begin{proposition}[\protect{\cite[Prop.\ 3.13]{Wood2022}}]\label{prop-lagissymmetric}
    Let $\xi \in \mathfrak{g}^*$ be a central value, and let $L \subset \mu^{-1}(\xi)$ be a closed embedded Lagrangian submanifold. Then $L$ is $G$-invariant.
\end{proposition}

Finally, let $(M^{2n}, g, J, \omega, \Omega)$ be a  Calabi--Yau manifold. A K\"{a}hler $G$-action on $M$ is called \emph{Calabi--Yau} if it preserves $\Omega$. We note that if $M$ is \textit{compact}, then Calabi--Yau group actions on $M$ must be abelian, by the following proposition:

\begin{proposition}
    Let $(M, g)$ be a compact Ricci-flat Riemannian manifold, and consider a faithful isometric action of a compact, connected Lie group $G$ on $M$. Then $G$ is abelian.
\end{proposition}
\begin{proof}
    Applying the infinitesimal action to an element $X \in \mathfrak{g}$ gives a Killing field $\mb X := \rho(X) \in \mathcal{X}(M)$, which therefore satisfies the Bochner formula 
    \[ \frac{1}{2} \Delta|\mb X|^2 \, = \, |\nabla \mb X|^2 \, - \, \text{Ric}(\mb X,\mb X) \, = \, |\nabla \mb X|^2.\]
    Since $M$ is compact, we may integrate to find that $|\nabla \mb X|_{L^2(M)} = 0 \, \implies \nabla \mb X \, = \, 0$, i.e. $\rho(X)$ is parallel.

    Since parallel vector fields commute, for any $X, Y \in \mathfrak{g}$ we therefore have $0 \, = \, [\rho(X), \rho(Y)] \, = \, \rho([X,Y])$. Since the action is faithful, $\rho:\mathfrak{g} \to \Gamma(TM)$ is an injective linear map. Therefore, $\mathfrak{g}$ is an abelian Lie algebra, from which the result follows by connectedness of $G$.
\end{proof}

If $G \circlearrowright M$ is a Hamiltonian Calabi--Yau action, one may show that the flow by mean curvature of a $G$-equivariant Lagrangian immersion remains $G$-equivariant, and in the same moment map level set. Furthermore, the stabiliser group of a point along the flow remains the same.

\begin{proposition}\label{prop-flowlevelset} Let $M$ be a Calabi--Yau manifold equipped with a Hamiltonian Calabi--Yau $G$-action and let $L$ be a $G$-invariant submanifold.  Let $F_0:L \to M$ be a $G$-equivariant, graded Lagrangian immersion with mean curvature vector $\mb {H}$, so that $L_0 = F_0(L) \subset \mu^{-1}(\xi)$ for some central $\xi \in \mathfrak{g}^*$.  Then if $F_t: L \rightarrow M$ is a mean curvature flow starting at $L_0$, i.e.
\begin{align*}
			\frac{\partial F}{\partial t} &= \mb H &\text{for } t \in [0,T),\\
			F_0(L) &= L_0 &\text{at } t=0:
\end{align*} 

\begin{itemize}
    \item[a)] $F_t:L \to M$ is a $G$-equivariant Lagrangian immersion, with $d\mu(\mb H) = 0$ and $L_t \subset \mu^{-1}(\xi)$,
    \item[b)] If $F_0:L \to M$ is cohomogeneity-one, then $l := L/G$ is a 1-manifold with boundary, and there is a continuous map $\gamma: l \times [0,T) \to M/G$ for which $\pi \circ F_t = \gamma_t \circ \pi$. The boundary points of $l$ correspond to non-principal orbits for $L$.
    \item[c)] For every $p \in L$, $t < T$, we have $G_p^L \leq G_{F_t(p)}^M$ and $\mathfrak{g}_p^L = \mathfrak{g}_{F_t(p)}^M$. Moreover, if $F_t$ is an embedding, then $G_p^L = G_{F_t(p)}^M$.
\end{itemize}
\end{proposition}

\begin{proof}
    Claim a) follows from \cite[Prop.\ 3.20]{Wood2022}, and claim b) follows from Proposition \ref{prop-cohomone}. For claim c), the first inclusion follows directly from equivariance. For the second, differentiating the equivariance equation gives for each $X\in \mathfrak{g}$, $p \in L$: \[ dF_t|_p(\rho_p^L(X)) = \rho_{F_t(p)}^M(X),\]
    which implies the equality $\mathfrak{g}_p^L = \mathfrak{g}_{F_t(p)}^M$ since $F_t$ is an immersion. Finally, if $F_t$ is injective on each orbit, then for any $g \in G$, $p \in L$, $t \in [0,T)$:
    \[ g \in G_p^L \iff F_t(p) = F_t(g\cdot p) \iff F_t(p) = g \cdot F_t(p) \iff g \in G_{F_t(p)}^M.\]
\end{proof}

\section{Structure Theory for Hamiltonian Kähler Actions}\label{sec-structure}

Fix a Hamiltonian Kähler action of a compact connected Lie group $G$ on a complete Kähler manifold $(M, g, J, \omega)$, with moment map $\mu: M \to \mathfrak{g}^*$. Since $G$ is compact, we may fix an $\text{Ad}$-invariant inner product on $\mathfrak{g}$, which we will denote $\langle \cdot, \cdot \rangle_{\mathfrak{g}}$. 

% We note that the $G$-action induces a \textit{Whitney stratification by orbit types}, $M = \bigsqcup_{(H) \leq G} M_{(H)}$ (c.f. {\color{red}[Ortega-Ratiu, Theorem 2.4.13]}).

Throughout this chapter, we fix a point $z \in M$.  The value of the moment map at $z$ will be labelled $\xi := \mu(z) \in \mathfrak{g}^*$. 
We make the assumption that $\xi$ is a \textit{central value}, i.e. it is fixed by the coadjoint action of $G$ on $\mathfrak{g}^*$; Lemma \ref{lem-orbitslevelset} then implies that $\mathcal{O}_z$ is an isotropic submanifold, and that $\mathcal{O}_z \subset \mu^{-1}(\xi)$. This assumption is necessary for $\mu^{-1}(\xi)$ to contain $G$-invariant Lagrangians, which are our focus of study in this work.

We note that the tangent space $(T_z M, g_z, J_z, \omega_z)$ is isomorphic to $\mathbb{C}^n$ with its standard Kähler structure. Moreover, there is a natural linear group action of the stabiliser $G_z$ on the tangent space $T_z M$ which preserves the Kähler structure, implying that the image of $G_z$ under the action is a subgroup of $\U(n)$. The group action of $G_z$ on $T_z M$ may be upgraded to a Kähler affine action of $A := G_z \ltimes \mathcal{T}$ on $T_z M$ as follows (see Appendix \ref{app-affine} for details):
\begin{equation}
    (x,\,s)\cdot \mb X \, = \, x \cdot \mb X \, + \, s.
\end{equation}
Since $\mathcal{T} := T_z\mathcal{O}_z \leq T_zM$ is an isotropic subspace, we have the orthogonal decomposition
\begin{equation}\label{eq-ambientspacedecomposition}
    T_z M = \mathcal{T} \oplus W \oplus V
\end{equation}
where $W := J\mathcal{T}$ and $V := (\mathcal{T} \oplus J\mathcal{T})^\perp$.

\subsection{The Kähler Quotient}

The following theorem is the K\"ahler extension of the work of \cite{Sjamaar1991}, describing the stratification of the level set $\mu^{-1}(\xi)$ and the \textit{stratified symplectic structure} of the quotient $\mu^{-1}(\xi)/G$.

\begin{theorem}[\protect{\cite[Thm.\ 3.9]{Wood2022},\,\cite[Thm.\ 8.3.1]{Ortega2013},\,\cite[Thm.\ 2.1]{Sjamaar1991}}]\label{thm-kahlerreduction}
    Let $H \leq G$ be a subgroup. Then:
    \begin{itemize}
        \item $Z_{(H)} := M_{(H)} \cap \mu^{-1}(\xi)$ are smooth manifolds (possibly with components of different dimensions), as is the orbit space $Q_{(H)} := Z_{(H)}/G$. $Q_{(H)}$ admits a K\"ahler structure $(g_{(H)}, \omega_{(H)}, J_{(H)})$ such that if $\pi:Z_{(H)} \to Q_{(H)}$ is the quotient map, then:
    \begin{itemize}
	  \item[(i)] $\pi:(Z_{(H)}, g)\rightarrow (Q_{(H)},g_{(H)})$ is a Riemannian submersion,
	  \item[(ii)] For all $\mb X \in \mathcal{H}_z := \Ker(\pi_*)^{\perp_{Z_{(H)}}}$, we have $\pi_* \circ J(\mb X) = J_{(H)} \circ \pi_*(\mb X)$,
	  \item[(iii)] $\pi^*\omega_{(H)} = \left.\omega\right|_{Z_{(H)}}$.
    \end{itemize}
    \item $\mu^{-1}(\xi)$ is a Whitney stratified space, stratified by the submanifolds $Z_{(H)}$. Moreover, this stratification induces a stratification of the reduced space $Q := \mu^{-1}(\xi)/G$ into a disjoint union of K\"ahler manifolds:
    \[ Q = \bigsqcup_{(H) \leq G} Q_{(H)}.\]
    \end{itemize}
\end{theorem}

\begin{remark}\label{rmk-inconstantdimension}
In general, both $Z_{(H)}$ and $Q_{(H)}$ may have connected components of differing dimension. If $Z_1 \subset Z_{(H)}$ and $Z_2 \subset Z_{(H')}$ are such connected components satisfying $Z_1 \subset \overline{Z_2}$, then the stratification of $\mu^{-1}(\xi)$ implies that $\dim(Z_1) < \dim(Z_2)$. Similarly, defining $Q_i := Z_i / G$, the stratification of $Q$ implies that $\dim(Q_1) = \dim(\mathcal{H}^{Z_1}) < \dim(Q_2) = \dim(\mathcal{H}^{Z_2})$.
\end{remark}
\begin{remark}\label{rmk-maximaldimension}
If $Z_1$ is a connected component of $Z_{(H)}$, and $z \in Z_1$, then by Theorem \ref{thm-kahlerreduction}, the tangent space of $Z_1$ at $z$ admits the orthogonal decomposition
    \begin{align}
     T_z Z_1 \, &= \, \mathcal{H}_z \oplus T_z \mathcal{O}_z =: \mathcal{H}_z \oplus \mathcal{T}. \label{eq-tangentspacedecomposition}
     \end{align}
Moreover, by \cite[Lem.\ 3.3]{Wood2022}, $J\mathcal{T}$ and $T_z Z_1$ are perpendicular, so that we must have $\mathcal{H}_z \leq V := (\mathcal{T} \oplus J\mathcal{T})^\perp$. It follows that if $\text{dim}(\mathcal{T}) = \text{dim}(G/H) = n - k$, then the maximal value of $\text{dim}(Z_1)$ is $n+k$, in which case $\text{dim}(\mathcal{H}_z) = \text{dim}(V) =  \text{dim}(Q) = 2k$. By  \cite[Cor.\ 3.15]{Wood2022}, the connected components $Z_1$ that maximise dimension in this way are precisely those which admit $G$-invariant Lagrangian submanifolds.

\end{remark}

\subsection{The Principal Orbit Theorem}\label{sec-principalorbitthm}

The following `singular version' of the principal orbit theorem concerns the orbit-type decomposition of a connected component $ Z \subset \mu^{-1}(\xi)$.

\begin{theorem}\label{thm-principalstratum} Let $Z$ be a connected component of $\mu^{-1}(\xi)$, and $Q := Z/G$ be the corresponding stratified K\"ahler space. 
Then there is a unique conjugacy class $(H)$ such that:
\begin{itemize}
    \item[a)] $Z_{(H)} := M_{(H)} \cap Z$ is open, connected and dense in $Z$,
    \item[b)] $Q_{(H)}$ is open, connected and dense in $Q$,
    \item[c)] If $(H') \neq (H)$ and $Z_1$ is a connected component of $Z_{(H')}$, then $\dim(Z_1) < \dim(Z_{(H)})$.
\end{itemize}
\end{theorem}
\begin{proof}
     For claims a) and b) see \cite[Remark 5.10]{Sjamaar1991}. Claim c) follows from Remark \ref{rmk-inconstantdimension}.
\end{proof}

The orbit type $(H)$ from this theorem is known as the \textit{principal orbit type} of the connected component $Z \subset \mu^{-1}(\xi)$, and orbits of principal type are known as \textit{principal orbits}. The union of the principal orbits will be called the \textit{principal stratum}, and labelled $Z_{\text{prin}}$. By continuity of the infinitesimal action $\rho$, all other orbit types $(H')$ satisfy $(H) \leq (H')$, and so correspond to orbits of dimension less than or equal to that of the principal orbits. 
Non-principal orbits in $Z$ of the same dimension as the principal orbits are known as \textit{exceptional orbits}, and the lower-dimensional orbits are known as \textit{singular orbits}. The union of the exceptional orbits in $Z$ will be labelled $Z_{\text{ex}}$ and the union of the singular orbits of $Z$ will be labelled $Z_{\text{sing}}$.

Our focus in this work is on $G$-invariant Lagrangian submanifolds $L \subset M$.  By Proposition \ref{prop-levelsetcontainment} such submanifolds are required to lie in level sets of the moment map; we therefore may assume $L \subset \mu^{-1}(\xi)$. We now show that the principal isotropy type for $Z$ must be the same as the principal type for $L$.

\begin{proposition}\label{prop-lagrangianlevelset}
    Let $L \subset M$ be a $G$-invariant connected embedded Lagrangian submanifold, satisfying $L \subset M_{(H)}\cap \mu^{-1}(\xi)$. Define $k \in \mathbb{N}$ so that $\dim(G/H) = n-k$, and denote by $Z$ the connected component of $\mu^{-1}(\xi)$ containing $L$.
    
    Then $(H)$ is the principal orbit type for $Z$. In particular, $Z_{(H)} := M_{(H)} \cap Z$ is open, connected and dense in $Z$, and $\dim(Z_{(H)}) = n + k$.
\end{proposition}
\begin{proof}
    Let $Z_1$ be the connected component of $Z_{(H)}$ containing $L$. Since $Z_1$ contains a Lagrangian submanifold, by Remark \ref{rmk-maximaldimension} we have $\dim(Z_1) = n+k$.
    
    Assume for a contradiction that $(H') \neq (H)$ is the principal orbit type. Since principal orbits are of maximal dimension and all orbits in $\mu^{-1}(\xi)$ are isotropic, there exists $l \in \mathbb{N}_{\geq 0}$ so that $\dim(\mathcal{O}^{(H')}) =: n-l \geq n-k$. As in Remark \ref{rmk-maximaldimension}, the maximum possible dimension of $Z_{(H')}$ is $n+l$, so by Theorem \ref{thm-principalstratum} we must have 
    \begin{equation*}
        n+k = \dim(Z_1) < \dim(Z_{(H')}) \leq n+l,
    \end{equation*}
    which is a contradiction.
\end{proof}

\subsection{The Symplectic Slice Theorem}\label{sec-symplecticslice}

Of key importance to our local analysis is the following `symplectic slice theorem', which gives a beautiful equivariant description of a neighbourhood of the orbit $\mathcal{O}_z$, along with canonical forms for the action, symplectic form and moment map in that neighbourhood.

In what follows, given a linear action of a subgroup $H \leq G$ on a vector space $V$, the \textit{twisted product} $G \times_{H} V$ is defined to be the quotient of $G \times V$ by the right $H$-action $(x, v) \cdot h := (xh, h^{-1}\cdot v)$. We will denote the quotient map by $\pi:G \times V \to G \times_H V$.

If $(V^{2k}, g_V, J_V, \omega_V)$ is a Kähler vector space and the action of $H$ on $V$ is linear and Kähler, then the action is Hamiltonian with \textit{standard moment map} $\mu_V: V \to \mathfrak{h}^*$ given by 
\begin{equation}\label{eq-standardmomentmap}
    \langle \mu_V(v), X \rangle \, := \, -\frac{1}{2}\omega_V(\rho_v(X), v) 
    \, = \, \frac{i}{2}\overline v^T X v \,\,\text{ for } X \in \mathfrak{h},
\end{equation}
where the second equality identifies $V \cong \mathbb{C}^k$ unitarily and embeds $H \leq \U(k)$. In the following theorem, we apply this with $V\subset T_zM$ as in equation \eqref{eq-introtangentspacedecomposition} with linear action $H=G_z$.

\begin{theorem}[Symplectic Slice Theorem and Normal Form for an Isotropic Orbit]\label{thm-symplecticslice}
Recall that $\mathcal{T} = T_z\mathcal{O}_z$, and equip the space $T_z M$ with the metric $g_0 := g_z$. Denote by $W_r$, $V_r$ the $g_0$-balls of radius $r$ around the origin in $W := J\mathcal{T}$, $V := (\mathcal{T} \oplus J\mathcal{T})^\perp$ respectively.

Then there exists $R > 0$ such that for any $r < R$, there exists a map $\phi_r: U_r \rightarrow Y_r$ from a $G$-invariant neighbourhood $M \supset U_r \supset \mathcal{O}_z$ to the twisted product
\[ Y_r := G \times_{G_z} (W_r \oplus V_r), \]
such that
\begin{itemize}
    \item $\phi_r(z) = [e, 0, 0]$
    \item With respect to the natural $G$-action $\widetilde{x} \cdot [x, w, v] = [\widetilde x x, w, v]$, $\phi_r$ is $G$-equivariant.
    \item With respect to the symplectic form 
    \begin{align} \omega_{Y_r}([x,& w, v])(d\pi_{(x, w, v)}((L_x)_*(X_1),\alpha_1, u_1), d\pi_{(x, w, v)}((L_x)_*(X_2), \alpha_2, u_2))\notag\\
    &:= \langle (d\mu_V)_v(u_2), \pi_{\mathfrak{g}_z}X_1\rangle- \langle (d\mu_V)_v(u_1), \pi_{\mathfrak{g}_z}X_2\rangle + \langle \mu_V(v), \pi_{\mathfrak{g}_z}[X_1, X_2]\rangle \notag \\
    &-\omega_z(\rho_z([X_1, X_2]), w) + \omega_z(-\rho_z(X_1) + \alpha_1 + u_1, -\rho_z(X_2) + \alpha_2 + u_2), \label{eq-symplecticsliceform}
    \end{align}
    where $X_1, X_2 \in \mathfrak{g}$, $\alpha_1, \alpha_2 \in W$, $u_1, u_2 \in V$, $\phi_r$ is a symplectomorphism, and $\pi_{\mathfrak{g}_z}$ is the projection onto $\mathfrak{g}_z$ using the $\emph{Ad}$-invariant inner product on $\mathfrak{g}$.
\end{itemize}

Furthermore, the $G$-action on $Y_r$ admits a moment map, given by
\begin{align}
&\mu_{Y_r}: Y_r \to \mathfrak{g}^*, \notag\\
\langle &\mu_{Y_r}([x, w, v]), X \rangle \, = \, \langle \mu(z), X \rangle \, - \,\omega_z(\rho_z(\emph{Ad}_{x^{-1}} X), w) \, + \, \langle \mu_V(v), \pi_{\mathfrak{g}_z}(\emph{Ad}_{x^{-1}} X)\rangle, \label{eq-slicemomentmap} 
\end{align} 

satisfying $\mu |_{U_r} = \mu_{Y_r} \circ \phi_r$.
\end{theorem}

\begin{proof}
    This theorem is a combination of \cite[Prop.\ 7.2.2,\,Thm.\ 7.4.1,\,Thm.\ 7.5.5]{Ortega2013}, with slight simplifications coming from the fact that $T_z \mathcal{O}_z$ is isotropic (so $\omega_z(\alpha_1, \alpha_2) = 0$ for $\alpha_1,\alpha_2 \in W$ and $\mu(z)$ is central), and the fact that our moment map is assumed to be equivariant (so the non-equivariance one-cocycle $\sigma$ of their Theorem 7.5.5 vanishes). Their notations relate to ours in the following ways:
    \begin{itemize}
        \item For $X \in \mathfrak{g}$, their notation for the infinitesimal action is $X_M$ instead of $-\rho(X)$,
        \item The space $\mathfrak{m}$ in their work is our $\mathfrak{g}_z^\perp$,
        \item Their notation for the moment map is $J_V:V \to \mathfrak{g}_z^*$ instead of $\mu_V:V \to \mathfrak{g}_z^*$,
        \item Their map $\Psi(z)(X_1,X_2)$ (the Chu map) is equal to $\omega_z(\rho_z(X_1), \rho_z(X_2))$,
        \item We use $W = J\mathcal{T}$ instead of $\mathfrak{m}^* = (\mathfrak{g}_z^\perp)^*$ (the isomorphism is explicitly given as \cite[Theorem 7.1.1 (vi)]{Ortega2013}).
    \end{itemize}
\end{proof}

We call $\phi_r:U_r \to Y_r$ as in the above theorem a \textit{symplectic slice around $z$ (of radius $r$)}. We will use the notations $\phi_{r,z},\,U_{r, z},\, Y_{r, z}$ if we want to emphasise $z$ as well as the radius $r$, or suppress the subscript $r$ where convenient. Labelling $S := \{[e,w,v]:w \in W_r, v \in V_r\} \subset Y_r$, we have that $S_z := \phi_r^{-1}(S)$ is a \textit{slice at $z$} in the usual sense. 

A `lifted' version of the symplectic slice neighbourhood will also be of use. For this, first note that the map $-\rho_z: \mathfrak{g}_z^\perp \to \mathcal{T}$ is a linear isomorphism; we denote the inverse by $-\rho_z^{-1}:\mathcal{T} \to \mathfrak{g}_z^\perp$ for notational simplicity. We then consider the subset $\mathcal{T}_r \oplus W_r \oplus V_r \subset \mathcal{T} \oplus W \oplus V = T_z M$, and the map $\varphi_r: \mathcal{T}_r \oplus W_r \oplus V_r \to Y_r$, where $\mathcal{T}_r \subset \mathcal{T}$ is the ball of $g_0$-radius $r$, defined by 
\begin{equation}\label{eq-varphidefinition}
    \varphi_r(\mb{X}, w, v) := [\text{exp}(-\rho^{-1}_z(\mb X)), w, v].
\end{equation}
Whenever taking a symplectic slice neighbourhood as in Theorem \ref{thm-symplecticslice}, we will assume that $r$ is taken sufficiently small so that this map is a diffeomorphism onto its image.

Together, we have the following chain of maps:
 \[ T_z M \supset \widetilde U_r \, \xrightarrow[\varphi_r]  \, Y_r = G \times_{G_z} (W_r \oplus V_r) \, \xleftarrow[\phi_r]{\cong} \, U_r \subset M. \]
The composition of these maps gives us a map $\Phi_r:\widetilde U_r \to U_r \subset M$, which may be thought of as a slice-compatible exponential map:
\begin{proposition}\label{prop-linearisedslice}
    Take a symplectic slice $\phi_r:U_r \to Y_r$ around $z$. Define $\varphi_r$ as in \eqref{eq-varphidefinition}, and define
    \begin{align*}
    \widetilde U_r &:= \mathcal{T}_r \oplus W_r \oplus V_r \subset T_z M,\\
    \Phi_r &:= \phi_r^{-1} \circ \varphi_r: \widetilde U_r \to M,\\
    U'_r&:= \Phi_r(\widetilde U_r) \subset U_r,
    \end{align*}
     where $\mathcal{T}_r \subset \mathcal{T}$, $V_r \subset V$, $W_r \subset W$ are $g_0$-balls of radius $r$ in their respective spaces.
     
     Then the derivative at the origin $D_0\Phi_{r}:T_z M \to T_z M$ is the identity map. By the inverse function theorem, this implies that $\Phi_{r'}$ is a diffeomorphism onto its image $U'_{r'}$ for some $r' < r$.
\end{proposition}
\begin{proof}
    Take a general vector $(\mb{X},\,\alpha, u) \in  T_0T_z M$.
    By examining the proof of \cite[Thm.\ 7.4.1]{Ortega2013}, we see that $\phi^{-1} \, = \, {\Xi} \circ \tau$, where:
    \begin{itemize}
        \item $\tau:Y_r \to M$ is defined by $\tau([x,w,v]) := x \cdot \exp_z(w+v)$,
        \item ${\Xi}: (\tau(Y_r),\, \tau_*\omega_{Y_r}|_{\tau(Y_r)}) \to (U_r,\, \omega)$ is a symplectomorphism fixing $\mathcal{O}_z$ ($\Xi$ is written $\Delta$ in the reference).
    \end{itemize}
    The function {$\Xi$} is constructed via a $G$-equivariant version of the relative Darboux theorem \cite[Thm.\ 7.3.1]{Ortega2013}, and by construction the derivative can be seen to satisfy ${\Xi}_*|_{\mathcal{O}_z} = \text{Id}$. It therefore remains to show that $(\tau\circ \varphi)_*(\mb{X},\alpha, u) \, = \, (\mb{X},\alpha, u).$ By a direct calculation, writing $X := -\rho_z^{-1}(\mb{X})$:
    \begin{align*}
        (\tau \circ \varphi)_*(\mb{X},\alpha, u) \, = \, \frac{d}{dt}\Big|_{t=0} \exp(tX)\cdot \exp_z(t\alpha+ tu) \, = \, (-\rho_z(X),\alpha, u) = (\mb{X},\alpha,u).
    \end{align*}
\end{proof}

\begin{remark}\label{rmk-twostructures}
    We note that in $\widetilde U_r \subset T_z M$ there are two natural Calabi--Yau structures, both of which will be used throughout this work:
\begin{itemize}
    \item The \textit{flat} structure $(g_0, J_0, \omega_0, \Omega_0) = (g, J, \omega, \Omega)|_z$ given by the structure at $z \in M$,
    \item The \textit{pullback} structure $(\widetilde g, \widetilde J, \widetilde \omega, \widetilde \Omega) = \Phi^*(g, J, \omega, \Omega)$ given by the pullback of the lifted symplectic slice map.
\end{itemize}
    Both of these structures are preserved by the $G_z$ action on $\widetilde U_r$, and the flat structure is preserved by the action of the affine subgroup $A := G_z \ltimes \mathcal{T}$ on $T_z M$.
\end{remark}

\subsection{Structure of $\mu^{-1}(\xi)$ in a Symplectic Slice Neighbourhood}

The level set $\mu_{Y_r}^{-1}(\xi)$ takes a particularly simple form in the slice neighbourhood. Throughout, for an element $v$ in a complex vector space, we denote by $P_v$ the complex line through $v$.

\begin{figure}
\[\begin{tikzcd}
	& {\widetilde U_r = \mathcal{T}_r\oplus W_r  \oplus V_r  \subset T_z M } &&& \\
	\\
	& {U'_r} & {U_r \subset M} && {Y_r} \\
	\textcolor{rgb,255:red,214;green,92;blue,92}{{\mathfrak{g}^*}}
	\arrow["{\Phi_r, \cong}", from=1-2, to=3-2]
	\arrow["{\varphi_r}", from=1-2, to=3-5]
	\arrow["{\widetilde \mu_{Y_r}}"', color={rgb,255:red,214;green,92;blue,92}, from=1-2, to=4-1]
	\arrow["\iota", hook, from=3-2, to=3-3]
	\arrow["{\phi_r, \cong \,\,\,\,\,\,\,\,\,\,}", from=3-3, to=3-5]
	\arrow["\mu"', color={rgb,255:red,214;green,92;blue,92}, from=3-3, to=4-1]
	\arrow["{\mu_{Y_r}}", color={rgb,255:red,214;green,92;blue,92}, from=3-5, to=4-1]
\end{tikzcd}\]
\caption{A summary of the spaces and maps of this section in a commutative diagram, where invertible maps are marked with `$\cong$'.}\label{fig-section3maps}
\end{figure}
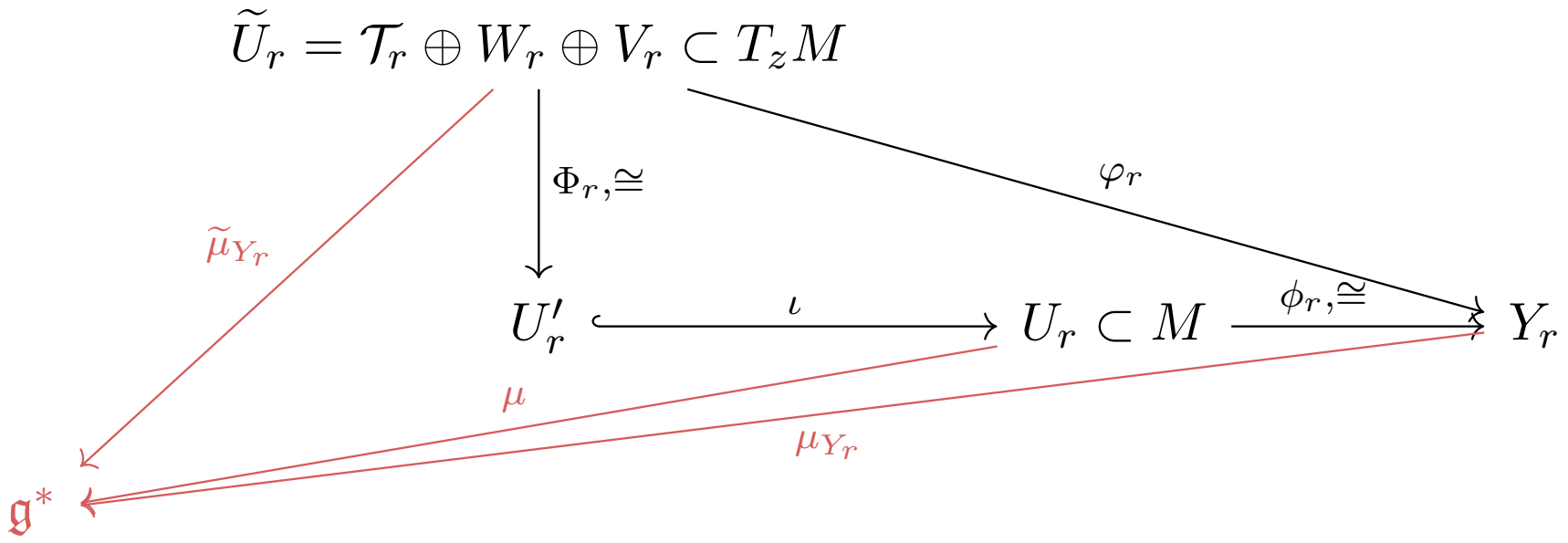

\begin{proposition}\label{prop-levelset}
     Take $z \in \mu^{-1}(\xi)$, and take a symplectic slice $\phi_r:U_r \to Y_r$ around $z$. 
     Define the lifted moment map $\widetilde{\mu}_{Y_r}:\widetilde U_r \to \mathfrak{g}^*$, $\widetilde{\mu}_{Y_r} := \mu \circ \Phi_r$, where $\Phi_r$ is as in Proposition \ref{prop-linearisedslice}. 
     Then:
    \begin{itemize}
        \item[a)] $C := \mu^{-1}_V(0) \subset V$ is a complex cone, in the sense that $v \in C \implies P_v \subset C$. Therefore it follows that $G_z \cdot P_v \subset C$.
        \item[b)] $\mu^{-1}_{Y_r}(\xi) \,=\, \pi_{G_z}\left( G \times \{0\} \times (C \cap V_r)\right) \, = \, \{[x, 0, v] \,:\: x \in G, v \in (C \cap V_r)\}$.
        \item[c)] $\widetilde{\mu}^{-1}_{Y_r}(\xi) = \mathcal{T}_r \times \{0\} \times (C \cap V_r).$
        \item[d)] $\Phi_r^{-1}(\mathcal{O}_{z'}) = \mathcal{T}_r \times \mathcal{O}^{G_z}_v$, for any $z' \in \mu^{-1}(\xi) \cap U_r'$ and $v$ satisfying $\phi_r(z') = [x,0,v]$.
    \end{itemize}
\end{proposition}
\begin{proof}
    For a), note by \eqref{eq-standardmomentmap} that for $X \in \mathfrak{g}_z$, $\langle \mu_V(v), X\rangle  = \frac{i}{2}\overline v^T X v$ (where we identify $V \cong \mathbb{C}^k$). It follows that $\mu_V(v) = 0 \iff \mu_V(\lambda v) = 0$ for any $\lambda \in \mathbb{C} \setminus \{0\}$.

    For b), recall that $z \in \mu^{-1}(\xi)$. Fixing $[x,w,v] \in \mu^{-1}_{Y_r}(\xi)$, by the definition of $\mu_{Y_r}$ in \eqref{eq-slicemomentmap} we have that for any $X \in \mathfrak{g}$,
    \begin{align*}
        \langle \mu_V(v), \pi_{\mathfrak{g}_z}(\text{Ad}_{x^{-1}}X)\rangle - \omega_z(\rho_z(\text{Ad}_{x^{-1}}X), w) = 0.
    \end{align*}
    By considering $X \in \text{Ad}_x(\mathfrak{g}_z)$, we see that $v$ must be in $\mu_V^{-1}(0)$; it then follows that $w = 0$ as well. This proves the `$\subset$' containment, the other follows from the definition of $\mu_{Y_r}$.
    
    For c), note that by the commutativity of the diagram in Figure \ref{fig-section3maps} and part b):
    \[ \widetilde \mu_{Y_r}^{-1}(\xi) \, = \, \varphi^{-1}(\mu_{Y_r}^{-1}(\xi))\, = \, \mathcal{T}_r \times \{0\} \times (C \cap V_r).\]
    
    Finally, for d), if $(-\rho_z(X), w, v') \in \Phi^{-1}_r(\mathcal{O}_{z'})$, then by the previous parts, $w = 0$ and $v' \in C \cap V_r \subset \mu^{-1}_V(0)$. Further, $\phi_r(z') = [x, 0, v]$ implies that there exists $x'\in G$ such that $x'\cdot [x,0,v] \, = \, [\exp(X),0,v']$, which implies that $v',v$ are in the same $G_z$-orbit. The other containment follows similarly.
\end{proof}

\begin{remark}\label{rmk-levelsetsmatch}
    Recall the natural affine action of $A := G_z \ltimes \mathcal{T}$ on $T_z M$, which has moment map $\mu_A:T_z M \to \mathfrak{a}^*$ given in Proposition \ref{prop-affinemomentmap}. It follows from Proposition \ref{prop-levelset} and Lemma \ref{lem-affinezerolevelset} that the relevant level sets of these actions match, i.e. that
    \begin{equation}
        \widetilde \mu_{Y_r}^{-1}(\xi) = \mu^{-1}_A(0) \cap \widetilde U_r. \label{eq-levelsetsmatch}
    \end{equation}
    This observation will be useful to show that blowup limits of our Lagrangian mean curvature flow are affine-invariant, via Proposition \ref{cor-affineinvariancecondition}.
\end{remark}
\begin{remark}
    Note that since the cone $C$ is connected, Proposition \ref{prop-levelset} implies that $\mu_{Y_r}^{-1}(\xi)$ is connected. Therefore if $Z$ is a connected component of $\mu^{-1}(\xi)$ intersecting $U_r$ we have $Z \cap U_r$ = $\mu^{-1}(\xi) \cap U_r$, and when we work locally in a symplectic slice neighbourhood, we may refer to $\mu^{-1}(\xi)$ or the connected component $Z$ interchangeably.
\end{remark}

\section{Cohomogeneity-One Actions}\label{sec-cohomone}

For the remainder of the paper we assume that $(M, g, J, \omega, \Omega)$ is Calabi--Yau and fix a Hamiltonian Calabi--Yau action of a compact Lie group $G$ on $M$, with moment map $\mu:M \to \mathfrak{g}^*$. As before, we assume $\mathfrak{g}$ is equipped with an $\text{Ad}$-invariant inner product.

We wish to study connected cohomogeneity-one Lagrangian submanifolds $L \subset M$, so that $\dim(G/H) = n-1$ for $(H)$ the principal isotropy type of $L$. By Proposition \ref{prop-cohomone}, the set $L_{\textprin} = L_{(H)}$ of \textit{principal orbits} is an open dense set in $L$, and the complement $L \setminus L_{\textprin}$ consists of at most two singular or exceptional orbits. By Proposition \ref{prop-lagrangianlevelset}, $L_{\textprin}$ lies in the principal part $Z_{\text{prin}}$ of a connected component $Z$ of the level set of $\mu$ at a central value, $\mu^{-1}(\xi)$, and $(H)$ is the principal orbit type of $Z$. We fix such a triple $(H)$, $\xi$, $Z$ for the remainder of the paper, where $Z_{\text{prin}} = Z_{(H)}$ is of maximal dimension $n+1$ and so admits Lagrangian submanifolds by Remark \ref{rmk-maximaldimension}.

By equations (15), (18) and Corollary 3.15 of \cite{Wood2022}, we have the following decompositions at $w \in Z_{\text{prin}}$:
\begin{align}
    T_w M &= \mathcal{H}_w \oplus T_w \mathcal{O}_w \oplus JT_w\mathcal{O}_w,\quad T_w Z = \mathcal{H}_w \oplus T_w \mathcal{O}_w, \label{eq-zdecomposition}
\end{align}
where $\mathcal{H}$ is the horizontal bundle of Theorem \ref{thm-kahlerreduction}.

$Z_{\text{prin}}$ is a smooth $G$-invariant submanifold, and by K\"ahler reduction the quotient $Q_{\text{prin}} := Z_{\text{prin}}/G$ is a smooth 2-dimensional K\"ahler manifold. The K\"ahler quotient gives a bijective correspondence between embedded/immersed Lagrangians $L \subset Z_{\text{prin}}$ and embedded/immersed curves $l \subset Q_{\text{prin}}$ (see e.g. \cite[Prop. 3.16]{Wood2022}).

\subsection{Local Geometry of the Level Set $Z$ in a Slice Neighbourhood}

We first prove the following structure theorem for $Z$ in a symplectic slice neighbourhood. As before, $P_v$ denotes the complex line through $v \in V \setminus \{0\}$.

\begin{proposition}[Local structure of $\mu^{-1}(\xi)$ in the cohomogeneity-one case]\label{prop-structurecohom1}
    Take $z \in Z$, define $\mathcal{T}:= T_z\mathcal{O}_z$, and take a symplectic slice $\phi_r:U_r \to Y_r$ around $z$. Define $k$ so that $\text{dim}(\mathcal{O}_z) = n-k$ and $\text{dim}(V) = 2k$ (where $V := (\mathcal{T} \oplus J\mathcal{T})^\perp$), and let $\mu_V$ be the standard moment map for the action $G_z \circlearrowright V$.
    
    Then, for any $v \in (\mu^{-1}_V(0) \cap V_r)\setminus\{0\} \subset V$, and $w := \phi^{-1}([e,0,v])$, we have the linear decompositions:
        \begin{equation} V = P_v \oplus T_v \mathcal{O}^{G_z}_v \oplus J T_v \mathcal{O}^{G_z}_v, \quad T_w M = P_v \oplus T_w \mathcal{O}_w \oplus JT_w\mathcal{O}_w, \quad T_w Z \, = \, P_v \oplus T_w \mathcal{O}_w \label{eq-mdecomposition}
        \end{equation}
    In particular, $\text{dim}(\mathcal{O}_v^{G_z}) = k-1$.

    Furthermore:
    \begin{itemize}
        \item[a)] $C := \mu^{-1}_V(0) = G_z \cdot P_v$ is a complex cone, with tangent space $T_v C = P_v \oplus T_v \mathcal{O}_v^{G_z}$. Furthermore, $ C\setminus\{0\} \subset C_{\textprin}$ with equality if and only if $z \in Z_{\textprin}$, and $C_{\textprin}$ has real dimension $k+1$.
        \item[b)] $\mu^{-1}_{Y_r}(\xi) = G \cdot \pi_{G_z}\left(\{e\} \times \{0\} \times (P_v \cap V_r)\right)$, with tangent space $T_w \mu_{Y_r}^{-1}(\xi) = P_v \oplus T_w \mathcal{O}_w$.
        \item[c)] $\widetilde \mu^{-1}_{Y_r}(\xi) \, = \, \mathcal{T}_r \oplus \{0\} \oplus (C \cap V_r) \, = \,  G_z \cdot (\mathcal{T}_r \oplus \{0\} \oplus (P_v \cap V_r))$
        \item[d)] $\left(U_{r} \cap \mu^{-1}(\xi)\right) \setminus \mathcal{O}_z$ lies within the principal stratum $\mu^{-1}(\xi)_{\text{prin}}$.
    \end{itemize}
\end{proposition}
\begin{proof}
    We work in the lifted symplectic slice neighbourhood, $\widetilde U_r = \mathcal{T}_r \oplus W_r \oplus V_r$. Recall that $\widetilde{\mu}^{-1}_{Y_r}(\xi) = \varphi^{-1}(\mu_{Y_r}^{-1}(\xi)) = \mathcal{T}_r \oplus \{0\} \oplus C$ for the complex cone $C := \mu^{-1}_V(0) \subset V$.

    We start by choosing $v \in C \cap V_r$ such that the unique $w \in U \cap Z$ satisfying $\phi(w) = [e,0,v]$ is in the principal stratum $Z_{\text{prin}}$ (such a choice is possible since $Z_{\text{prin}}$ is dense in $Z$). 
 
    Splitting $\mathfrak{g}$ as $\mathfrak{g}_z \oplus \mathfrak{g}_z^\perp$, we examine the tangent space of the orbit through $(e,0,v)$:
    \begin{align*}
        (D_w\Phi^{-1})(T_w \mathcal{O}_w) \,&= \, (\phi \circ \varphi^{-1})_*(\rho_w(\mathfrak{g}_z)) \, + \, (\phi \circ \varphi^{-1})_*(\rho_w(\mathfrak{g}_z^\perp)).
    \end{align*}
    The first term can be calculated as follows:
    \begin{align*}
        (\phi \circ \varphi^{-1})_*(\rho_w(\mathfrak{g}_z)) \, &= \, \left\{ (\phi\circ \varphi^{-1}
        )_*\left( \tfrac{d}{dt}\big|_{t=0} \exp(-tX) \cdot w\right) \, : \, X \in \mathfrak{g}_z \right\} \\
        &= \, \left\{ \tfrac{d}{dt}\big|_{t=0} \,\varphi^{-1}\circ \phi(\exp(-tX)\cdot w) \, : \, X \in \mathfrak{g}_z \right\} \\
        &= \, \left\{ \tfrac{d}{dt}\big|_{t=0} \,  \varphi^{-1}[\exp(-tX),\, 0\,\, v] \, : \, X \in \mathfrak{g}_z \right\}\\
        &= \, \left\{ \tfrac{d}{dt}\big|_{t=0} \,  (0,\, 0\, , \exp(-tX)\cdot v) \, : \, X \in \mathfrak{g}_z \right\} \\
        &= \, \left\{ (0,\, 0\, , \rho_v(X)) \, : \, X \in \mathfrak{g}_z \right\}\\
        &= \, \{0\} \times \{0\} \times T_v \mathcal{O}_v^{G_z}.
    \end{align*}
    By a similar calculation, the second term is $\mathcal{T}_r \times \{0\} \times \{0\}$, so that altogether we have
    \begin{align*}
        (D_w\Phi^{-1})(T_w \mathcal{O}_w) \,&= \, \{0\} \times \{0\} \times T_v \mathcal{O}_v^{G_z} \, + \, \mathcal{T}_r \times \{0\} \times \{0\}.
    \end{align*}
    This is a direct sum since the two factors are disjoint. The left hand side has dimension $n-1$ since $w$ is in the principal stratum, and the second factor on the right hand side has dimension $n-k$. It follows that $T_v \mathcal{O}_v^{G_z}$ has dimension $k-1$. The first claim now follows from the $G_z$-action decomposition $V \cong \widetilde V \oplus T_v \mathcal{O}_v^{G_z} \oplus J T_v \mathcal{O}_v^{G_z}$ applied to the $G_z$-action on $V$, since the radial direction and its $J$-rotation must both be contained in the complex space $\widetilde V$. The claimed decomposition of $T_w M$ is an immediate corollary, using again that $T_w\mathcal{O}_w = \rho_w(\mathfrak{g}_z) \oplus \rho_w(\mathfrak{g}_z^\perp)$ along with the decomposition (\ref{eq-ambientspacedecomposition}), and the decomposition of $T_w Z$ then follows from \eqref{eq-zdecomposition}.
    
    For the same $v$, we now prove a). Recall from Proposition \ref{prop-levelset} that $v \in C \implies G_z \cdot P_v \subset C$. $C$ is connected, so has a connected principal stratum $C_{\text{prin}}$ by Theorem \ref{thm-principalstratum}. Noting that the set $G_z \cdot P_v$ contains a Lagrangian submanifold (e.g. the $G_z$ orbit of the ray through $v$), it follows from Proposition \ref{prop-lagrangianlevelset} that $G_z \cdot P_v \setminus \{0\}$ is contained in $C_{\text{prin}}$. Since $C_{\text{prin}}$ contains orbits of dimension $k-1$, by Remark \ref{rmk-maximaldimension} it is of maximal dimension $k+1$. The $(k+1)$-dimensional manifold $G_z\cdot P_v$ is therefore open and closed in $C_{\text{prin}}$, and so $C = G_z \cdot P_v$ as required. (Note that this retroactively implies that \eqref{eq-mdecomposition} and a) are true for all $v \in (\mu^{-1}_V(0) \cap V_r) \setminus \{0\}$, since all such are principal orbits).
    
    Claims b) and c) follow from a) and Proposition \ref{prop-levelset}. Since a) implies that all orbits in U outside $\mathcal{O}_z$ are principal, d) also follows.
\end{proof}
\begin{remark}\label{rmk-singularorbitsisolated}In particular, if $\mathcal{O}_z$ is a non-principal orbit, then $U_Z:= U_r \cap Z$ is an open neighbourhood of $\mathcal{O}_z$ in $Z$ such that $U_Z \setminus \mathcal{O}_z\subset \mu^{-1}(\xi)_{\text{prin}}$. This shows that singular and exceptional orbits are isolated in $Z$. Furthermore, the singular orbits of $\mu^{-1}(0)$ have strictly lower dimension than the principal orbits. This in turn implies that if $\mathcal{O}_z$ in this proposition is singular, then $k > 1$.
\end{remark}
\begin{corollary}[Non-principal orbits are isolated]\label{cor-singularorbitsareisolated}
    $Z$ is the disjoint union of the smooth, connected $(n+1)$-dimensional principal stratum $Z_{\text{prin}}$ which is fibered by $(n-1)$-dimensional principal orbits, a set of disjoint exceptional orbits $Z_{\text{ex}}$, and a set of disjoint lower-dimensional singular orbits $Z_{\text{sing}}$. Each non-principal orbit admits an open neighbourhood in which it is the unique non-principal orbit.

     $Q := Z/G$ is the disjoint union of the smooth, connected 2-dimensional principal stratum $Q_{\mathrm{prin}}$ and a discrete set of points $Q
     _{\mathrm{ex}}\cup Q_{\mathrm{sing}}$.
\end{corollary}

Proposition \ref{prop-structurecohom1} tells us that, in a symplectic slice neighbourhood, the geometry of $Z$ is determined by the moment map level set $\mu_V^{-1}(0)$ for the \textit{linear} Hamiltonian group action $G_z \circlearrowright V$, which by the cohomogeneity-one assumption is given by rotating a plane $P_v$. This situation was studied in \cite{Wood2022}, and so many of the results of that work apply; we record a couple of useful observations here.

\begin{lemma}[Discrete Symmetry of the Profile Plane]\label{lem-cm}
    Take $z \in \sing \cup \ex$, a symplectic slice $\phi_r:U_r \to Y_r$ around $z$, and $v \in (\mu^{-1}_V(0) \cap 
V_r)\setminus\{0\}$. Consider the action of $G_z$ on $V^{2k}$, and define the stabiliser subgroups $H := (G_z)_v$, $\widetilde H := \{g \in G_z\, : \, g \cdot P_v = P_v\}$ of $G_z$. Then:
\begin{itemize}
\item[a)] The action $G_z \circlearrowright V^{2k}$ preserves the induced Hermitian structure $(g_0|_{V},\, J_0|_V,\, \omega_0|_V)$.
\item[b)] For a complex volume form $\Omega_V$ on $V$ and for any $g \in G_z$, $(L_g)^*\Omega_V \in \{ \Omega_V, \, -\Omega_V\}$. In particular, if we identify $V \cong \mathbb{C}^k$, the image of the action of $G_z$ lies in $\pm\emph{SU}(k)$.
\item[c)] $H$ is a normal subgroup of $\widetilde H$, and $\widetilde H / H = C_m$ for some $m \in \mathbb{Z}, \,\,m\,|\,2k$. \item[d)] There is a natural action of $C_m$ on $P_v$, given by $[\tilde h]\cdot w := \tilde h \cdot w$.
\end{itemize}
\end{lemma}
\begin{proof}
    Claim a) follows from the fact that the $G$-action is a Kähler action and the induced $G_z$ action preserves the complex space $V$. 
    
    For Claim b), we choose an orthonormal basis $\{T_1,\, \ldots, \, T_{n-k}\}$ of $\mathcal{T}$ and define $\tau := T_1 \wedge \ldots \wedge T_{n-k} \in \Lambda^{n-k}\mathcal{T}$. Since the action of $G_z$ preserves $\mathcal{T}$, for any $g \in G_z$, $(L_g)_*\tau \, \in \{\tau, -\tau\}$. By \eqref{eq-ambientspacedecomposition}, a complex volume form on $V$ is given by $\Omega_V(\cdot) := \Omega_0(\tau, \cdot) = \Omega_0(T_1, \ldots, T_{n-k}, \cdot)$ (any other complex volume form is a complex scalar multiple of $\Omega_V$). For any $g \in G_z$, we calculate:
    \begin{align*}
        (L_g)^*(\Omega_V)(V_1, \ldots, V_k) \, &= \, \Omega(\tau, (L_g)_*(V_1), \ldots, (L_g)_*(V_k))\\
        &\in \, \{\pm L_g^*\Omega(\tau, V_1, \ldots, V_k) \}\\
        &\in \, \{\pm \Omega_V(V_1, \ldots, V_k)\}.
    \end{align*}
    
    Claims c) and d) now follow from Proposition 4.6 and Proposition 4.11 of \cite{Wood2022}, after checking that the proofs still go through with the weakened assumption that $G_z \circlearrowright V$ only preserves the complex volume form $\Omega_V$ up to a sign.
\end{proof}

We also note that the topology of the link of the cone $\mu_V^{-1}(0) \leq V$ cannot be a sphere. 

\begin{lemma}[Geometry of the Link]\label{lem-linktopology} Let $G \leq \U(k)$ act on $V := \mathbb{C}^k$ with standard moment map $\mu_V:\mathbb{C}^{k} \to \mathfrak{g}$, and take $v \in S^{2k-1}\cap \mu_V^{-1}(0)$. Assume that $\text{dim}(G/G_v)\neq 0$. Let $P_v \subset \mathbb{C}^n$ be the complex line through $v$, and consider the cone $\mathcal{C} := G \cdot P_v$, with link $\Sigma := \mathcal{C} \cap S^{2k-1}$. Then:
    \begin{itemize}
        \item[a)] For $\lambda \in \mathbb{C}^*$ and $g \in G$, $\mathcal{O}_{g\cdot \lambda v} = \lambda \cdot \mathcal{O}_v$. 
        
        In particular there exists a constant $C$ such that $|A^{\mathcal{O}_{g\cdot \lambda v}}| = \frac{1}{|\lambda|}|A^{\mathcal{O}_v}|$ = $\frac{C}{|\lambda|}$.
        \item[b)] If $k>1$ the link $\Sigma$ satisfies the curvature lower bound $|A^{\Sigma, S^{2k-1}}| > c_0$ for some $c_0 > 0$.
    \end{itemize}
\end{lemma}
\begin{proof}
    The orbit $\mathcal{O}_v$ is diffeomorphic to $G/G_v$, via the map
    \begin{align*}
        G/G_v \to \mathcal{O}_v, \quad [g] \mapsto g \cdot v.
    \end{align*}
    Now consider the $\mathbb{C}^*$ action on $\mathbb{C}^k$ given by scalar multiplication. This action commutes with the action of $G$ and so a) follows. 
    
    For b), we will prove that $\Sigma$ is a non-spherical orbit of an isometric action; this implies that the second fundamental form has constant norm. If it was zero, it would have to be a great subsphere; therefore the curvature lower bound follows.
    
    First, note that for any $w \in \mathcal{O}_v$ the infinitesimal action $\rho_v(i\theta)$ is perpendicular to $T_w \mathcal{O}_v$. Indeed, for any $X \in \mathfrak{g}$:
    \begin{align}
        \langle \rho_w(i\theta), \rho_w(X)\rangle \, = \, -\frac{1}{2}(i\theta \overline w^T X w - \overline w^T \overline X^T i\theta w) = -i \theta \overline w^T X w \, = \, -2\theta \mu^X_V(w) \, = \, 0. \label{eq-circleactionisperp}
    \end{align}
    Using this and the facts that $G / G_v \cong \mathcal{O}_v$ and $\Sigma = S^1 \cdot \mathcal{O}_v$, the map
    \begin{align*} 
    p: (G / G_v) \times S^1 &\to \Sigma,\\
    ([g], \theta) &\mapsto g \cdot e^{i\theta}\, v
    \end{align*}
    is seen to be a local diffeomorphism (well-defined since the action of $S^1$ commutes with the action of $G$), and indeed a covering map. This shows that $\Sigma$ is an orbit of an isometric action.
    
    To see that it is not spherical, note that the covering map induces a homomorphism $p_*:\pi_1((G / G_v) \times S^1, \widetilde v) \to \pi_1(\Sigma, v)$ which is injective. Since $\pi_1((G / G_v) \times S^1, \widetilde v) \neq 0$, it follows that $\pi_1(\Sigma,v) \neq 0$. Since by assumption $\text{dim}(\Sigma) > 1$, this implies that $\Sigma$ is not homeomorphic to a sphere.
\end{proof}

This implies the following lower bound on the second fundamental form of $Z$ and its constituent orbits in a symplectic slice neighbourhood, in terms of the distance $\rho$ to the singular orbit:

\begin{proposition}[Curvature Lower Bound near Singular Orbits]\label{prop-sffoforbits}
    Let $\mathcal{O}_z$ be a singular orbit. Then there exist constants $C,c>0$ so that for any $0<\delta < c$, and for any principal orbit $\mathcal{O}_x \subset Z$ with  $\emph{dist}(\mathcal{O}_x, \mathcal{O}_z) < \delta$:
    \begin{align*}
        |A^Z|^2\,,\,\, |A^{\mathcal{O}_v}|^2 \, \geq \, C d_z^{-2},
    \end{align*}
    where $d_z$ denotes the distance in $M$ to $\mathcal{O}_z$.
\end{proposition}
\begin{proof}
    We work in a lifted slice neighbourhood $\widetilde U_r$ with exponential map $\Phi_r: \widetilde U_r \subset T_z M \to U_r$ as in Proposition \ref{prop-linearisedslice}. Recall by Remark \ref{rmk-twostructures} the two metrics $g_0 = g|_z$ and $\widetilde g = \Phi_r^*(g)$ on $\widetilde U$. 
    
    Fix $x \in \widetilde \mu^{-1}(\xi)$ with slice representation $\phi(x) = [g,0,v]$. By Proposition \ref{prop-levelset} d) we have $\Phi_r^{-1}(\mathcal{O}_x) = (\mathcal{T} \times \mathcal{O}^{G_z}_v)\cap \widetilde U_r$. As $z\in Z_{sing}$, it follows from Proposition \ref{prop-structurecohom1} and Lemma \ref{lem-linktopology} a) that there exists $C_z>0$ depending only on $z$ such that $|A_{g_0}^{\mathcal{O}_x}| = \frac{C_z}{\rho}$, where $A^{\mathcal{O}_x}_{g_0}$ is the second fundamental form with respect to $g_0$ and $\rho$ is the distance to $\mathcal{T}$ in $T_z M$ with respect to $g_0$.
        
    Now, given $\varepsilon$, we may choose $\delta$ such that for $x \in B_\delta \cap U_r$, $|\widetilde g(x) - g_0(x)|_{C^1} < \varepsilon$; by Proposition \ref{prop-sffcomparison} it then follows that
    \begin{align*}
        |A_{\widetilde g}^{\mathcal{O}_x}| &\geq |A_{g_0}^{\mathcal{O}_x}| - |A_{\widetilde g}^{\mathcal{O}_x} - A_{g_0}^{\mathcal{O}_x}|\, \geq \,  \frac{C_z}{\rho}(1-C(n)\varepsilon) - C(n) \varepsilon.
    \end{align*}
    By reducing $\varepsilon$ and $\delta$ if necessary, we conclude that $|A^{\mathcal{O}_x}_{\widetilde g}| \geq \frac{C_z}{2\rho}$. Applying Proposition \ref{prop-distancevolumecomparison} we see that $\frac{1}{\rho} \geq \frac{1}{2 d_z}$, so that $|A^{\mathcal{O}_x}_{\widetilde g}| \geq \frac{C_z}{4d_z}$.

    For the second fundamental form of $Z$, note that by Proposition \ref{prop-levelset} we have $\widetilde \mu^{-1}_{Y_r}(\xi) = B_r \times \{0\} \times (\mathcal{C} \cap V_r)$. Since $\mathcal{O}_z$ is a singular orbit, $\dim(G_z/G_v) = k-1 \neq 0$ and so $\widetilde \mu^{-1}_{Y_r}(\xi)$ is a cone with a link satisfying the conditions of Lemma \ref{lem-linktopology}. We may therefore apply the second half of Proposition \ref{prop-conesff} to conclude that there exists $c_2$ such that $|A^Z|^2 \geq c_2 \rho^{-2}$. Applying Proposition \ref{prop-distancevolumecomparison} as before finishes the proof.
\end{proof}

\begin{remark}\label{rem:ExceptionallySmooth}
    Proposition \ref{prop-sffoforbits} applies to singular orbits, not exceptional orbits. Indeed, in a symplectic slice neighbourhood centered at an exceptional orbit, we have $\dim(V) = 2k = 2$, and so by Proposition \ref{prop-structurecohom1}, $V = \mu^{-1}_V(0)\, = \, P_v$. It follows that $Z\cap U_r$ is smooth.
\end{remark}

\subsection{Curvature Estimates for the Level Set $Z$ in a Compact Set}

We ultimately care about the singular behaviour of a Lagrangian mean curvature flow $L_t$ inside a compact region $K$, so we now introduce some definitions and make some observations relating to the curvature of $Z$ in $K$.

Firstly, Corollary \ref{cor-singularorbitsareisolated} implies that there are only finitely many singular orbits in $Z \cap K$:

\begin{proposition}[Finitely many singular orbits]\label{prop-finitelymanyorbits}
    For any $G$-invariant compact set $K \subset M$, there are finitely many orbits in $\sing \cap K$.
    
    Furthermore, there exists $R$ such that for any $r < R$, the symplectic slice neighbourhoods $U_{r,z}$ of Theorem \ref{thm-symplecticslice} around each singular orbit $\mathcal{O}_z \subset \sing \cap K$ are disjoint.
\end{proposition}

We make the following useful definitions:
\begin{definition}[Distance to the Singular Set]\label{def-distancefunction}
For any $G$-invariant compact set $K$ and $R$ as in Proposition \ref{prop-finitelymanyorbits} and $r < \frac{R}{2}$, we define the neighbourhood $\mathcal{U}_r := \cup_{z \in {\sing\cap K}} U_{r,z}$ of $\sing$ in $M$. Define $\widehat{K}$ to be the closed $\alpha$-ball around $K$ where $\alpha\in(0,1)$ is chosen to be sufficiently small so that $\widehat{K}\cap Z_{sing}=K\cap Z_{sing}$. From now on we fix a global distance function depending on $r$:
\begin{equation}
\dsing:\widehat{K} \ra [0,2r]\label{eq:dsing}
\end{equation}
such that:
\begin{itemize}
    \item For $z \in \mathcal{U}_r$, $\dsing(z) = \text{dist}_g(z, \sing)$,
    \item For $z \in \mathcal{U}_{2r} \setminus \mathcal{U}_r$, $r \leq \dsing \leq 2r$,
    \item For $z \in \widehat{K} \setminus \mathcal{U}_{2r}$, $\dsing(z) = 2r$.
\end{itemize}
\end{definition}
Clearly such a $\dsing$ exists. Note that $\dsing$ and $\mathcal{U}_r$ depend on $M$, $K$, $Z$ (as well as $r$), though these dependencies are notationally suppressed.

We now calculate upper curvature estimates for the moment map level set and orbits in terms of the distance function $\dsing$.

We will utilise the following function, which measures the size of the smallest nontrivial infinitesimal action direction, and will shrink to zero at singular orbits, but not at exceptional orbits: 
\begin{equation}\label{eq-lambdadefinition}
\lambda: \prin \cup \ex \to \mathbb{R}_+, \quad \lambda(z)
\, := \, \inf_{\substack{X \in \mathfrak{g}_z^\perp\\|X|=1}}|\rho_z(X)|.
\end{equation}

\begin{lemma}\label{lem:CurvatureAsLambda}
Define the function $\prin \cup \ex\ra [0,\infty)$ as in \eqref{eq-lambdadefinition}. Then there exists a constant $C=C(n)$ such that at any point $p \in \prin \cup \ex$, we may estimate
\[|A^{Z}|+|A^{\mathcal{O}_x}|<C(n)\lambda^{-1}|\ov\n^2 \mu| .\]
\end{lemma}
\begin{proof}
    Fix a point $p \in \prin \cup \ex$, and choose a basis $\{X_1, \, \ldots,\, X_{n-1}\}$ of $\mathfrak{g}_p^\perp$. By smoothness of $\mu$, there exists a neighbourhood $V$ of $p$ such that for any $q \in V \cap (\prin \cup \ex)$, the orthogonal projection $\pi: \mathfrak{g}_q^\perp \to \mathfrak{g}_p^\perp$ is surjective. In particular, this means that $\mu^{-1}(0) = \widetilde \mu^{-1}(0)$, where $\widetilde \mu: \overline M \to \mathfrak{g}_p^\perp$ is defined by
    \begin{equation}
        \widetilde \mu(x) := \sum_{i=1}^{n-1}\mu^{X_i}(x) \,X_i
    \end{equation}
    We denote $\widetilde \mu^X(x) := \langle \widetilde \mu(x), \, X\rangle$, and note that $\overline\nabla\widetilde\mu^X(p) = \overline\nabla \mu^X(p)$. 
    
    Now, choosing a parametrisation $F^{Z}$ of a neighbourhood of $p$ in $V \cap Z_{prin}$ and any unit $X \in \mathfrak{g}_p^\perp$, we have the following equalities:
    \begin{align*}
        0 \, = \, \left\langle \overline\nabla \widetilde \mu^{X}, \, \frac{\partial F^{Z}}{\partial x_i}\right\rangle \qquad
        0 \, &= \, \overline\nabla^2 \widetilde \mu^X\left( \frac{\partial F^{Z}}{\partial x_i}, \frac{\partial F^{Z}}{\partial x_j} \right) \, + \, \left\langle \overline\nabla \widetilde \mu^X, \, \frac{\partial^2 F^{Z}}{\partial x_i \partial x_j}\right\rangle.
    \end{align*}
    At $p$, by the properties of the moment map the second equality becomes
    \begin{equation*}
        \overline\nabla^2 \widetilde \mu^X\left( \frac{\partial F^{Z}}{\partial x_i}, \frac{\partial F^{Z}}{\partial x_j} \right) \, \, = \, \omega\left( \rho_p(X), \,\frac{\partial^2 F^{Z}}{\partial x_i \partial x_j} \right) \, = \, \left\langle J \rho_p(X), \, A_{ij}^Z \right\rangle.
    \end{equation*}
    By the definition of $\lambda$ and the fact that $\rho_p: \mathfrak{g}_z^\perp \to N_pZ$ is an isomorphism, we have $|A^Z| \, \leq \, \lambda^{-1} |\overline\nabla^2 \mu|$ as required. For the orbit estimate, note that for any unit tangent field $\mathbf{Z}$ on $\mathcal{O}_p$:
    \begin{equation*}
        |A^{\mathcal{O}_p}(\mathbf{Z}, \rho(X_i))| \, = \, |(\overline \nabla_\mathbf{Z} \rho(X_i))^{\perp_{\mathcal{O}_p}}| \, = \, |(J\overline\nabla_\mathbf{Z} \overline\nabla \mu^{X_i})^{\perp_{\mathcal{O}_p}}| \, \leq \, |\overline\nabla^2 \mu|,
    \end{equation*}
    from which we deduce the estimate $|A^{\mathcal{O}_p}| \, \leq \, \lambda^{-1}|\overline\nabla^2 \mu|$.
    
\end{proof}

\begin{proposition}\label{lem-levelsetcurvature}
For any $G$-invariant compact set $K \subset M$, define $\mathcal{U}_r$ and $\dsing$ as in Definition \ref{def-distancefunction}. Then there exists a constant $C = C(M,K,Z,r) > 0$ such that
\[|A^Z|^2 + |A^\mathcal{O}|^2 \leq C \, \dsing^{-2}.\]
\end{proposition}

\begin{proof}{Recall from Remark \ref{rem:ExceptionallySmooth} that in a neighbourhood of a singular point, both $Z$ and the orbits in $Z$ are uniformly smooth.} Since $Z \cap (K \setminus \mathcal{U}_r)$ contains no singular orbits, and $\lambda(z)$ is bounded away from zero away from singular orbits, it follows from Lemma \ref{lem:CurvatureAsLambda} that we may choose $C$ so the result holds on $Z \cap (K \setminus \mathcal{U}_r)$. This includes all exceptional orbits. 

Now consider a symplectic slice neighbourhood $\phi_r :U_r \to Y_r$ around a singular orbit. As in the proof of Proposition \ref{prop-sffoforbits}, we compute in the metric ${g}_0$ on $T_z{M}$ that $|A^\mathcal{O}|^2_{g_0}\leq C \rho^{-2}$ where $\rho$ is the distance in $g_0$ to the singular orbit. Hence as in that proof, by Propositions \ref{prop-sffcomparison}, \ref{prop-distancevolumecomparison} and \ref{prop-conesff} we have that $|A^Z|^2+|A^\mathcal{O}|^2\leq C \dsing^{-2}$.
\end{proof}

\subsection{Geometry of Lagrangians $L \subset Z$}

We now study the geometry of $G$-invariant Lagrangians $L \subset Z$. We will first restrict to a slice neighbourhood $\phi_r: U_r \to Y_r$ around a singular orbit $\mathcal{O}_z$, or equivalently the corresponding `lifted' slice neighbourhood $\Phi_r: \widetilde U_r \subset T_z M \to M$ of Proposition \ref{prop-linearisedslice}. A useful fact when working in the lifted slice neighbourhood is that the pullback $\Phi^{-1}_r(L)$ of our Lagrangians are also Lagrangian with respect to the flat symplectic structure on $\widetilde U_r \subset T_z M$:

\begin{proposition}\label{prop-doublylagrangian}
    Take $z \in Z_{sing}$ and a symplectic slice neighbourhood $\phi:U_r \to Y_r$ around $z$, and define $\widetilde U_r \subset T_z M$, $\Phi_r:\widetilde U_r \to M$ as in Proposition \ref{prop-linearisedslice}. Let $L \subset Z$ be a Lagrangian submanifold.

    Then $\widetilde L := \Phi_r^{-1}(L) \subset \widetilde U_r$ is Lagrangian with respect to both the pullback form $\widetilde \omega := \Phi_r^*(\omega)$, and the linearised form $\omega_z$ at $z$.
\end{proposition}
\begin{proof}
    That $\widetilde L$ is Lagrangian with respect to $\widetilde \omega$ is immediate, so we consider $\omega_z$. Denote $\widetilde \mu_{Y_r} := \Phi_{r}^* \mu$, and recall by Proposition \ref{prop-levelset} and Remark \ref{rmk-levelsetsmatch} that
    \[\widetilde L = \Phi^{-1}(L) \subset \widetilde \mu_{Y_r}^{-1}(\xi) \, = \, \mu^{-1}_A(0) \cap \widetilde U_r \, = \, (\mathcal{T} \times \{0\} \times C) \cap \widetilde U_r. \]
    Now fix a point $z'= (\rho(X),0,v) \in \widetilde L$.  The above containment implies that $T_{z'}L \subset \mathcal{T} \times \{0\} \times V$.
    
    Choose two arbitrary tangent vectors $(\mb{T}_1,0,u_1)$, $(\mb{T}_2,0,u_2) \in T_{z'}\widetilde L$. Since $\mathcal{T}$ is $\omega_0$-isotropic with $J_z\mathcal{T} = W \in (T_{z'}\widetilde L)^\perp$, and using equation \eqref{eq-symplecticsliceform} describing the pullback form $\widetilde \omega$, we have:
    \begin{align*}
        \omega_z((\mb{T}_1,0,u_1),(\mb{T}_2,0,u_2)) \, &= \, \omega_z((0,0,u_1),(0,0,u_2) \, = \, \widetilde \omega((0,0,u_1),(0,0,u_2)) \, = \, 0,
    \end{align*}
    where the last line follows since $\widetilde L$ is $\widetilde \omega$-Lagrangian. This proves the result.
\end{proof}

\begin{remark}
    Note that it is \textit{not} the case that $\widetilde \omega = {\omega_0}$
    on $Z$.
\end{remark}

We now use the local geometry of $Z$ to show that that our Lagrangians are characterised by their intersection with the profile plane $P_v$ of Proposition \ref{prop-structurecohom1}.

\begin{figure}[h]
\begin{tikzpicture}[
    scale=0.9,
    ambient/.style={
    draw=black!22,
    line width=.45pt
  },
  plane/.style={
    draw=red!65!black,
    line width=.75pt
  },
  lagrangian/.style={
    draw=blue!65!black,
    line width=.9pt
  },
  profile/.style={
    draw=black,
    line width=1.45pt
  }
]

\pgfmathsetmacro{\alphamin}{(1/2)*rad(atan(0.5/(sqrt(1+(0.4)^2))))}
\pgfmathsetmacro{\T}{rad(atan(0.4))}
\pgfmathsetmacro{\R}{sqrt(1+(0.4)^2)}

\def\thetaprofilepos#1{
    -\T+rad(acos((-0.5*cot(deg(2*#1)))/(\R)))
  }
\def\thetaprofileneg#1{
    -\T-rad(acos((-0.5*cot(deg(2*#1)))/(\R)))
  }
\def\profcurvex#1{
    cos(deg(#1))/(cos(deg(3*#1))^(1/3))
}
\def\profcurvey#1{
    sin(deg(#1))/(cos(deg(3*#1))^(1/3))
}

%%% LEFT HAND SIDE OF DIAGRAM %%%

\begin{scope}[
x={(1,0)},
y={(0,1)},
z={(0.5,0.4)},
]

% Ambient box, back
  \draw[ambient,dashed]
    (-3,-2,1.5)--(3,-2,1.5)
    (-3,-2,1.5)--(-3,-2,-1.5)
    (-3,-2,1.5)--(-3,2,1.5);

  \node at (-.1,3,0) {$\mu_V^{-1}(0)$};

%Plot both connected components of the picture
\foreach \sgn in {-1,1}{

%Shade in the paraboloid
\path[fill=blue!20]
plot[domain=0.5:\alphamin,
samples=70,
variable=\alp,
](
{\sgn*\profcurvex{\alp}},
{\sgn*\profcurvey{\alp}*sin(deg(\thetaprofileneg{\alp}))},
{\sgn*\profcurvey{\alp}*cos(deg(\thetaprofileneg{\alp}))}
)
--plot[domain=\alphamin:0.5,
samples=70,
variable=\alp,
](
{\sgn*\profcurvex{\alp}},
{\sgn*\profcurvey{\alp}*sin(deg(\thetaprofilepos{\alp}))},
{\sgn*\profcurvey{\alp}*cos(deg(\thetaprofilepos{\alp}))}
)
--plot[
domain=\thetaprofilepos{0.5}:\thetaprofileneg{0.5}-6.242,
samples=70,
variable=\thet
](
{\sgn*\profcurvex{0.5}},
{\sgn*\profcurvey{0.5}*cos(deg(\thet))},
{\sgn*\profcurvey{0.5}*sin(deg(\thet))}
);

\draw[lagrangian]

%Plot the visual profile of the paraboloid
plot[
domain=0.5:\alphamin,
samples=70,
variable=\alp,
](
{\sgn*\profcurvex{\alp}},
{(\sgn*\profcurvey{\alp}*sin(deg(\thetaprofilepos{\alp})))},
{(\sgn*\profcurvey{\alp}*cos(deg(\thetaprofilepos{\alp})))}
)
--plot[
domain=\alphamin:0.5,
samples=70,
variable=\alp,
](
{\sgn*\profcurvex{\alp}},
{\sgn*\profcurvey{\alp}*sin(deg(\thetaprofileneg{\alp}))},
{\sgn*\profcurvey{\alp}*cos(deg(\thetaprofileneg{\alp}))}
)

%Plot an intermediate circle for the paraboloid
plot[
domain=0:6.282,
samples=70,
variable=\thet,
](
{\sgn*\profcurvex{0.42}},
{\sgn*\profcurvey{0.42}*cos(deg(\thet))},
{\sgn*\profcurvey{0.42}*sin(deg(\thet))}
)

%Plot the end circle for the paraboloid
plot[
domain=0:6.282,
samples=70,
variable=\thet,
](
{\sgn*\profcurvex{0.5}},
{\sgn*\profcurvey{0.5}*cos(deg(\thet))},
{\sgn*\profcurvey{0.5}*sin(deg(\thet))}
);

\draw[profile]

%Plot the profile curve
plot[
domain=-0.5:0.5,
samples=70,
variable=\alp,
](
{\sgn*\profcurvex{\alp}},
{0},
{\sgn*\profcurvey{\alp}}
);
}

% Transparent horizontal section plane.
\path[fill=red!60!black,fill opacity=.05]
(-3,0,-1.5)--(3,0,-1.5)
--(3,0,1.5)--(-3,0,1.5)--cycle;

\draw[plane]
(-3,0,-1.5)--(3,0,-1.5)
--(3,0,1.5)--(-3,0,1.5)--cycle;

% Origin and labels.
\fill (0,0,0) circle[radius=1.5pt];
\node[below=3pt] at (0,0,0) {$0$};

\node[blue!65!black]
at (1.5,1.15,0) {$\check L$};

\node[red!65!black,above right]
at (2.95,0,1.48) {$P_v$};

%Ambient box, front

\draw[ambient]
    (-3,-2,-1.5)--(3,-2,-1.5)
      --(3,-2,1.5)
    (3,-2,-1.5)--(3,2,-1.5)
    (3,-2,1.5)--(3,2,1.5)
    (-3,-2,-1.5)--(-3,2,-1.5)
    (-3,2,-1.5)--(3,2,-1.5)
      --(3,2,1.5)--(-3,2,1.5)--cycle;

\end{scope}

%%% ARROWS %%%

\begin{scope}[shift={(1,0)}]

\draw[
  {Latex[length=2mm]}-{Latex[length=2mm]},
  line width=.8pt
]
  (3.75,0)--(5.65,0);

\node[above=5pt,align=center] at (4.7,0)
  {$l=\check L\cap P_v$};

\node[below=5pt,align=center] at (4.7,0)
  {$\check L=G_z\cdot l$};
  
\end{scope}

%%% RIGHT HAND SIDE %%%

\begin{scope}[shift={(10,0)},scale=.82]

  \path[
    plane,
    fill=red!60!black,
    fill opacity=.025
  ]
    (-2.65,-1.8) rectangle (2.65,1.8);

  \node[red!65!black,above right]
    at (2.65,1.8) {$P_v$};

  \foreach \sgn in {-1,1}{
    \draw[profile]
      plot[
        domain=-0.5:0.5,
        samples=55,
        variable=\u
      ]
        ({\sgn*cos(deg(\u))/(cos(deg(3*\u))^(1/3))
        },
         {\sgn*sin(deg(\u))/(cos(deg(3*\u))^(1/3))
         })
         ;
    }

  \fill (0,0) circle[radius=1.5pt];
  \node[below=3pt] at (0,0) {$0$};
  \node[right] at (2.17,-1.12) {$l$};

\end{scope}
    
\end{tikzpicture}
\caption{A schematic diagram of the second correspondence of Proposition \ref{prop-curveequivalence}.}
\end{figure}
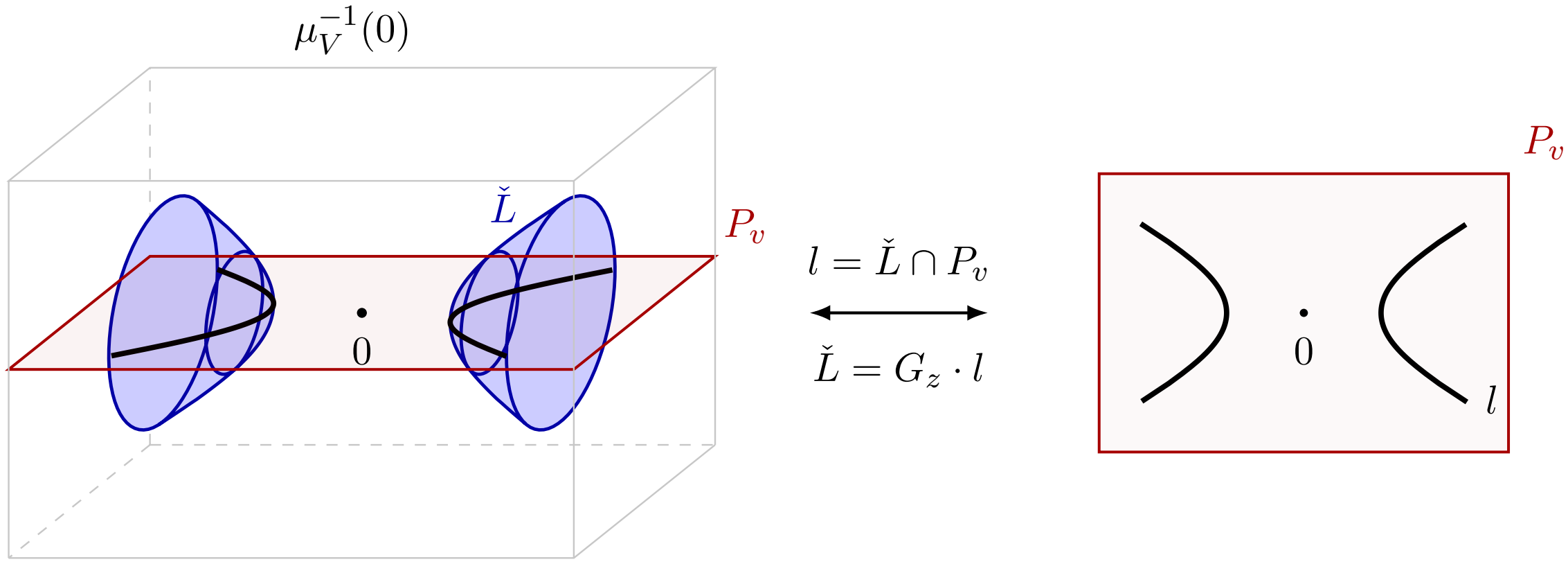

\begin{proposition}\label{prop-curveequivalence}
     Take $z \in Z_{sing}$, a symplectic slice neighbourhood $\phi_r:U_r \to Y_r$ around $z$, and $v \in (\mu_V^{-1}(0)\cap V_r)\setminus\{0\}$. Let $C_m$ be the discrete symmetry group of Lemma \ref{lem-cm}, and define $k \in \mathbb{Z}$ so that $\text{dim}(V) = 2k$.

     Then we have 1-1 correspondences:
     \begin{align*}
         &\{G-\text{invariant embedded Lagrangians } L \text{ in }(Z\cap U_{r})\setminus \mathcal{O}_z\}\\
         \longleftrightarrow\quad &\{G_z-\text{invariant embedded Lagrangians } \check L \text{ in }(\mu^{-1}_V(0)\cap V_r)\setminus \{0\}\}\\
         \longleftrightarrow\quad&\{C_m-\text{invariant embedded curves } l \text{ in }(P_v \cap V_r)\setminus\{0\}\},
     \end{align*}
     where the first map is given by $\check L:= \widetilde L \cap V_r$, and the second is given by $l := \check L \cap P_v$.
\end{proposition}
\begin{proof}
    The first correspondence follows from Proposition \ref{prop-structurecohom1}, the structure of the symplectic form $\omega_{Y_r}$ \eqref{eq-symplecticsliceform}, and dimension counting. The second correspondence is \cite[Prop. 4.12]{Wood2022}.
\end{proof}

The Lagrangian angle of $L$ in the symplectic slice neighbourhood with respect to the static holomorphic volume form $\Omega_0$ can be read off from the angle of the curve $l$. Furthermore, up to a transformation of the complex plane, the almost-calibrated condition becomes a graphicality condition on the curve. This will play an important role in our blowup analysis of Section \ref{sec-proofs}.

\begin{lemma}\label{lem-lagangleformula}
    Suppose we are in the setting of Proposition \ref{prop-curveequivalence}, and assume $L \subset (Z \cap U_r) \setminus \mathcal{O}_z$ is a $G$-invariant Lagrangian. Denote by $\theta_0$ the Lagrangian angle of $\widetilde L := \Phi_r^{-1}(L) \subset \widetilde U_r \subset T_z M$ with respect to $\Omega_0$, and let $l := \widetilde L \cap P_v$ be the corresponding $C_m$-invariant curve.

    Then there exists a complex linear isomorphism $\Psi_v:P_v \to \mathbb{C}$ such that 
    \begin{equation}
        \arg_0(l') + (k-1)\arg_0(l) \equiv \theta_0 \quad (\mathrm{mod} \,\,\pi)
    \end{equation}
    where $\arg_0 = \arg\circ \Psi_v$.

    Furthermore, considering instead the embedded curve $\eta := (\Psi_v(l))^k \subset \mathbb{C}$, we have
    \begin{equation} \label{eq-etaangle}
        \arg(\eta') \, \equiv \, \arg_0(l') + (k-1)\arg_0(l) \equiv \theta_0 \quad (\mathrm{mod} \,\,\pi).
    \end{equation}
\end{lemma}
\begin{proof}
    The first claim follows from \cite[Lem.\ 4.15]{Wood2022}, and the second from direct calculation.
\end{proof}

\begin{remark}\label{rem-graphicality}
If $L$ is an almost-calibrated Lagrangian with respect to $\Omega_0$,  i.e. $\theta_0 \in (-\frac{\pi}{2} + \epsilon_0, \, \frac{\pi}{2} - \epsilon_0)$, then Lemma \ref{lem-lagangleformula} tells us that $\eta(l)$ is a union of graphs over the $x$-axis.
\end{remark}

Using the standard results on the difference between tensor norms with respect to different metrics in Appendix \ref{app-comparison}, we may relate the curvatures and Lagrangian angles of a Lagrangian with respect to $g$ and $g_0$.

\begin{proposition}\label{prop-curveestimates}
    Suppose we are in the setting of Proposition \ref{prop-curveequivalence}. Then, for any $\varepsilon$ there exists $C > 0$, $r_1<r$ not depending on $L$ such that for any $w \in P_v\cap \mathcal{T}_{r_1}$ there is the following relationship between the curvatures and Lagrangian angles of $L$ and $l$ at $w$: 

     \begin{itemize}
        \item[a)] $|A^L|_{g} \, \leq \, C\dsing^{-1} \, + \, (1+\varepsilon)| \vec{k}^l |_{g_0}$, \quad $| \vec{k}^l |_{g_0} \, \leq \, C\dsing^{-1} \, + \, (1+\varepsilon)|A^L|_{g}$,
        \item[b)] $|H^L - H^L_0|_{g} \, = \, |H^L - (\vec k^l - (k-1)\frac{l^\perp}{\rho^2})|_{g} \, \leq C(1 + \dsing|A|_{g_0})$,
        \item[c)] $|\theta -  \theta_0| \, = \, |\theta - (\arg_0(l') + (k-1)\arg_0(l))| \, \leq \, C\dsing$
     \end{itemize}

     where:
     \begin{itemize}
         \item $\rho:U_{r_1}\to (0, r_1)$ denotes the distance to the singular orbit with respect to the metric $g_0$,
         \item $\vec k^l$ denotes the curvature of $l$ in $P_v$
         \item $H^L, H^L_0$ denote the mean curvature of $L$ with respect to $g, g_0$ respectively,
         \item $\theta, \theta_0$ denote the Lagrangian angles of $L$ with respect to the Calabi--Yau structure $\Omega$ and flat Calabi--Yau structure $\Omega_0 = \Omega(z)$ respectively.
     \end{itemize}
    
\end{proposition}
\begin{proof}
    For the estimates, fix $\varepsilon>0$. For each $r_1 < r$, we denote $\delta(r_1) := |g - g_0|_{C^0(Y_{r_1},g_0)}$, and note that since $g = g_0$ at $z$, this quantity tends to zero as $r_1 \to 0$. Furthermore, there exists $C_1$ such that $|\nabla^{g_0}\widetilde g|_{g_0} \leq C_1$ on $U_r$. We first consider $a)$. Note that since $L$ is locally the product of the $g_0$-flat factor $\mathcal{T}$ with $\check L$, we have $|A^{L}_{g_0}|_{g_0} = |A^{\check L}_{g_0}|_{g_0}$. Furthermore, for $r_1$ sufficiently small, we have:
    \begin{align}
        |A^{\check L}_{g_0}|_{g_0} \, &= \, |A^L_{g_0} - A^L + A^L|_{g_0} \notag \\
        &\leq \, C(n)(\delta(r_1)|A_{g_0}^L|_{g_0} + C_1) \, + \, |A^L|_{g_0} && \text{(by Prop. \ref{prop-sffcomparison})} \notag\\
        \implies  |A_{g_0}^{\check L}|_{g_0} \, &\leq \, C(n,C_1) \, + \, (1+\tfrac{\varepsilon}{2} )|A^L|_{g_0} \notag\\
        &\leq \, C(n,C_1) + (1+\tfrac{\varepsilon}{2})(1 + C(n)\delta(r_1))^{\frac{1}{2}}|A^L|_g && \text{(by Prop. \ref{prop-tensorcomparison})}\notag \\
        &\leq \, C(n,C_1) + (1+ \varepsilon)|A^L|_g. \label{eq-sffcomparison2}
    \end{align}
    By an identical argument we also find that for $r_1$ sufficiently small, $|A^L|_g \leq C(n,C_1) + (1+\varepsilon)|A^{\check L
    }_{g_0}|_{g_0}$.
    
    Now, consider the $C_m$-invariant curve $l := \check L \cap P_v$, let $\mb T$ be the vector field on $\check L$ induced by a unit tangent field on $l$, and consider the vector fields $\{\mb e_1,\ldots,\mb e_k\} := \{ \rho(X_1),\ldots,\rho(X_{k-1}),\mb T \}$ for $X_1,\ldots,X_{k-1} \in \mathfrak{g}_z$. As in the proof of \cite[Prop.\ 4.13]{Wood2022}, we may choose the $X_i$ so that the set $\{\mb e_1,\ldots,\mb e_k\}$ is orthonormal at a point $w$. Denoting the components of $A^{\check L}_{g_0}$ in this basis by $h_{ijk}$, it follows precisely as in that proof that at $w$:
    \begin{equation}\label{eq-sffnormwrtg0}
        |A^{\check L}_{g_0}|^2_{g_0} \, = \, \sum_{i,j,p = 1}^{k} |h_{ijp}|_{g_0}^2  \, = \, |\vec k^l|_{g_0}^2 + 3(k-1)\frac{|l^\perp|_{g_0}^2}{|l|_{g_0}^4} \, + \, \sum_{i,j,p = 1}^{k-1}|h_{ijp}|_{g_0}^2,
    \end{equation}
    and that $|h_{ijp}|_{g_0}^2 \leq C\rho^{-2}$ (denoting by $\rho$ the $g_0$-distance to the origin in $V$) for some constant $C$ not depending on $w$ or $L$. We therefore have for $r_1$ sufficiently small:
    \begin{align*}
        |\vec k^l|_{g_0} \, &\leq \, |A^{\check L}_{g_0}|_{g_0} \, + \, C(n,C_1) \, + \, (1+\varepsilon)|A^L|_{g} &&\text{(by \eqref{eq-sffcomparison2})}\\
        &\leq \,C\dsing^{-1} \, + \, (1+\varepsilon)|A^L|_{g}  &&\text{(by Prop. \ref{prop-distancevolumecomparison})}\\
        |A^L|_g \, &\leq \, C(n,C_1) + (1+\varepsilon)|A^L_{g_0}|_{g_0}&&\text{(by \eqref{eq-sffcomparison2})}\\
        &\leq \, C(n,C_1) + (1+\varepsilon)|\vec k^l|_{g_0} &&\text{(by \eqref{eq-sffnormwrtg0})} \\ 
        &\leq \, C\dsing^{-1} \, + \, (1+\varepsilon)|\vec k^l|_{g_0} && \text{(by Prop. \ref{prop-distancevolumecomparison})}.
    \end{align*} 

    For b), the first equality is \cite[Proposition 4.13]{Wood2022}. For the estimate, by Taylor's theorem there exists $C$ such that $|g - g_0|_{g_0} \, \leq \, C\rho$. Then, 
    \begin{align*}
        |H_1 - H_0|_{g} \, &\leq  \, (1 \, + \, C\rho)|H_1 - H_0|_{g_0} && \text{ (by Prop. \ref{prop-tensorcomparison})}\\
        &\leq \, C(n) \, (\rho|A|_{g_0} \, + \, C_1) && \text{ (by Prop. \ref{prop-sffcomparison})}\\
        &\leq \, C(n,C_1) (1 + \dsing|A|_{g_0})\, . && \text{ (by Prop. \ref{prop-distancevolumecomparison}, \ref{prop-conesffestimate})}
    \end{align*}
        
    For c), note that since $\Omega$ is smooth, by Taylor's theorem (restricting $r$ if necessary) we may find a $C$ such that $|\Omega - \Omega_0| < C_1\rho$. At a point $z \in L$, we choose an orthonormal frame $\{e_1, \ldots, e_n\}$ of $T_z L$ with respect to $g_0$; denote by $\det(g)$ the determinant of the matrix of $g(z)$ in this frame. By taking $r$ smaller if necessary, there exists $C_2$ such that $|\sqrt{\det(g)} - 1| \leq C_2\rho$. Therefore, again by taking $r$ smaller if necessary, there exists $C$ such that:
    \begin{align*}
    e^{i(\theta - \theta_0)} \, &= \, \frac{\Omega(e_1, \ldots, e_n)}{\Omega_0(e_1, \ldots, e_n) \sqrt{\det{g}}}\\
    \implies \left|e^{i(\theta - \theta_0)}\sqrt{\det(g)} - 1\right| \, &\leq \, \frac{|\Omega(e_1, \ldots, e_n) - \Omega_0(e_1, \ldots, e_n)|}{\Omega_0(e_1, \ldots, e_n)} \, \leq \, C_1 \rho\\
    \implies \left| \sin(\theta - \theta_0) \right| \, &\leq \, C(C_1, C_2) \rho
    \end{align*}
    Finally, by again restricting $r$ so that when $\rho < r$, $|\sin(\theta - \theta_0)| < \frac{1}{2}$, the result follows.
\end{proof}

In the case where the orbit $\mathcal{O}_z \subset U_r$ is non-principal, it will be useful to distinguish between $G$-invariant Lagrangians $L \subset U_r$ which contain the non-principal orbit $\mathcal{O}_z$ and those that don't. For that reason we make the following definition:

\begin{definition}\label{def-principaltype}
    Given $z \in Z_{sing}\cup Z_{ex}$ and a symplectic slice neighbourhood $\phi:U_r \to Y_r$ around $z$, a Lagrangian submanifold $L \subset U_r$ is said to be \textit{of non-principal type} if $\mathcal{O}_z$ is non-principal and $z \in L$, and \textit{of principal type} otherwise.
\end{definition}

We note that if a $G$-invariant Lagrangian $L$ is of principal type then $L/G \cong \mathbb{R}$ or $S^1$, whereas if $L$ is of non-principal type then $L/G \cong [0,\infty)$ or $[0,1]$ (see Proposition \ref{prop-cohomone}). From the perspective of the curve $l = \widetilde L \cap P_v$ of Proposition \ref{prop-curveequivalence}, $L$ is of non-principal type precisely if $l$ contains the origin.

In the case we have a $G$-invariant Lagrangian $L \subset U_r$ of non-principal type, we can say more about the geometry of the symplectic slice neighbourhood and its $G$-invariant Lagrangians.

\begin{proposition}\label{prop-mis2}
    Let $\phi_r:U_r \to Y_r$ be a symplectic slice neighbourhood around $z \in Z_{sing}\cup Z_{ex}$, and take $v \in (\mu_V^{-1}(0)\cap V_r)\setminus\{0\}$. Let $L \subset U_r$ be a connected, embedded $G$-invariant Lagrangian of non-principal type. Then:
    \begin{itemize}
        \item[a)] The discrete group $C_m$ of Lemma \ref{lem-cm} satisfies $m=2$, and the curve $l := L \cap P_v$ is a connected $C_2$-invariant curve through the origin.
        \item[b)] The $A$-orbit $\Lambda$ of any straight line $\lambda$ through the origin in $P_v$ is a Lagrangian plane.
    \end{itemize}
\end{proposition}
\begin{proof}
Since $\mathcal{O}_z \subset L$ is a non-principal orbit, by Proposition \ref{prop-cohomone} part c) we know that $G_z / G_v$ is a sphere; in particular the $G_z$-orbit $\mathcal{O}_v^{G_z}$ of $v \in V \subset T_z M$ is a round sphere centred at the origin, which we denote $S$. By definition, the orbit $C_m \cdot v$ is then given by
\begin{equation}
    C_m \cdot v \, = \, \mathcal{O}_v^{G_z} \cap P_v \, = \, S \cap P_v,
\end{equation}
which must be $\emptyset$, $S^0$ or $S^1$. Since it is also a non-empty, discrete set, the only possibility is $S^0$; we therefore must have $C_m \cdot v = \{v, -v\}$ and $m=2$.

For b), consider the smooth manifold $\widetilde L \subset T_z M$, which contains the origin since $L$ is of non-principal type. The tangent space $T_O\widetilde L$ is an $A$-invariant Lagrangian plane, which intersects $P_v$ in a straight line - this straight line must be of the form $e^{i\phi}\lambda$. Writing $E := T_O\widetilde L \cap V$ , it follows that $\Lambda = \mathcal{T} \oplus e^{-i\phi}E$ is a Lagrangian plane.
\end{proof}

In the case of a $G$-invariant Lagrangian of principal type, we may bound the \textit{supremum} of the second fundamental form of our local Lagrangian $L \cap U_r$ in terms of the distance to the singular orbit:

\begin{proposition}\label{prop-sfflowerbound}
Let $z \in Z_{sing}$, and let $\phi:U_r \to Y_r$ be a symplectic slice neighbourhood around $z$. Then there are constants $C, c_{\dsing}>0$ such that for any properly embedded $L\subset U_r$ of principal type which has points with $\dsing<c_{\dsing}$, there is a $w\in L$ such that
\[ C \dsing^{-2} \, \leq \, |A^L(w)|^2 .\]
\end{proposition}
\begin{proof}
As in Propositions \ref{prop-sffoforbits} and \ref{prop-curveequivalence} we consider $L$ in the lifted neighbourhood $\widetilde{U}_r\subset T_zM$ and recall that we have metrics $g_0=g|_z$ and $\widetilde{g}=\Phi^*_r(g)$. We note that by definition $\dsing$ is the $\widetilde{g}$-distance to the singular orbit $\mathcal{O}_z$. Recall that $g_0$-distance to the origin is denoted $\rho$. We may fix a point $w\in \Phi^{-1}_r (L):=l$ which minimises $\rho$. At the point $w \in l \subset P_v$ satisfies $w^{\perp_{g_0}} = w$, where $\perp_{g_0}$ denotes projection to the $g_0$-normal bundle of $l$. Hence by \eqref{eq-sffnormwrtg0}
\[\sqrt{3(k-1)}\dsing^{-1} \leq |A^L_{g_0}|_{g_0} \ .\]
Applying Propositions \ref{prop-distancevolumecomparison}, \ref{prop-sffcomparison} and \ref{prop-tensorcomparison}, in a sufficiently small ball $B_\delta(0)\subset T_zM$, there are constants $c$ and $C$ (depending on the curvature of the metric) such that 
\[c\dsing^{-1}-C \leq |A^L_{g_0}|_{g_0} \ .\]
Hence, using Proposition \ref{prop-distancevolumecomparison} again, by restricting $\dsing$ to be sufficiently small we obtain the claim.
\end{proof}

This proposition shows in particular that a Lagrangian mean curvature flow which reaches the singular stratum must develop a finite-time singularity.

We now use a different perspective to obtain a sharper bound on the second fundamental form of the Lagrangian in terms of its mean curvature. This estimate will be vital to estimate the curvature along the flow in the next chapter.

\begin{lemma}\label{lem:curvEstFlowingL}
Let $L\subset Z$ be a $G$-invariant Lagrangian and let $q \in L\setminus Z_{sing}$. 
Then, at $q$ we have:
\[|A^L|^2\leq |H^L|^2+C(q)|H^L|+C(q)^2\]
where $C(q)= 4n(|A^\mathcal{O}|(q)+|A^Z|(q))$. 
\end{lemma}
\begin{proof}
Let $q\in L$ be an arbitrary point. Our aim is to compute in a local parametrisation about $q$. By the Picard-Lindel\"of theorem, there exists a unique smooth curve $\gamma:(-\delta, \delta)\to L$ with $\gamma(0)=q$ which is orthogonal to the orbits of $G$ and parametrised by arc-length. By \eqref{eq-mdecomposition}, away from the singular orbit we have $T_zZ=T\mathcal{O}_z\oplus \on{span}\{\dot \gamma, J\dot \gamma\}$, and so we define the unit normal to $\gamma$ by $\nu=J\dot{\gamma}$.

In service of proving the curvature estimate, we now use $\gamma_q$ to define a local parametrisation of $L$ about $q$. Let $\mathfrak{m} :=\mathfrak{g}_q^\perp$, and note that since $\mathcal{O}_q$ is not singular, $\mathfrak{m}$ has dimension $n-1$. For $X\in W$, $X\mapsto \exp (X) \cdot q$ locally parametrises the orbit $\mathcal{O}_{q}$. By smoothness of the action of $G$ and the fact that singular orbits are isolated in $Z$, there exists an $\e>0$ such that for all points $p\in B_\e(q) \cap L$ and $w\in \mathfrak{m}$, $\exp (X)\cdot p$ locally parametrises the orbit $\mathcal{O}_{p}$. Therefore, for $\delta$ sufficiently small and $B_\delta(0)\subset \mathfrak{m}$, we may locally parametrise $L$ by $F:(-\delta, \delta)\times B_\delta(0) \ra \mu^{-1}(0)$ where
\[F(s,X)=L_{\exp(X)}(\gamma(s)) .\]
Now, fix a basis $\{e_1, \ldots, e_{n-1}\}$ of $\mathfrak{m}$ so that with respect to the coordinates $x = x^i e_i$ on $\mathfrak{m}$, $g_{\mathcal{O}_q}(q) = \delta_{ij}$. Using the derivative formula for the exponential map (see for example \cite[Thm. 5.4]{hall_lie_2015}) and \eqref{eq-derivativeofaction}, we calculate the derivatives of $F$ in these coordinates to be
\begin{equation}\label{eq-paramderivs}
    F_s(s,X) \, = \, (L_{\exp(X)})_*(\dot \gamma(s)) \qquad F_i(s,X) \, = \, (L_{\exp(X)})_*\left( -\rho_{\gamma(s)}(\eta_X(e_i)) \right),
\end{equation}
where $\eta_X := \frac{1 - e^{-ad_X}}{ad_X} =\sum_{k=0}^\infty \frac{(-1)^k}{(k+1)!}(ad_{X})^k$. The second fundamental form is given by
\begin{equation}
    A^L(X,Y) \, = \, A^Z(X,Y) \, + \, B(X,Y)\nu \qquad \text{ for } X,\,Y \in TL,
\end{equation}
where $B(X,Y) := \langle \overline\nabla_X Y,\, \nu\rangle$. At the point $q$, we compute the components of $B$:
\begin{equation*}
    B_{ss} \, = \, \langle \overline\nabla_{\dot \gamma}\dot\gamma,\, \nu\rangle \, = \, \langle \vec\kappa(0),\, \nu\rangle, \qquad B_{ij} \, = \, \langle \overline\nabla_{F_i} F_j,\, \nu\rangle \, = \, \langle A^{\mathcal{O}_q}_{ij},\,\nu\rangle
\end{equation*}
where $\vec\kappa = \ddot\gamma = \kappa\nu$. In order to calculate the remaining components, we note that at $q$,
\begin{equation}
    F_i(s,0) \, = \, -\rho_{\gamma(s)}(e_i) \, = \, -J\overline\nabla \mu^{e_i} (\gamma(s)).
\end{equation}
As in Lemma \ref{lem:CurvatureAsLambda}, we observe that for any parametrisation $Y$ of $Z$, %we have that 
\begin{align}\label{eq-paramderividentities}
    \xi(e_k) = \mu^{e_k}(Y) \implies \, 0 = \overline\nabla \mu^{e_k} ,\,\,\,0 = \overline\nabla_{Y_j}\overline\nabla_{Y_i} \,\mu^{e_k} \, + \, \overline\nabla_{A^Z_{ij}}\,\mu^{e_k}, 
\end{align}
in particular we have that $\overline \nabla_{\dot\gamma} \overline\nabla_{\dot\gamma}\,\mu^{e_i} \, = \, -\langle \overline\nabla\mu^{e_i},\,{A^Z_{ss}}\rangle$. Using these identities, we calculate:
\begin{align*}
B_{si} \, &= \, \langle \overline\nabla_{\dot\gamma}F_i(s,0),\, \nu\rangle \, = \, -\langle J \overline \nabla_{\dot\gamma}\, \overline\nabla \mu^{e_i},\, J\dot\gamma\rangle \, = \, -\overline\nabla_{\dot\gamma} \overline\nabla_{\dot\gamma} \, \mu^{e_i}\, = \, \langle \overline\nabla \mu^{e_i}, \, A^Z_{ss} \rangle \, = \, \langle JF_i,\, A^Z_{ss}\rangle.
\end{align*}
We may now compute that at $q$:
\begin{align}
    |A^L|^2 \, &\leq \, |A^Z|^2 \, + \, |B|^2 \notag\\
    &= \, |A^Z|^2 \, + \, \kappa^2 \, + \, \left| \left\langle \nu,\, A^{\mathcal{O}_q}\right\rangle \right| \, + \, 2 \sum_{i=1}^{n-1} |\left\langle A^Z_{ss},\,JF_i \right\rangle|^2\notag\\
    &\leq \, \kappa^2 \, + \, 3|A^Z|^2 \, + \, |A^{\mathcal{O}_q}|^2. \label{eq-sffofL}
\end{align}
On the other hand, the mean curvature at $q$ is given by
\begin{align}\label{eq-meancurvatureofL}
    |H^L|^2 \, = \, |H^Z \, - \, A^Z(\nu, \,\nu)  + (\kappa + \langle H^\mathcal{O},\,\nu\rangle) \nu |^2 \, \geq \,  \kappa^2 \, + \, 2\kappa \langle H^\mathcal{O},\,\nu\rangle \, + \, \langle H^\mathcal{O},\,\nu\rangle^2.
\end{align}
By Young's inequality applied to the $\kappa\langle H^\mathcal{O},\,\nu\rangle$ term, we obtain
\begin{equation*}
    \kappa^2 \, \leq \, 2\left( |H^L| + \langle H^\mathcal{O},\,\nu\rangle^2 \right) \quad \implies \quad \kappa \leq 2\left( |H^L| + |\langle H^\mathcal{O},\,\nu\rangle|\right).
\end{equation*}
Substituting this back into \eqref{eq-meancurvatureofL} gives
\begin{equation*}
    \kappa^2 \, \leq \, |H^L|^2 - 2\kappa\langle H^\mathcal{O},\,\nu\rangle \, \leq \,  |H^L|^2 \, + \, 4|H^\mathcal{O}||H^L| \, + \, 4|H^\mathcal{O}|^2.
\end{equation*}
Hence, substituting this into \eqref{eq-sffofL} we have that
\begin{equation*}
    |A^L|^2 \, \leq \, |H^L|^2 \, + \, C|H^L| \, + \, C^2,
\end{equation*}
where $C := 4n(|A^\mathcal{O}| + |A^Z|)$, as required.
\end{proof}

Combining the results of this section, we may bound the second fundamental form of a Lagrangian in terms of $|H|$ and $\dsing$:

\begin{lemma}\label{lem:CurvatureEst-nomu}
For any $G$-invariant compact set $K \subset M$, there exists a constant $C= C(K)$ such that
\[|A^L|^2\leq |H^L|^2+C(\dsing^{-1}|H^L|+\dsing^{-2})\]
\end{lemma}
\begin{proof}
The result follows immediately from Lemmas \ref{lem-levelsetcurvature} and \ref{lem:curvEstFlowingL}.
\end{proof}

\section{Curvature Estimates on the Flow}\label{sec-estimates}

We now assume that $(L_t)_{t\in[0,T)}$ is an almost-calibrated Lagrangian mean curvature flow in $Z$. In this section, we derive bounds on the second fundamental form $|A|$ of $L_t$, as well as on its derivatives $|\nabla^k A|$, in terms of the distance $d_\on{sing}$ to the singular set. Throughout, we denote by $\ov \n$ the Levi--Civita connection on $M$ and by $\n$ the induced Levi--Civita connection on $L$. We start by establishing some evolution equations.

\begin{lemma}\label{lem:evolH}
    The curvature of $(L_t)_{t \in [0,T)}$ satisfies 
    \[ \left( \frac{d}{dt} - \Delta\right) |H|^2 \, = \, 2 H^\alpha H^\beta h_{\alpha i j }h^{i j}_{\,\,\,\,\beta} \, - \, 2|\nabla H|^2  \]
\end{lemma}

\begin{proof}
This follows from \cite[Lemma 2.3 and Lemma 2.4]{Smoczyk1996} along with standard tensor computations and properties of the Riemann curvature tensor in K\"ahler manifolds. 
\end{proof}

Suppose that $K$ is a given $G$-invariant compact set in $M$. Recall from Definition \ref{def-distancefunction} that $d_\on{sing}:\widehat{K}\ra \bb{R}$ is a smooth function on a larger set $\widehat{K}\supset {K}$.

\begin{lemma}\label{lem:evoldS}
There exists a constant $C_{d_\on{sing}}$ depending on $Z_{sing}$, $U_K$ and $M$ such that on $\widehat{K}$,
\[\left|\ho d_\on{sing} \right|\leq C_{d_\on{sing}}d_\on{sing}^{-1}, \qquad |\ov\n d_\on{sing}|\leq C_{d_\on{sing}}\ .\]
\end{lemma}
\begin{proof}
For a general function on the ambient space $M^{2n}$ we have that
\begin{equation}
\ho d_\on{sing} = -g^{ij} (\ov\n)^2_{X_iX_j}d_\on{sing}\ .\label{eq:evolgenambient}
\end{equation}

Let $z\in Z_{sing}$ and suppose $Y:U \ra Z_{sing}$ be a parametrisation (given by Gaussian local coordinates) of $Z_{sing}$ with $z\in \on{Im}(Y)$ (note that $Z_{sing}$ is a smooth manifold by Theorem \ref{thm-symplecticslice}). Let $\nu_1, \ldots, \nu_M$ be a local orthonormal frame for the normal space to $Y$. We define the local map $Z:U_T\times \bb{R}^K\ra M^{2n}$ by
\[Z(x,y) = \exp_{Y(x)}\left(\sum_{i=1}^Ky^i\nu_i\right)\ .\]
Restricted to some open set $U_T\times U_N$, this is a smooth parametrisation of a neighbourhood of $z$ in $M^{2n}$, and we pull back the metric $\check{g} = Z^*g$ and write $\check{\Gamma}_{\alpha\beta}^\gamma$ for the Christoffel symbols of this metric. Both of these functions are smooth and bounded. As geodesics are locally minimising then, possibly restricting $U_N$ further, we have that $d_\on{sing}=\sqrt{\sum_{i=1}^K (y^i)^2}=:|y|_{\on{Euc}}$. Therefore,  
\[\ov\n_{\pard{}{x^i}} d_\on{sing} = 0, \qquad \ov\n_{\pard{}{y^i}} d_\on{sing}=\frac{y^i}{|y|_{\on{Euc}}}\]
where we note that $|y|^{-2}_{\on{Euc}}y^iy^j\check{g}_{ij}=1$ by properties of the exponential map. We have that
\[\ov\n^2_{\pard{}{x^i} \pard{}{x^j}} d_\on{sing}=\ov\n^2_{\pard{}{x^i} \pard{}{y^j}} d_\on{sing}=0, \qquad \ov\n^2_{\pard{}{y^i} \pard{}{y^j}} d_\on{sing} = \frac{1}{|y|_{\on{Euc}}}\left(\delta_{ij} - \frac{y^iy^j}{|y|_{\on{Euc}}^2}\right)+\check{\Gamma}_{\pard{}{y^i}\pard{}{y^j}}^{\pard{}{y^k}}\frac{y^k}{|y|_{\on{Euc}}}\ .\]
an hence
\[|\ov{\n}^2d_\on{sing}|_{\check{g}}\leq Cd_\on{sing}^{-1}\]
in $Z(U\times V)$. Repeating on a finite cover of $Z_{sing}$, we see that $|\ov\n^2 d_\on{sing}|_{\ov{g}}<C_1d_\on{sing}^{-1}$ is bounded on $W$ an open set containing $Z_{sing}$. As $d_\on{sing}$ is uniformly smooth on $\ov{M}^{2n}\setminus W$, on this region $|\ov \n^2 d_\on{sing}|_{\ov{g}}<C_2<d_\on{sing}^{-1}C_3$. The claim now follows by taking $C_{d_\on{sing}}=\max\{C_1, C_3\}$. 
\end{proof}

\subsection{Curvature Estimates}

\begin{proposition}[Curvature estimates on the flow]\label{prop:CurvatureEstimate}
Suppose that $L_0\subset Z_{prin}$ is almost calibrated and $G$-invariant with $\theta\in(-\frac \pi 2+\e_0, \frac \pi 2 -\e_0)$ and suppose that $T>0$ is the first singular time of the flow and $K$ and $\widehat{K}$ are as above. Then there exists a constant $C=C(\mu, \e_0, K, \widehat{K})$ such that at any point in $L_t$  for $0<t<T$, 
\[|A|^2\leq Cd_\on{sing}^{-2}\min \left\{\frac{1+t}{t}, 1+\sup_{L_0} d_\on{sing}^2|A|^2\right\} \ .\]
\end{proposition}

This essentially follows from similar arguments to those used first for graphical mean curvature flow by Ecker and Huisken \cite{Ecker1991}. 
\begin{proof}
Let $\phi$ be a smooth nonnegative bounded function with compact support $\widehat{K}$ such that $\phi=1$ on $K$. 
We first consider
\[\gamma = d_\on{sing}^2|H|^{2}f(\t)\phi^p\]
where $p>0$ and $f>0$ are to be chosen. In the following computations, $C$ will be a constant which changes from line to line depending on $\mu, K, \widehat{K}$ unless otherwise stated. Using Lemma \ref{lem:evolH} and Lemma \ref{lem:CurvatureEst-nomu}, at a point with $H\neq 0$ we have that 
\begin{align*}
\ho |H|^2 &= 2H^iA_{iab}A^{ab}_jH^j - 2|\n H|^2 \\
&\leq 2|H|^2|A|^2 - 2|\n H|^2\\
&\leq 2|H|^4+C|H|^2(|H|d_\on{sing}^{-1}+d_\on{sing}^{-2}) - 2|\n|H||^2\ .
\end{align*}
We also note that $\left|\ho \phi\right|\leq C$ (which follows from the equivalent of \eqref{eq:evolgenambient}) and recall the evolution estimate of $d_\on{sing}$ from Lemma \ref{lem:evoldS}.

Suppose that we are at an increasing maximum of $\gamma$. Then we are at an increasing maximum of $\log \gamma$ and
\begin{align*}
0&\leq \ho \log \gamma\\
&\leq \frac{1}{|H|^2}\ho |H|^2 +|\n\log |H|^2|^2+\frac{f'}{f}\ho \t -\left(\frac{f''}{f}-\frac{(f')^2}{f^2}\right)|\n \t|^2\\
&\qquad\qquad +\frac{1}{\phi^p}\ho \phi^p +\frac{|\n \phi^p|^2}{\phi^{2p}}+\frac{1}{d_\on{sing}^2}\ho d_\on{sing}^2 + \frac{|\n d_\on{sing}^2|^2}{d_\on{sing}^4}\\
&\leq \left(2+\frac{(f')^2}{f^2}-\frac{f''}{f}\right)|H|^2+\frac{1}{2}|\n\log |H|^2|^2+C(|H|d_\on{sing}^{-1}+d_\on{sing}^{-2}) +\frac{Cp}{\phi}+\frac{|\n \phi^p|^2}{\phi^{2p}}+\frac{C}{d_\on{sing}^2}
\end{align*}
As we are at a maximum $\n \log |H|^2 =-\n(\log f+\log \phi^p+\log d_\on{sing}^2)$, and so 
\begin{align*}
0&\leq \left(2+\frac{(f')^2}{f^2}-\frac{f''}{f}\right)|H|^2+\frac{1}{2}|\n(\log f+ \log \phi^p+\log d_\on{sing}^2)|^2+ C(|H|d_\on{sing}^{-1}+d_\on{sing}^{-2}) \\
&\qquad +\frac{pC}{\phi}+\frac{|\n \phi^p|^2}{\phi^{2p}}+\frac C {d_\on{sing}^2}\\
&\leq \left[2+(1+\frac 1 {2}(1+\d))\frac{(f')^2}{f^2}-\frac{f''}{f}\right]|H|^2\\
&\qquad + C(|H|d_\on{sing}^{-1}+(1+\delta^{-1})d_\on{sing}^{-2})+\frac{pC}{\phi}+p^2(1+\frac 1 {2}(1+\d^{-1}))\frac{|\n \phi|^2}{\phi^{2}}\ .
\end{align*}
We consider the square bracket. Set $q=\frac {1+\d} {2}$. 
We have
\[(f^{-q})'' = -q(f^{-q-1}f')' = qf^{-q}\left((q+1)\frac{(f')^2}{f^2} - \frac{f''}f\right)\]
so the square bracket above may be written $2+q\Psi''\Psi^{-1}$, where $\Psi=f^{-q}$. 
For some $a>0$ to be determined, we solve
\[0=2+2a+\frac{\Psi''}{q\Psi}\qquad \iff\qquad (1+\delta)(1+a)\Psi+\Psi''=0\ .\]
We see that solutions to this ODE are given by $\Psi(\theta)=\cos(\sqrt{(1+\delta)(1+a)}\theta)$, or
\[f(\theta) = \frac{1}{\cos^\frac{1+\d}{2}(\sqrt{(1+\delta)(1+a)}\theta)}\ .\]
Define $\tilde{\epsilon_0}\in [0,1]$ by $\frac\pi 2 \tilde{\e_0}=\e_0$. 
We set $\delta=a=\tfrac{1-\frac{\tilde{\e_0}}{2}}{1-\tilde{\e_0}}-1>0$  so that 
\[|\sqrt{(1+\delta)(1+a)}\theta|<\left(1-\frac{\tilde{\e_0}}{2}\right)\frac \pi 2\] 
so $f$ is smooth.  In this case, we have that at a maximum
\begin{equation} 2a |H|^2\leq C(\delta)(|H|d_\on{sing}^{-1}+d_\on{sing}^{-2})+\frac{C(\delta)}{\phi^p}+p^2C(\delta)\frac{|\n \phi|^2}{\phi^{2}}\ .\label{eq:fromevolgamma}\end{equation}
Using Young's inequality, this implies that at an increasing maximum of $\gamma$, 
\[\gamma=|H|^2f(\theta)d_\on{sing}^2\phi^p\leq C(\e_0)(1+p^2\phi^{p-2})\ .\]
Hence, choosing $p=3$ we have that on $K$,
\[|H|^2\leq d_\on{sing}^{-2}\max\left\{C(\e_0), \sup_{L_0} d_\on{sing}^2|A|^2\right\} \ .\]

To include the initial data independent estimate, we include a time dependent parameter $\tau=\frac{t}{1+t}=1-\frac{1}{1+t}$. This has $\tau'=\frac{1}{(1+t)^2}$ and $\log(\tau)'=\tau' \tau^{-1}=\frac{1}{1+t}<1$. If we repeat the above argument but with $\gamma$ replaced with $\tilde{\gamma}=\gamma \tau$ then in the evolution of $\log (\tilde\gamma)$ is at most $\tau'\tau^{-1}<1$ larger than the evolution of $\gamma$. Hence the same argument goes through to yield
\[|H|^2\leq C(\e_0)d_\on{sing}^{-2}\frac{t}{1+t} \ .\]

\end{proof}

\subsection{Higher Curvature Estimates}

Finally, we extend Proposition \ref{prop:CurvatureEstimate} to higher order estimates. We require the following evolution equation for the derivatives of the second fundamental form, $A$:

\begin{lemma}\label{lem:evolnablakA}
The derivatives of the second fundamental form satisfy an evolution equation evolution which may be estimated by
\begin{flalign*}\ho |\n^k A|^2 &\leq  -2|\n^{k+1}A|^2+C\sum_{\substack{ a+b+c= k\\ a,b,c\geq 0}}|\n^a A||\n^b A| | \n^{c} A||\n^k A|\\
&+C\sum_{\substack{0\leq m\leq k+1\\a_i\in \bb{Z}, \ 0\leq a_1\leq a_2\leq \ldots \leq a_m\\ 0\leq b= k+1-m -\sum_{i=1}^m a_i}}|\n^{a_1} A||\n^{a_2} A|\ldots|\n^{a_m} A||\n^k A||\ov{\n}^b \ov{R}|\ .
 \end{flalign*}
where $C=C(n,k)$.
\end{lemma}
\begin{proof}
    This follows an identical process to that used in \cite[Section 7]{Huisken1984}, where we use the higher codimensional evolution equations from \cite[top of p369]{AndrewsBaker}. The terms on the last line come from keeping track of Riemann curvature tensors coming from derivative interchange in this process.
\end{proof}

\begin{proposition}\label{prop:HigherEstimates}
 Suppose that ${M}$ has bounded geometry and the assumptions of Proposition \ref{prop:CurvatureEstimate} hold. Then, for all $k\in \mathbb{N}$, there exists a constant $C_k=C_k(n,k,M)$ such that
 \[|\n^k A|^2 d_\on{sing}^{2+2k}\leq C_k\min\left\{\frac{1+t}{t}, C(L_0)\right\}\ ,\]
 where $C(L_0)$ is a constant depending on up to the $k^\text{th}$ derivative of $A$ at time $t=0$.
\end{proposition}
\begin{proof}
 The case $k=0$ is contained in Proposition \ref{prop:CurvatureEstimate}. Suppose that the above estimate holds for every derivative of $A$ up to and including $k$. We now prove this for $k+1$. Throughout we will use $C$ as a constant which may change from line to line but depends only on $n, k$ and ${M}$.

 From Lemma \ref{lem:evolnablakA}, bounded geometry and our inductive hypothesis, we see that
 \begin{flalign*}
 \ho |\n^k A|^2 
&\leq  -2|\n^{k+1}A|^2 +Cd_\on{sing}^{-(2k+4)}\\
 \ho |\n^{k+1} A|^2
&\leq-2|\n^{k+2}A|^2 +C|\n^{k+1} A|^2d_\on{sing}^{-2}+Cd_\on{sing}^{-(k+4)}|\n^{k+1} A|\ .
 \end{flalign*}
 Hence writing $a_k=|\n^k A|d_\on{sing}^{k+1}$, Lemma \ref{lem:evoldS} implies that
 \begin{flalign*}
 \ho a_k^2 &\leq  -2|\n^{k+1}A|^2d_\on{sing}^{2k+2} +Cd_\on{sing}^{-2}+C|\n^{k+1} A|d_\on{sing}^{k-1}+Cd_\on{sing}^{-2}\\
 &\leq d_\on{sing}^{-2}\left[-\frac 32  a_{k+1}^2+C\right]\\
 \ho a_{k+1}^2 &\leq-2|\n^{k+2}A|^2 d_\on{sing}^{2k+4} +C|\n^{k+1} A|^2d_\on{sing}^{2k+2}+Cd_\on{sing}^{k}|\n^{k+1} A|\\
 &\qquad +Cd_\on{sing}^{2k+3}|\n^{k+2}A||\n^{k+1}A|+C|\n^{k+1} A|^2 d_\on{sing}^{2k+2}\\
 &\leq d_\on{sing}^{-2}\left[-a_{k+2}^2 +C(1+a_{k+1}^2)\right]\ .
 \end{flalign*}
We define $f= a_{k+1}^2(\Lambda+ a_k^2)$ for some $\Lambda>0$ to be determined later. We compute that
 \begin{flalign*}
  \ho f 
  &\leq d_\on{sing}^{-2}\left[ - (\Lambda +a_k^2)a_{k+2}^2-\frac 32 a_{k+1}^4+C(\Lambda +a_k^2)(1+a_{k+1}^2)+Ca_{k+1}^2\right]-2\ip{\n a_{k+1}^2}{\n a_k^2}\\
    &\leq d_\on{sing}^{-2}\left[ - \Lambda a_{k+2}^2-\frac 32 a_{k+1}^4+C(\Lambda +1)(1+a_{k+1}^2)\right]-2\ip{\n a_{k+1}^2}{\n a_k^2}\ .
 \end{flalign*}
Using Young's inequality, we estimate
\begin{flalign*}
-2\ip{\n a_{k+1}^2}{\n a_k^2}
 &\leq C |\n^{k+2} A||\n^{k+1} A|^2|\n^kA|d_\on{sing}^{4k+6}+C|\n^{k+2}A||\n^{k+1}A||\n^k A|^2d_\on{sing}^{4k+5}\\
 &\qquad +C|\n^{k+1}A|^3|\n^k A|d_\on{sing}^{4k+5}+|\n^{k+1}A|^2|\n^k A|^2 d_\on{sing}^{4k+4}\\
 &= Cd_\on{sing}^{-2}[a_{k+2}a_{k+1}^2a_k +a_{k+2}a_{k+1}a_k^2 +a_{k+1}^3a_k+Ca_{k+1}^2a_k^2 ] \\
  &\leq  d_\on{sing}^{-2}[\Lambda a^2_{k+2} +\frac{C}{\Lambda}a_{k+1}^4+\frac{C}{\Lambda}a_{k+1}^2 +\frac 14 a_{k+1}^4+Ca_{k+1}^2] \ .
\end{flalign*}
Putting these estimates together we have that
 \begin{flalign*}
  \ho f &\leq d_\on{sing}^{-2}\left[ -\left(1+\frac 14-\frac{C}{\Lambda}\right) a_{k+1}^4+C(\Lambda +1+\Lambda^{-1})(1+a_{k+1}^2)\right]\ .
 \end{flalign*}
So by choosing $\frac{C}{\Lambda}<\frac 18$ and applying Young's inequality again we have,
 \begin{flalign*}
  \ho f &\leq d_\on{sing}^{-2}\left[ -\left(1+\frac 18\right) a_{k+1}^4+C(1+a_{k+1}^2)\right]\\
  &\leq d_\on{sing}^{-2}\left[ - a_{k+1}^4+C\right]\ .
 \end{flalign*}
 Let $\phi$ be a cutoff function, as in Proposition \ref{prop:CurvatureEstimate}. Then we have that at any increasing maximum of $f\phi$,
 \begin{flalign*}
 0&\leq \ho f\phi =\phi \ho f + f\ho \phi -2\ip{\n f}{\n \phi}\\
 &=\phi \ho f + f\ho \phi +2f|\n \phi|^2\\
 &\leq \phi d_\on{sing}^{-2}\left[C-a_{k+1}^4\right]+Cf\\
 &\leq \phi d_\on{sing}^{-2}\left[C-cf^2\right]+Cf\ .
 \end{flalign*}
 for some $c>0$ depending only the estimates in the inductive hypothesis.
 Hence at such a maximum
 \[(f\phi)^2\leq \phi^2 C+Cf\phi d_\on{sing}^2\leq C(f\phi) +C\]
which implies that $f\phi$ is bounded. Hence $f\phi$ is bounded by its initial data by the maximum principle. 

Similarly, multiplying this by $\tau(t)=\frac{t}{1+t}$, at an increasing maximum of $\tau f \phi$ we have
 \begin{flalign*}
 0&\leq \ho f\phi \tau \\
 &\leq \tau \phi d_\on{sing}^{-2}\left[C-cf^2\right]+C\tau f+ \frac{f\phi}{(1+t)^2} \ .
 \end{flalign*}
 We obtain that at such a point,
  \[(\tau f\phi)^2\leq C(\tau f\phi) +C\ .\]
  Hence, the initial-data independent estimate follows as claimed.
\end{proof}

This implies uniform $C^k$ bounds on the geometry of the spacetime track of the flow away from the singular set, which will be useful for our blowup arguments in the next section.

\begin{corollary}\label{cor:SpacetimeCurvatureEsts}
    Let $\widehat{L}$ be the space-time track of $L_t$ in $M\times [0,T)=:\widehat{M}$ where we endow $\widehat{M}$ with the product metric $\widehat{g}=g+dt^2$. Then for any $\delta>0$, $\tau\in (0,T)$ 
    there exists $\widetilde{C}_k =\widetilde{C}_k(\delta, \mu, M, K, \widehat{K}, \sup_{\widehat{K}}|A|^2,\ldots, \sup_{\widehat{K}}|\n^{2(k+2)} A|^2)$ and $\widetilde{C}^\tau_k =\widetilde{C}_k^\tau(\delta, \mu, M, K, \widehat{K}, \tau)$ such that the second fundamental form $\widehat{A}$ of $\widehat{L}$ satisfies
    \[\sup_{\{(x,t)\in\widehat{L}\cap K:d_\on{sing}(x)>\delta\}}|\widehat{\n}^k \,\widehat{A}|^2_{\widehat{g}}<\widetilde{C}_k\ ,\]
    and
    \[\sup_{\{(x,t)\in\widehat{L}\cap K:d_\on{sing}(x)>\delta, t>\tau\}}|\widehat{\n}^k\, \widehat{A}|^2_{\widehat{g}}<\widetilde{C}_k\ .\]
\end{corollary}

\begin{proof}
    The tangent space of $\widehat{L}$ is spanned by $X_i$ and $\mathbf{H}+\partial_t$. We have that the projection to $\widehat{N}\widehat{L}$ is therefore given for a spatial vector $Z \in TM$ by
    \[\Pi(Z)=Z^\perp - \ip{Z}{\mathbf{H}}\frac{\mathbf{H}+ \partial_t}{|\mathbf{H}|^2 +1}\ ,\]
    and the induced metric is given by
    \[\widehat{g}=g+(1+|\mathbf{H}|^2)dt^2\ .\]
    Hence 
    \[\widehat{A}_{ij} = \Pi(A_{ij}), \qquad \widehat{A}_{it}=\Pi(\n_i^\perp \mathbf{H}), \qquad \widehat{A}_{tt}=\Pi(\n_t^\perp \mathbf{H})\ .\]
    Lemma \ref{lem:evolnablakA} implies that $\n^\perp_t A\leq A*A*A+\n^2 A + \n A *\n A$. We see that $|\widehat{A}|^2 \leq C(|A|, |\n A|, |\n^2 A|)$. An induction argument using Lemma \ref{lem:evolnablakA} implies that \linebreak$|\widehat{\n}^l\widehat{A}|^2 \leq C(|A|, |\n A|,\ldots |\n^{2(1+l)} A|)$. The statement now follows from Proposition \ref{prop:HigherEstimates}.
\end{proof}

\section{Proofs of the Main Theorems}
\label{sec-proofs}
We now use the structures described in sections \ref{sec-structure} and \ref{sec-cohomone}, the estimates of section \ref{sec-estimates} and the monotonicity formula to analyse singularities of cohomogeneity-one almost-calibrated Lagrangian mean curvature flow.

\subsection{Setup and Notation}

We will assume that $(M,g,J,\omega,\Omega)$ has bounded geometry, in the sense of Definitions \ref{def-boundedgeometry}, and note that by the Bishop-Gromov volume comparison theorem, $M$ has polynomial volume growth in the sense of Definition \ref{def-polyvolgrowth}.

Fix $z \in Z_{sing}$, and define the spaces $\mathcal{T} := T_{z} \mathcal{O}_{z}$, $W := J\mathcal{T} \leq T_{z} M$, $V := (\mathcal{T} \oplus J\mathcal{T})^\perp \leq T_{z} M$. Define $k \in \mathbb{N}$ so that $\text{dim}(\mathcal{T}) = n-k$, $\text{dim}(V) = 2k$. 

\subsubsection{The Nash Embedding}

We use the Nash embedding theorem stated in Proposition \ref{prop:embeddingexists} to smoothly embed our Calabi--Yau manifold $\iota:M\to \mathbb{R}^N$ with uniform curvature estimates and bounded distance ratios; we therefore have $g = \iota^* g_{\bb{R}^N}$. This will allow us to apply the Huisken monotonicity formula in Appendix \ref{app-monotonicity}, and its corollaries. 

For convenience, we will assume without loss of generality that $\iota(z) = O \in \mathbb{R}^N$. We will sometimes also abuse notation and view $M$ and its subsets directly as subsets of $\mathbb{R}^N$.

\subsubsection{The Symplectic Slice Neighbourhood} Choose a symplectic slice $\phi_{r_0}:  U_{r_0} \to Y_{r_0}$ around $z$, and consider the lifted slice map $\Phi_{r_0}: \widetilde U_{r_0} \to M$ as in Proposition \ref{prop-linearisedslice}, where $r_0$ is chosen sufficiently small so that $\Phi_{r_0}:\widetilde U_{r_0} = \mathcal{T}_{r_0}\oplus W_{r_0} \oplus V_{r_0} \to U'_{r_0}$ is a diffeomorphism.  We will reduce $r_0$ further throughout this section when necessary. Objects and maps associated with the lifted slice neighbourhood $\widetilde U_{r_0} \subset T_{z}M$ will be marked with a tilde.

Recall from Remark \ref{rmk-levelsetsmatch}, that the affine action $A := G_{z} \ltimes \mathcal{T} \circlearrowright T_{z} M$, with moment map $\mu_A:T_{z} M \to \mathfrak{a}^*$. Fixing $v \in \mu^{-1}_V(0) \setminus \{0\}$ and denoting by $P_v \subset \mu_V^{-1}(0)$ the complex line through $v$, by Lemma \ref{lem-affinezerolevelset} and equation \eqref{eq-levelsetsmatch} we have the level set equivalence
\begin{equation}\label{eq-affinelevelsetequivalence}
(\Phi_{r_0}^* \mu)^{-1}(\xi) = \widetilde \mu_{Y_{r_0}}^{-1}(\xi) = \mu^{-1}_A(0) \cap \widetilde U_{r_0} \, = \, (\mathcal{T} \times \mu^{-1}_V(0))\cap \widetilde U_{r_0} \, = \, (A \cdot P_v) \cap \widetilde U_{r_0}.
\end{equation}
We will consistently denote by $B_{r}$ the ball of $g_0$-radius $r$ in $P_v$.

\subsubsection{Rescaled Structures} To study blowups of our Lagrangian mean curvature flow, we will consider limits of rescalings of our spaces, as in Appendix \ref{app-blowups}. Recall that on $\widetilde U_{r_0}$ there are two important Calabi--Yau structures, defined in Remark \ref{rmk-twostructures}.

Firstly, for every $\lambda \in \mathbb{R}_{> 0}$ we define the rescaled structures (on $M$):
\begin{equation}
    g_{\lambda} := \lambda^2 g,\quad \omega_\lambda := \lambda^2 \omega,\quad \Omega_\lambda := \lambda^n \Omega.
\end{equation}
Recall the definition of $\Phi_{r_0}$ from Proposition \ref{prop-linearisedslice}. We define the convergence maps 
\begin{equation}\label{eq-convergencemapdefinition}
    \sigma_\lambda: \widetilde U_{\lambda r_0} \subset T_{z}M \to U'_{r_0} \subset M, \quad \sigma_\lambda := \Phi_{r_0} \circ s_{\lambda^{-1}},
\end{equation}
where $s_{\lambda^{-1}}$ denotes the linear scaling by $\lambda^{-1}$, and the pullbacks of the rescaled structures by the convergence maps (on $T_{z}M$):
\begin{equation}
    \widetilde g_{\lambda} := \sigma_\lambda^*(\lambda^2 g),\quad \widetilde \omega_\lambda := \sigma_\lambda^*(\lambda^2 \omega),\quad \widetilde \Omega_\lambda := \sigma^*_\lambda(\lambda^n \Omega).\label{eq-rescaledmetric}
\end{equation}
It is simple to check that we have convergence of the rescalings of $M$ to its tangent space in the Cheeger-Gromov sense (see Definition \ref{def-cheegergromov}):

\begin{lemma}
    For any sequence $\lambda_i \in \mathbb{R}_{\geq 0}$ diverging to infinity, the pointed Calabi--Yau manifolds $(M,g_{\lambda_i},\omega_{\lambda_i},J,\Omega_{\lambda_i}; z)$ converge to $(T_{z}M,g_0,\omega_0,J_0,\Omega_0;0)$ in the pointed $C^\infty$ Cheeger-Gromov sense, with convergence maps $\sigma_{\lambda_i}$. 
\end{lemma}

In particular, we have the locally smooth convergence $\widetilde g_\lambda := \sigma^*_\lambda(g_\lambda) \to g_0$ as $\lambda \to \infty$, and analogous convergences for the other structures.

The rescalings may also be viewed as ambient rescalings of the Nash embedding as follows. Define the \textit{lifted Nash embedding} by
\begin{equation}
    \widetilde \iota: \widetilde U_{r_0} \to \mathbb{R}^N, \quad \widetilde \iota := \iota \circ \Phi_{r_0},
\end{equation}
and similarly the \textit{rescaled lifted Nash embedding} by
\begin{equation}
    \widetilde \iota_\lambda : \widetilde U_{\lambda r_0} \to \mathbb{R}^N, \quad \widetilde \iota_\lambda := s_\lambda \circ \iota \circ \Phi_{r_0} \circ s_{\lambda^{-1}}.
\end{equation}
Then the pullback of the metric $g_{\mathbb{R}^N}$ under $\widetilde \iota_\lambda$ is equal to the rescaled metric on $\widetilde U_{\lambda R}$:
\begin{equation}
\widetilde g_\lambda := \sigma_\lambda^*(g_\lambda) \, = \, \widetilde \iota_\lambda^* (g_{\mathbb{R}^N}).
\end{equation} 

\subsection{Convergence of the Rescaled Flows $\widetilde L^i_s$}

We now consider an embedded, almost-calibrated LMCF $L_t \subset Z \subset M$ for $t\in[0,T)$. We also assume that $L_t$ has \textit{bounded area ratios} and \textit{polynomial mean curvature growth}, in the sense of Definitions \ref{def-boundedarearatios} and \ref{def-polynomialmcgrowth}. The Huisken monotonicity formula of Proposition \ref{prop-monotonicity} therefore holds for suitable test functions $f$, and more generally we may apply the other results of Appendix \ref{app-monotonicity}.

We will assume that $L_t$ forms a finite-time singularity at $(z,T)$. By Proposition \ref{prop:CurvatureEstimate}, it follows that $z\in \sing \subset Z \subset M\subset \bb{R}^N$. Let $\lambda_i \in \mathbb{R}_{\geq 0}$ be an increasing sequence with $\lambda_i\ra \infty$. 

In order to study the structure of the singularity, we consider the \textit{extrinsic} parabolic rescalings of $L_t$ about $z$ by factor $\lambda_i$, so that (as subsets of $\mathbb{R}^N$), 
\begin{equation}\label{eq-rescalings}
L^i_t : =\lambda_i\,\iota(L_{\lambda^{-2}_it+T}), \qquad Z^i=\lambda_i \,\iota(Z), \qquad M^i=\lambda_i\, \iota(M),
\end{equation}
where $t\in[-\lambda_i^{-2} T, 0)$. Inside the symplectic slice neighbourhood $\widetilde U_{r_0} \subset T_{z} M$, we may instead use the convergence maps \eqref{eq-convergencemapdefinition} to define the \textit{intrinsic} parabolic rescalings:
\begin{equation}\label{eq-intrinsicrescalings}
\widetilde L^i_t \subset \mu^{-1}_A(0) \cap \widetilde U_{\lambda_i r_0}, \quad \widetilde L^i_t := \sigma_{\lambda_i}^{-1}(L_{T + \lambda_i^{-2}t})
\end{equation}
which are related to the extrinsic rescalings via the isometric embedding $\widetilde \iota_{\lambda_i}: \widetilde U_{\lambda_i r_0} \to \mathbb{R}^N$: 
\begin{equation}\label{eq-extrinsicintrinsicrelationship}
    \widetilde \iota_{\lambda_i}(\widetilde L_t^i) = L^i_t \cap \widetilde \iota_{\lambda_i}(\widetilde U_{\lambda_i r_0}).
\end{equation}We recall by Proposition \ref{prop-doublylagrangian} that $\widetilde L^i_t$ are Lagrangian with respect to both $\widetilde \omega$ \textit{and} $\omega_0$.

\begin{remark}
    In this chapter, we will study limits of the rescalings $\widetilde L^i_t$, which are known as \textit{Type I blowups} or \textit{tangent flows}. It is more typical to use the standard exponential map $\exp_z : T_z M \to M$ in place of our map $\Phi_{r_0}$ when defining the above rescalings, but since $D_0\Phi_{r_0} = \mathrm{Id}$ this will not make a difference to the limiting flows (See Appendix \ref{app-blowups} for more details). Using $\Phi_{r_0}$ is cleaner in our case as it behaves well with respect to the group action and symplectic slice theorem, for example, the set corresponding to $Z$ is a fixed set along the rescalings due to equation \eqref{eq-affinelevelsetequivalence}.
\end{remark}

By Proposition \ref{prop-curveestimates}, by reducing $r_0$ if necessary we may assume that $\Phi_{r_0}^{-1}(L_t)$ is uniformly almost-calibrated with respect to the flat Calabi--Yau structure $\Omega_0$. Precisely, there exists $\epsilon_0 > 0$ such that, denoting by $(\theta_0)^i_t$ the Lagrangian angle of $\widetilde L^i_t$ with respect to $\Omega_0$,
\begin{equation} 
(\theta_0)_t, \,(\theta_0)^i_t \in \left(-\frac{\pi}{2} + \epsilon_0, \frac{\pi}{2} - \epsilon_0\right) \quad \text{for all } i \in \mathbb{N}, \, t \in [0,T). \label{eq-ACwrtflatCYstructure}
\end{equation}

By choice of scalings, $L_t^i$ remains a mean curvature flow inside $Z^i\subset M^i$. The monotonicity formula of Proposition \ref{prop-monotonicity} with Gaussian centred at $(0,0)$ yields
\begin{equation}
\ddt{}\left(e^{-\Lambda_i t}\int_{L^i_t} \Phi f dV\right) \leq -\frac {e^{-\Lambda_i t}} 2\int_{L^i_t}  \left|\mb{H}_{L_i}-\frac{x^\perp}{t}\right|^2 f\Phi dV+ e^{-\Lambda_i t}\int_{L_t^i} \Phi\ho f  dV \ .\label{eq:MonoRescaled}
\end{equation}
where $\Lambda_i :=  \frac 1 2\sup_{M^i}|\mb{H}_{M^i}|^2=\lambda_i^{-2} \frac{1}{2}\sup_{M}|\mb{H}_M|^2 \ra 0$. As in \cite{Neves2007}, the key to the blowup analysis will be the following statement:
\begin{lemma}\label{lem:TypeIIntegralEst}
For $L^i_t$ as above, for any $a<b<0$ and $R>0$
\[\lim_{i\ra\infty} \int_a^b\int_{L_t^i\cap B_R^{\mathbb{R}^N}} |\mb H|^2 +|x^\perp|^2 \,d\mathcal{H}^n dt=0\] 
\end{lemma}

\begin{proof}
We first integrate \eqref{eq:MonoRescaled} with $f=1$:
\begin{flalign*}\int_a^b\frac {e^{-\Lambda_i t}} 2\int_{L^i_t}  \left|\mb H_{L_i}-\frac{x^\perp}{t}\right|^2 \Phi dVdt &\leq e^{-\Lambda_i a}\int_{L^i_a} \Phi  dV-e^{-\Lambda_i b}\int_{L^i_b} \Phi  dV\\
&= \, e^{\Lambda a \lambda_i^{-2}}\int_{L_{\lambda_i^{-2}a + T}}\Phi_{(0,T)} dV \, + \, e^{-\Lambda b \lambda_i^{-2}}\int_{L_{\lambda_i^{-2}b + T}} \Phi_{(0,T)} dV.
\end{flalign*}
Since for $t\in[a,b]$, ${e^{-\Lambda_i t}}\geq{e^{-\Lambda_i b}}={e^{-\Lambda b \lambda_i^{-2}}}$, we have that as $i\ra \infty$,
\begin{flalign*}\int_a^b\int_{L^i_t}  \left|\mb H_{L_i}-\frac{x^\perp}{t}\right|^2 \Phi dVdt &\leq 2e^{\Lambda (b-a) \lambda^{-2}_i}\int_{L_{\lambda_i^{-2}a+T}} \Phi_{(0,T)} dV-2\int_{L_{\lambda_i^{-2}b+T}} \Phi_{(0,T)}  dV\ra 0.
\end{flalign*}
The monotonicity formula of Proposition \ref{prop-monotonicity} applied to the test function $f=\theta^2$ of \eqref{eq-lagangletestfn} implies that $\lim_{t\ra T} e^{\Lambda t}\int_{L_t} \Phi \theta^2$ has a unique limit. Furthermore, \eqref{eq:MonoRescaled} with the same $f$ gives
\begin{flalign*}2 \int_a^b e^{-\Lambda_i t}\int_{L^i_t}  \left|\mb H_{L_i}\right|^2 \Phi dVdt &\leq e^{-\Lambda a \lambda^{-2}_i}\int_{L_{\lambda_i^{-2}a+T}} \Phi_{(0,T)} \theta^2 dV-e^{-\Lambda b \lambda^{-2}_i}\int_{L_{\lambda_i^{-2}b+T}} \Phi_{0,T)}  \theta^2dV,
\end{flalign*}
and so estimating as before, and using the existence of a unique limit, we have that
\begin{flalign*}\int_a^b\int_{L^i_t}  \left|\mb H_{L_i}\right|^2 \Phi dVdt &\leq \frac{1}{2}  e^{\Lambda (b-a) \lambda^{-2}_i} \int_{L_{\lambda_i^{-2}a +T}} \Phi_{(0,T)} \theta^2 dV-\frac{1}{2}\int_{L_{\lambda_i^{-2}b+T}} \Phi_{(0,T)}  \theta^2dV\ra 0\ .
\end{flalign*}
As for $t\in[a,b]$, $\int_{L^i_t} |\mb H|^2+|x^\perp|^2dx\leq C(a,b)\int_{L^i_t} |\mb H|^2+|\mb H-\frac{x^\perp}{t}|^2dx$ by Young's inequality, the claimed limit holds after intersecting with $B_R^{\mathbb{R}^N}$ and estimating $\Phi$ below by a constant.
\end{proof}

This lemma, along with the curvature estimates of Proposition \ref{prop:CurvatureEstimate} and Proposition \ref{prop:HigherEstimates}, show that the rescalings converge smoothly to a union of special Lagrangian cones away from the singular set. For this theorem, recall the special Lagrangian cone $\Sigma_{l,\overline\theta} \subset \mu^{-1}_A(0) \subset T_zM$ defined in Proposition \ref{prop-splagsinTzM} / Proposition \ref{prop-AinvariantSL} for each $l \in \mathbb{Z}$ and $\overline\theta \in \mathbb{R}$.

\begin{theorem}\label{thm-theoremA}
    Assume $L_t \subset Z$ is an almost-calibrated Lagrangian mean curvature flow, forming a singularity at $z \in Z_{sing}$. Assume that $L_t$ has bounded area ratios and polynomial mean curvature growth, in the sense of Definitions \ref{def-boundedarearatios} and \ref{def-polynomialmcgrowth}.
    
    Then there exist finite sets $
    \{\overline \theta_1, \ldots \overline \theta_p\}\subset \mathbb{R}$, $\{m_1, \ldots, m_p\} \subset \mathbb{Z}_{>0}$ and $\{l_1, \ldots, l_p\} \subset \mathbb{Z}$ of angles, multiplicities and integers respectively, such that the following is true:
    
    After passing to a subsequence, the rescalings $\widetilde L^i_t \subset T_{z}M$ as defined in \eqref{eq-intrinsicrescalings} converge smoothly graphically in the sheeted sense locally away from $\mathcal{T} \times \{0\} \times \{0\}$ to $\{\Sigma_{l_1, \overline\theta_1}, \ldots, \Sigma_{l_p, \overline\theta_p}\}$ with multiplicities $\{m_1, \ldots, m_p\}$ for all $t$. {Here the $\Sigma_{l_i, \ov{\theta}_i}$ are as in Proposition \ref{prop-splagsinTzM}.}
\end{theorem}

\begin{proof}
    By the space-time track curvature bounds of Proposition \ref{cor:SpacetimeCurvatureEsts}, the flows $(\widetilde L^i_t)_{t \in [-\lambda_i^2T,0)} \subset T_z M \times (-\infty,0)$ have uniformly bounded curvatures and curvature derivatives on compact spacetime subsets away from $\mathcal{T}\times\{0\} \times\{0\}$. Furthermore, Corollary \ref{cor-boundedarearatios} implies uniformly bounded area on any compact spacetime subset. For $R > 0$, define the open spacetime domain 
    \[D_R := (\widetilde U_R \setminus \mathcal{T} \times \overline W_{R^{-1}} \times \overline V_{R^{-1}}) \times (-R,-R^{-1}) \subset T_z M \times (-\infty, 0)\] (where $W_r, V_r$ denote open balls in $W, V$ of radius $r$ as usual). Note that this domain is relatively compact in $T_z M \times (-\infty, 0)$, and that the union of $D_R$ over all $R$ is $(T_z M \setminus \mathcal{T} \times \{0\} \times \{0\}) \times (-\infty, 0)$.
    
    Now fix a radius $R$. Viewing the space-time tracks $\widehat L_{i,R} := \left( \bigcup_{t \in [-\lambda_i^2T,0)}\widetilde L^i_t \right)\cap D_R$ as proper immersions in $D_R$ for sufficiently large $i$, we may apply \cite[Cor.\ 7.13]{breuning_immersions_2015} to conclude that, on passing to a subsequence, these immersions limit smoothly (with respect to a sequence of diffeomorphisms) to a proper, smooth immersion $\widehat f_R: \widehat L_R \to D_R$, and furthermore that the Hausdorff limit of the space-time tracks is the image of the immersion. Since the convergence is smooth, it follows that the immersion $\widehat f_R$ is Lagrangian on every time slice, and from Lemma \ref{lem:TypeIIntegralEst}, it follows that the image is a static special Lagrangian cone. It follows by properness that there exist connected special Lagrangian cones $\{\Sigma_1, \ldots, \Sigma_p\}$ and multiplicities $\{m_1,\ldots,m_p\}$ such that, defining $\widehat\Sigma_j := \Sigma_j \times (-\infty,0)$, $\widehat f_R$ is equivalent to the inclusion of the disjoint union of $m_j$ copies each of $\widehat \Sigma_j \cap D_R$.

    Now, apply the above to a sequence of radii $R_i \to \infty$ and take a diagonal sequence to ensure the above convergence for each $R_i$. Then, the limiting special Lagrangian cones and multiplicities must be the same for all $R_i$. We can conclude convergence of $(\widetilde L^i_t)_{t \in [-\lambda_i^2, 0)}$ in the graphical sheeted sense of Definition \ref{def-sheetedconvergence}
    to $\{\widehat \Sigma_1, \ldots, \widehat \Sigma_p\}$ with multiplicities $\{m_1, \ldots, m_p\}$. This in turn implies convergence in the same sense of the time slices $\widetilde L^i_t$.

    We now show affine invariance of the $\Sigma_j$. Since $L^i_t \subset \mu^{-1}(\xi)$, it follows from \eqref{eq-affinelevelsetequivalence} that $\Sigma_i \subset \mu^{-1}_A(0)$. Therefore $L_i$ is $A^\circ$-invariant by Corollary \ref{cor-affineinvariancecondition}, where $A^\circ$ is the connected component of the identity in $A$ - a finite index normal subgroup containing $\mathcal{T}$. To prove full $A$-invariance, we choose a finite set $\Lambda \subset G_{z}$ for which $\{\Lambda,\,A^\circ\}$ generates $A$, and note that since $\widetilde L^i_t$ is $G_{z}$-invariant it is in particular $\Lambda$-invariant, for all $i$ and $t$. By grouping the $\Sigma_j$ if necessary, it follows that each $\Sigma_j$ is $\Lambda$-invariant, and therefore $A$-invariant. It now follows by Proposition \ref{prop-AinvariantSL} that for each $j$ there exists $l_j \in \mathbb{Z}$, $\overline\theta_j \in \mathbb{R}$ for which $\Sigma_j = \Sigma_{l_j, \overline\theta_j}$, which completes the theorem.
\end{proof}

We now show that the above convergence also holds for the `reduced' Lagrangians, corresponding to $\check L$ and $l$ in Proposition \ref{prop-curveequivalence}, with linear symmetry and discrete symmetry respectively. This will allow us to apply arguments from \cite{Wood2022} that apply only in the case of linear group actions. For this theorem, recall the special Lagrangian cone $\check \Sigma_{l,\overline\theta} = \Sigma_{l,\overline\theta}\cap V \subset V$ and curve $\widetilde c_{l, \overline \theta} = \Sigma_{l,\overline\theta} \cap P_v \subset P_v$ defined in Proposition \ref{prop-splagsinTzM} for each $l \in \mathbb{Z}$ and $\overline\theta \in \mathbb{R}$.

\begin{theorem}\label{thm-theoremAreduced}
    Assume we are in the setting of Theorem \ref{thm-theoremA}, and define the sets $
    \{\overline \theta_1, \ldots \overline \theta_p\}\subset \mathbb{R}$, $\{m_1, \ldots, m_p\}$ and $\{l_1, \ldots, l_p\}$ as in the conclusion of that Theorem. Choose $ v \in \mu^{-1}_V(0) \setminus \{0\} \subset V$. Then for the rescalings $\widetilde L^i_t \subset T_{z}M$ as defined in \eqref{eq-intrinsicrescalings}, if we define 
    \begin{itemize}
    \item $\check L^i_t := \widetilde L^i_t\cap V$,
    \item $l^i_t := \check L^i_t \cap P_v = \widetilde L^i_t \cap P_v$,
    \end{itemize}
    then after passing to a subsequence, we have the following convergences for all $t \in (-\infty,0]$, smoothly graphically in the sheeted sense on compact subsets:
    \begin{itemize}
        \item In $V$, $\check L^i_t$ converges away from $\{0\}$ to $\sum_{j=1}^p m_j \check \Sigma_{l_j,\overline\theta_j}$.
        \item In $P_v$, $l^i_t$ converges away from $\{0\}$ to $\sum_{j=1}^p m_j \, C_m \cdot \widetilde c_{l_j,\overline\theta_j}$, 
    where $C_m$ is as in Lemma \ref{lem-cm}.
    \end{itemize}
\end{theorem}

\begin{proof}
    The convergence of $\check L^i_t$ follows easily from Theorem \ref{thm-theoremA}, since $\widetilde L^i_t = {\mathcal{T}} \times \check L^i_t$, $\Sigma_{l_j,\overline\theta_j} = \mathcal{T} \times \check \Sigma_{l_j,\overline\theta_j}$ are just products with a flat factor. For convergence of the profile curves, we may apply \cite[Prop. 6.3]{Wood2022} (where the $M$ in that paper corresponds to our $\mu^{-1}_{V}(0)$, and the $G$ in that paper corresponds to our $G_z$) implies convergence of $l^i_t$ to $\sum_{j=1}^p m_j l_j$ in the sense of measure. We may upgrade to smooth convergence by re-applying the curvature estimates again, as in the proof of Theorem \ref{thm-theoremA}.
\end{proof}

\subsection{Proof of Main Theorem 1}\label{sec-proofmainthm1}

We are now in a position to complete the proof of our first theorem, regarding embeddedness and formation of singularities for cohomogeneity-one LMCF.

We first establish preservation of embeddedness for the flow.

\begin{proposition}[Preservation of embeddedness]\label{prop:PreservationOfEmbeddedness}
    Suppose that $F_0:L \to M$ is embedded, and that $F_t:L \times [0, T) \to M$ is a smooth mean curvature flow. Suppose additionally that there is a $R>0$ such that for all $t\in[0,T)$, $L_t\setminus B_R$ is embedded. Then $L_t$ is embedded for all $t\in[0,T)$. 
\end{proposition}

\begin{proof}
For a contradiction, assume that the flow loses injectivity at time $t_0 < T$, which by assumption must be within the compact set $\overline B_R$, at some point $w$.

Suppose first that $w \in \sing^c = Z_{\on{prin}} \cup \ex$. Since $\sing^c$ is a smooth manifold of dimension $n+1$ by Remark \ref{rem:ExceptionallySmooth}, $L_t$ satisfies codimension 1 mean curvature flow in $Z_{\on{sing}}^c$. It follows that embeddedness cannot break at $w$ by standard strong maximum principle arguments (see for example \cite[Theorem 2.2.1]{Mantegazza2011}).

Suppose instead that $w \in Z_{\on{sing}}$, so that there exist $p, q \in L$ for which $F_{t_0}(p) = F_{t_0}(q) = w$. Then the Lie algebra equality of Proposition \ref{prop-flowlevelset} c) implies that $F_t(p)$, $F_t(q)$ are singular orbits for $t \in [0,t_0)$; since $\mathcal{O}_w$ is isolated among non-principal orbits by Corollary \ref{cor-singularorbitsareisolated} it follows that $F_t(p), F_t(q) \in \mathcal{O}_w$ for all $t \in [0,t_0)$. The velocities of $p,q$ are tangent to $\mathcal{O}_w$ and normal to $L_t$; they therefore vanish and hence $F_0(p) = F_0(q) = F_{t_0}(p) = F_{t_0}(q) = w$, contradicting embeddedness of $L_0$.
\end{proof}

The second part of Main Theorem \ref{thm-main} will be proven using space-time connected components; we define and establish properties of them here.

For a Lagrangian mean curvature flow $(L_t)_{t \in [0, T)}$ in $M$, a subset $\Gamma\subset (L_t)$ is said to be \textit{connected on time slices} if $ \Gamma_t := \Gamma \cap (M \times \{t\})$ is connected for all $t \in [0,T)$. Near a particular space-time point, the flow consists of finitely many such subsets:

\begin{proposition}\label{prop-timewiseconnectedcomponents}
    Let $(L_t)_{t \in [0,T)}$ be an embedded Lagrangian mean curvature flow in $Z \subset M$. Take $z \in Z_{sing}$ for which $(L_t)_{t \in [0,T)}$ reaches $z$ at time $T$. Take also a symplectic slice neighbourhood $\phi_r:U_r \to Y_r$ around $z$, and $v \in (\mu_V^{-1}(0)\cap V_r)\setminus\{0\}$. Let $\Phi_r, U_r'$ be defined as in Proposition \ref{prop-linearisedslice}.
    
    Then there exists $r_0>0$ such that for almost every $r_1$ with $0<r_1<r_0$, there exists $t_0 \in (0,T)$ and $J = J(r_1) \in \mathbb{Z}_{>0}$ such that 
    \[\bigcup_{t \in [t_0, T)} (L_t\cap U'_{r_1})\times\{t\} = \bigcup_{k = 1}^J \overline\Gamma_k = \bigcup_{k=1}^J G_z \cdot \Gamma_k,\]
    where $\Gamma_k \subset \bigcup_{t=t_0}^T L_t\times \{t\} \subset M \times [t_0,T)$ are spacetime subsets satisfying:
    \begin{itemize}
        \item $\Gamma_k$ is connected and connected on time slices,
        \item $(\Gamma_k)_t$ intersects $\partial U'_{r_1}$ transversely for all $t \in [t_0, T)$,
        \item $\partial (\Gamma_k)_t \subset \partial U'_{r_1}$ for all $t \in [t_0, T)$,
    \end{itemize}
    and $\overline\Gamma_k$ denotes the $G_z$-orbit of $\Gamma_k$ (of which $\Gamma_k$ is a connected component).
\end{proposition}
\begin{proof}
    We work with the 
    profile curve $l_t := \widetilde L_t \cap P_v$. By Proposition \ref{prop:CurvatureEstimate} and Proposition \ref{prop-curveestimates}, on the punctured domain $B_{r_0} \setminus \{0\}$ the curve $l_t$ converges locally smoothly as $t \to T$ to a (possibly infinite) union of smooth curves, which we call $l_T$. The curve $l_T$ is smooth and satisfies curvature bounds, i.e. there exists $C$ such that $|\vec k_{l_T}(x) | \, \leq \, \frac{C}{|x|}$.

    By the area bounds of Corollary \ref{cor-boundedarearatios}, for any $k \in \mathbb{Z}_{\geq 0}$, there are only finitely many connected components of $l_T \cap B_{r_0}$ which intersect the annulus $B_{{r_0} - \frac{1}{k}} \setminus B_{\frac{1}{k}}$. Applying Sard's theorem to the function $\rho$ measuring the $g_0$-distance to the origin, we see that the set of $r\in ({r_0} - \frac{1}{k},\frac{1}{k})$ for which $l_T$ is somewhere tangent to $\partial B_{r}$ is null. Taking a union over all $k$, we find that for almost all $r\in (0,r_0)$, $l_T$ is transverse to $\partial B_{r}$.

    Now fix such an $r$. We claim that the set $l_T \cap \partial B_{r}$ is finite. If it wasn't, then one of the finitely many connected components of $l_T \cap B_{r_0}$ intersecting $B_{r}$ would intersect $\partial B_{r}$ infinitely many times. In this case, there is an accumulation point in the intersection $l_T \cap \partial B_{r}$, and at that point, $l_T$ must be tangent to $\partial B_{r}$.

    Due to the space-time curvature bound in Corollary \ref{cor:SpacetimeCurvatureEsts}, there exists $t_0 < T$ for which the number of intersections of $l_t$ and $\partial B_{r}$ (and therefore the number of connected components of $l_t \cap B_{r}$) is constant for $t \in [t_0,T)$. We label these spacetime connected components by $\{\gamma_k \subset \bigcup_{t \in [t_0,T)]}l_t \cap B_r \, : \, k \in \{1,\ldots,J'\}\}$.

    Now define $\widetilde \Gamma_k := (A^\circ \cdot \gamma_k) \cap \widetilde U_r  = \mathcal{T}_r \times G_z^\circ\cdot \gamma_k$, where $G_z^\circ, A^\circ$ denote the connected components of the identity in $G_z, A$ respectively. Define $\Gamma_k:= \Phi(\widetilde \Gamma_k)$; the set $\{\Gamma_k\}_{k=1}^{J'}$ precisely comprises the connected components of $\bigcup_{t \in [t_0,T)}L_t \cap U'_r$. Finally, define $\overline\Gamma_k := G_z \cdot \Gamma_k$. Since some such $G_z$ orbits may be the same, we reduce to a representative subset $\{\Gamma_k\}_{k=1}^J$.
\end{proof}

\begin{remark}
    As implied in the proof, the connected components $\Gamma$ are not necessarily $G_{z}$-invariant, and an $G_{z}$-orbit $\overline \Gamma := G_{z}\cdot \Gamma$ will not necessarily be connected (the connected components $\Gamma_k$ are however $G_{z}^\circ$-invariant). 
\end{remark}

We now note that we may apply the principal / non-principal type dichotomy as introduced in Definition \ref{def-principaltype} to the connected components $\Gamma$ (rather than just their time-slices), as type is preserved along the flow.

\begin{lemma}\label{lem-preservationoftype}
    Choose $r_1, t_0, K$ as in the conclusion of Proposition \ref{prop-timewiseconnectedcomponents}. If one of the connected components $\Gamma$ is of principal / non-principal type for some $t \in [t_0,T)$, then it is of that type for all $t \in [t_0,T)$.
\end{lemma}
\begin{proof}
For $t_1 \in [t_0,T)$, assume that $\Gamma_{t_1}$ is of non-principal type; this means that it contains $z$. Define $p \in L$ to be the point for which $F_{t_1}(p) = z$. 

Since the flow is assumed embedded, Proposition \ref{prop-flowlevelset} c) implies that $G^M_{F_{t_1}(p)} = G^M_{F_{t}(p)}$ for all $t \in [0,T)$; in particular $\mathcal{O}_{F_t(p)}$ is non-principal. Since $\mathcal{O}_z$ is isolated as a non-principal orbit by Corollary \ref{cor-singularorbitsareisolated}, it follows that $\mathcal{O}_{F_t(p)} = \mathcal{O}_z$. The connected spacetime curve
$\{(z,t):t\in[t_0,T)\}$ therefore lies in the local spacetime track of the flow. Since this curve meets $\Gamma$ at $(z,t_1)$, it lies entirely in $\Gamma$ and it follows that $\Gamma_t$ is of non-principal type for every $t\in[t_0,T)$. 

It follows that either all time slices are principal, or they are all non-principal.
\end{proof}

By this Lemma, we may say that $\Gamma$ is either of \textit{non-principal type} (if $z \in \Gamma_{t}$ for all $t \in [t_0,T)$), or that $\Gamma$ is of \textit{principal type}.

We now prove that if $\Gamma$ forms a singularity, then it must be of principal type. This means we only need consider orbits of principal type in our singularity analysis.

\begin{proposition}\label{prop-componentisprincipal}
Assume we are in the setting of Theorem \ref{thm-theoremA}. Consider a connected component $\Gamma$ of the flow as in Proposition \ref{prop-timewiseconnectedcomponents} that forms a singularity at $(z,T)$.

Then $\Gamma$ is of principal type.
\end{proposition}
\begin{proof}
    Assume for a contradiction that $\Gamma$ is of non-principal type, i.e. that $z \in \Gamma_t$ for all $t \in [t_0,T)$. By Proposition \ref{prop-mis2}, the curve $\gamma_t := \widetilde\Gamma_t \cap P_v$ is a connected, $C_2$-invariant curve through the origin in $P_v$. We consider the parabolic rescalings $\widetilde \Gamma^i$ as in \eqref{eq-intrinsicrescalings}, and the corresponding curves $\widetilde \gamma^i$. Applying Theorems \ref{thm-theoremA} and \ref{thm-theoremAreduced}, we have that $\widetilde \Gamma^i_t$ smoothly locally graphically converges for any $t$ to a finite number of (potentially non unit multiplicity) $A$-invariant special Lagrangian cones away from the singular set $\mathcal{T} \times \{0\}$, and $\gamma^i_t \subset P_v$ converges for any $t \in (-\infty, 0)$ to a union of half-lines away from $\{0\}$, where the limit does not depend on $t$. 

    We now show that this number of half-lines is 2. By Remark \ref{rem-graphicality}, there exists an identification $\Psi_v:P_v \to \mathbb{C}$ such that for each component $\tilde \gamma^i_t$ of the two components of $\gamma^i_t\setminus \{0\}$, $\eta^i_t := (\Psi_v(\tilde\gamma^i_t))^k$ is a curve with boundary at the origin which is graphical over the real axis with uniformly bounded gradient. The above convergence of $\gamma^i_t$ implies that $\eta^i_t$ converges to a union of half-lines, and the graphicality implies that the number of half-lines is 1. It follows that there exist $l, \overline\theta$ for which $\gamma^i_t$ converges to the straight line $\widetilde c_{l, \overline\theta} \cup -\widetilde c_{l,\overline\theta}$ as $i \to \infty$ for all $t \in (-\infty, 0)$, and so $\widetilde \Gamma^i_t$ converges to $\Sigma_{l,\overline\theta} = A \cdot (\widetilde c_{l, \overline\theta} \cup -\widetilde c_{l,\overline\theta})$.

    Finally, since we are working with a component of non-principal type, it follows by Proposition \ref{prop-mis2} that the blowup model $\Sigma_{l, \overline\theta} = A \cdot (\widetilde c_{l,\overline\theta} \cup - \widetilde c_{l,\overline\theta})$ is a flat Lagrangian plane. By White's local regularity theorem, it now follows that the curvature of $\Gamma$ is bounded in a space-time neighbourhood of $(z,T)$, contradicting the assumption that it forms a singularity there.
\end{proof}

\begin{proof}[Proof of Main Theorem \ref{thm-main}]

The first part involves several statements. Firstly, the containment $F_t(L) \subset Z$ is given by Proposition \ref{prop-flowlevelset} a). Embeddedness of the flow is given by Proposition \ref{prop:PreservationOfEmbeddedness}. The preservation of the containment $F_t(L_{\textprin}) \subset \prin$ now follows from embeddedness and Proposition \ref{prop-flowlevelset} c). Finally, consider a point $p \in L \setminus L_{\textprin}$, i.e. a point in a singular or exceptional orbit of $L$. By the same argument as in the proof of Proposition \ref{prop:PreservationOfEmbeddedness}, by embeddedness and Proposition \ref{prop-flowlevelset} c) we have $F_0(p) = F_t(p) \in \sing \cup \ex$ as required.

Next, we prove the second part of Main Theorem \ref{thm-main}. First assume that $F_t$ forms a singularity at $(z,T)$, this implies that for some $r_1, t_0$ as in Proposition \ref{prop-timewiseconnectedcomponents}, a connected component $\Gamma$ forms a singularity there. By Proposition \ref{prop-componentisprincipal}, $\Gamma$ is of principal type; in particular for $t \in [t_0,T)$ the distance $d_{\textsing}$ of Definition \ref{def-distancefunction} restricted to $\Gamma_t$ is bounded below. By the curvature estimates of Proposition \ref{prop:CurvatureEstimate}, it follows that for the singularity of $\Gamma$ to occur at time $T$, there must exist $p \in L_{\textprin}$ for which $F_t(p)$ reaches $Z_{\textsing}$ at time $T$.

In the other direction, assume that there exists $p \in L_{\textprin}$ for which $F_t(p)$ reaches some $z 
\in \sing$ at time $T$, and we will show that a singularity forms. Take $r_1, t_0$ as in Proposition \ref{prop-timewiseconnectedcomponents}, and ensure $t_0$ is sufficiently large so that $F_t(p) \in U_{r_0}'$. After time $t_0$, $F_t(p)$ belongs to a component $\Gamma$ which is either of principal type or of non-principal type. If $\Gamma$ is of principal type, then the result follows by Proposition \ref{prop-sfflowerbound}. Otherwise, if $\Gamma$ is of non-principal type, then there is a singular orbit of $L$, say $\mathcal{O}_{p_z}$, for which $F_t(p_z) = z$ for all $t \in [0,T)$. We may assume that that the entire set $F_t(\pi^{-1}([\pi(p),\pi(p_z)]))$ (where here $\pi:L \to L/G$ denotes the quotient map) collapses to $z$ as $t \to T$, else we could shrink $r_1$ so that $F_t(p)$ belonged to a component of principal type instead{\nw, in which case the claim again holds}. However in this case, the map $F_t$ does not extend to an immersion at $t = T$, and so a singularity forms in a non-principal component which is impossible by Lemma \ref{prop-componentisprincipal}.

Finally, we prove the third part of Main Theorem \ref{thm-main}. Let $p \in L_{\textprin}$, and assume for a contradiction that $F_t(p) \to z \in \mathcal{O} \subset Z_{\text{ex}}$ as $t \to t_1$. By the same argument as above, we may assume that $F_t(p)$ lies in a component $\Gamma$ of principal type near $(z,t_1)$. Note by Remark \ref{rem:ExceptionallySmooth} that $Z \cap U_{r_1}$ is smooth, so we may think of $\Gamma$ as a local hypersurface mean curvature flow in the smooth manifold $Z \cap U_{r_1}$.

Working in the symplectic slice $Y_{r_1}$ the map from $\phi(\mathcal{O}_{F_t(p)}) \to \phi(\mathcal{O}_z)$ given by $[g,0,v] \mapsto [g,0,0]$ is $G$-invariant and a local diffeomorphism, and hence this is a covering map. If it were a $G$-invariant diffeomorphism then $\mathcal{O}_{F_t(p)}$ would have the same stabiliser conjugacy class as $\mathcal{O}_z$ and so this would not be an exceptional orbit. By Lemma \ref{lem-cm}, noting that $k=1$ in this case, the covering map must be a double cover.

By smoothness, we see that as $F_t(p)$ converges to $z$, the orbits $\mathcal{O}_{F_t(p)}$ converge to $\mathcal{O}_z$; This along with the above double cover observation implies that two local sheets of $L_t$ moving by hypersurface mean curvature flow make contact at time $T$; this contradicts the strong maximum principle as in \cite[Theorem 2.2.1]{Mantegazza2011}.
\end{proof}

\subsection{Convergence of Connected Components of $\widetilde L^i_s \cap \widetilde U_R$}

Our next aim is to prove an analogous theorem to \cite[Thm. B]{Neves2007}. Our result will be that for $R > 0$, any sequence of connected components $\widetilde L^i$ of $\widetilde L^i_s \cap \widetilde U_R$ of principal type (see Definition \ref{def-principaltype}) must converge subsequentially to precisely \textit{two} special Lagrangian cones, of the same angle; similarly connected components of non-principal type must converge to one special Lagrangian cone. The precise statement is given as Theorem \ref{thm-theoremB}; we give here an overview of the proof in the principal type case. It follows the strategy in \cite{Neves2007}, but with simplifications due to the presence of our curvature bounds.

In the previous subsection, we showed that the convergence of the rescalings can be viewed on the level of profile curves - we will therefore consider a sequence of connected components of $l^i_s \cap B_R$. Using barriers as in \cite{Wood2022}, we can show that the sequence converges with multiplicity one to a pair of half-lines $l_a \cup l_b$, with angles $\overline \theta_a$ and $\overline \theta_b$ respectively. We now need to show that the two half-lines have the same Lagrangian angle. In \cite{Neves2007}, this is achieved by utilising a quantity $\beta$ satisfying $d\beta = \lambda$, the existence of which requires the assumption of \textit{rationality}. In our case, our Lagrangians are necessarily \textit{exact} (in particular, rational) in the symplectic slice neighbourhood, so we need not make any extra assumptions to ensure the existence of $\beta$. Using boundedness of the derivative of $\beta$, we show that $\beta$ converges to the same constant on both half-lines. Now, since the evolution equation of $\beta$ involves $\theta$, the smooth convergence will imply convergence of $\theta$ to the same constant on both half-lines, i.e. $\overline \theta_a = \overline\theta_b$.

We first prove the following useful length bound for a connected profile curve:

\begin{lemma}\label{lem-lengthbound}
    If $\gamma \subset B_r \subset \mathbb{C}$ is an open, connected curve which satisfies $\theta_0(x) := \emph{arg}(\gamma'(x)) + (k-1)\emph{arg}(\gamma(x)) \in (-\frac{\pi}{2} + \epsilon, \frac{\pi}{2} - \epsilon)$ for all $x \in \gamma$, then there exists $C = C(\epsilon, n)$ such that for all $0<R<r$,
    \[ \mathcal{H}^1(\gamma \cap B_R) \leq C R. \]
\end{lemma}
\begin{proof}
    First, note that for any parametrisation $\gamma:(a,b)\to B_r$ of $\gamma \cap B_r$, if we define $\eta(x) := \gamma(x)^k$, then as in Lemma \ref{lem-lagangleformula} we have 
    \begin{equation}
        \text{arg}(\eta') \, = \, \text{arg}(\gamma') + (k-1)\text{arg}(\gamma) = \theta_0(x).
    \end{equation}
    Therefore by the assumption of the Lemma, there exists an interval $(a,b) \subset [-R^k,R^k]$, a parametrisation $\gamma:(a,b) \to B_r$ and a graph function $f:(a,b) \to \mathbb{R}$ with uniformly bounded gradient $|f'(x)| \leq C(\epsilon)$ such that
    \[ \eta(x) = \gamma(x)^k = (x,f(x)). \]
    Now, divide $[-R^k, R^k]$ into intervals
    \[ I_l := [-R^k2^{-l}, -R^k2^{-(l+1)}) \cup (R^k2^{-(l+1)}, R^k2^{-l}].\]
    This induces a partition $\{A_l\}_{l=0}^\infty$ of $B_r$ by defining $A_l := (I_l \times i\mathbb{R}) \cap B_{R^k}$, and a partition $\{\widetilde A_l\}_{l=0}^\infty$ of $B_r$ by defining $\widetilde A_l := (A_l)^{1/k}$. We then calculate the volume of $\eta$ on $A_l$ in two ways:
    \begin{align*}
        \int_{\eta \cap A_l} dV_\eta \, &= \, \int_{I_l} \sqrt{1 + f'(x)} \, dx \, \leq \, \frac{R^k}{2^l}\sqrt{1 + C(\epsilon)^2},\\
        \int_{\eta \cap A_l} dV_\eta \, &= \,  \int_{I_l} \Big|\frac{d\eta}{dx}\Big| \,dx \, = \, \int_{I_l} k \Big|\gamma^{k-1}\frac{d\gamma}{dx}\Big| \, dx \, = \, \int_{\gamma \cap \widetilde A_l} k |\gamma|^{k-1} dV_\gamma \\
        &\geq \, kR^{k-1}2^{\frac{-(l+1)(k-1)}{k}}\mathcal{H}^1(\gamma \cap \widetilde A_l)
    \end{align*}    
    Summing up the resulting inequality for $\mathcal{H}^1(\gamma \cap \widetilde A_l)$ over $l$, we get:
        \[\mathcal{H}^1(\gamma \cap B_r) \, \leq \, \frac{R}{k}\sqrt{1 + C(\epsilon)^2}2^{1 - \frac{1}{k}} \sum_{l=0}^\infty 2^{-\frac{l}{k}},\]\
    which implies the result.
\end{proof}

We assume from now on that $r_1,t_0$ have been taken as in Proposition \ref{prop-timewiseconnectedcomponents}. Without loss of generality, to keep notation simple, we redefine $r_0 := r_1$. The remaining theorems of this section will focus on a single connected component as in Proposition \ref{prop-timewiseconnectedcomponents}, which will be denoted $\Gamma$, and its $G_z$-orbit $\overline\Gamma$ which we recall is a finite union of disjoint rotations of $\Gamma$.

We will work often with the profile curve $\gamma := \Phi_{r_0}^{-1}(\overline \Gamma) \cap P_v$, which lies in the plane $P_v$. Using the function $\Psi_v$ of Lemma \ref{lem-lagangleformula} we will implicitly identify $P_v$ with $\mathbb{C}$, and therefore may speak of the \textit{argument} $\arg_0$ of $\gamma$ and $\gamma'$ freely.

We now proceed to analyse the blowup of a component $\Gamma$ of principal type. 
A useful property of such a component is that any connected component of its profile curve lies in a wedge $\mathcal{W}$, as in \cite[Lemma 4.6]{wood_singularities_2024}. This provides useful barriers for uniqueness arguments.

\begin{lemma}\label{lem-wedge}
Let $(L_t)_{t \in [t_1, T)}$ be an almost-calibrated Lagrangian mean curvature flow in $Z \subset M$. Consider a connected component $\Gamma$ as in Proposition \ref{prop-timewiseconnectedcomponents} of principal type, and denote its $G_{z}$-orbit by $\overline \Gamma := G_{z} \cdot \Gamma$. Denote by $\gamma = \Phi_{r_0}^{-1}(\overline \Gamma) \cap P_v$ the corresponding time-dependent profile curve. Then:
\begin{itemize}
    \item $\gamma$ has $m$ connected components $\{\gamma_0, \ldots \gamma_{m-1}\}$, related by the $C_m$-action of Lemma \ref{lem-cm},
    \item There exists a wedge $\mathcal{W} \subset P_v$ bounded by two half-lines spanning an angle $\frac{\pi}{k} <\alpha < \frac{2\pi}{k}$ such that $\gamma_{l,t} \subset e^{\frac{2 \pi i l}{m}} \mathcal{W}$ for all $t$.
\end{itemize}
\end{lemma}
\begin{proof}
    Choose a connected component $\gamma_{0}$ of $\gamma$; since $\gamma$ is assumed to intersect $B_r$ transversally, it follows that $(\gamma_0)_t$ is nonempty and connected for each time $t \in [t_1, T)$. Define the curve $\eta := (\gamma_0)^k$ as in Lemma \ref{lem-lagangleformula} which by Remark \ref{rem-graphicality} is graphical over the $x$-axis - we parametrise it from left to right. The curve $\eta$ splits $B_{r_0}$ into two parts - `above' and `below' the curve. Since $\Gamma$ is of principal type, the curve does not contain the origin, which remains in the same part of $B_r$ for all $t$. Assume without loss of generality that the origin is below the curve.

    It now follows that $\eta$ cannot cross the line $\{re^{(-\frac{\pi}{2}-\epsilon)i}\, : \, r > 0\}$, since otherwise $\eta$ would have to recross to go back above the origin, and at that second crossing we would have $\arg(\eta') > \frac{\pi}{2} - \varepsilon$. This would contradict the almost calibrated condition, by \eqref{eq-etaangle}. For similar reasons, $\eta$ cannot cross $\{re^{(-\frac{\pi}{2} + \epsilon)i} \, : \, r >0\}$. These restrictions on $\eta$ correspond to the existence of a wedge $\mathcal{W}$ such that $\gamma_0 \subset \mathcal{W}$ as described.

    Now by Proposition \ref{prop-curveequivalence}, $\gamma$ has $C_m$-symmetry. Defining $\gamma_l := e^{\frac{2\pi i l}{m}}\gamma_0$, we are done.
\end{proof}

Finally, we define our key quantity $\beta$, as follows.

\begin{lemma}\label{lem-betaevolution}
    Assume $L_t = \mathcal{T} \times \{0\} \times \check L_t \subset \mu_A^{-1}(0) \cap \widetilde U_r \subset \mathbb{C}^n$ is a connected, almost-calibrated, $G_z^\circ$-invariant mean curvature flow of $\omega_0$-Lagrangians with respect to the metric $\widetilde g$, for $t \in [0,T)$, which is connected on each time-slice and of constant orbit type.

    Then there exists an $A$-invariant function $\beta: \cup_{t \in [0,T]}\widetilde L_t \to \mathbb{R}$ satisfying the equations
    \begin{equation}\label{eq-betaevolution}
        d\beta_t = \lambda_T|_{L_t}, \quad \frac{\partial \beta}{\partial t} = \Delta_0\beta - \theta_0 - (\theta - \theta_0) + \lambda_T(\mb H - \mb H_0),
    \end{equation}
where $\Delta_0$ is the Laplacian with respect to $g_0$, $\lambda_T$ is the Liouville form of Proposition \ref{prop-lambdatliouville}, $\theta, \theta_0$ are the Lagrangian angles of $L_t$ with respect to the pullback and flat Calabi--Yau structures respectively, and $H, H_0$ are the mean curvatures of $L_t$ with respect to $\widetilde g, g_0$ respectively.
\end{lemma}

\begin{proof}
    The existence of such a $\beta_t$ for each time slice $L_t$ is given by Proposition \ref{prop-betaexistence}. As in \cite{Neves2007}, we may assume that $\beta$ is smooth with respect to the time parameter.

    Now we calculate the evolution equation, using Proposition \ref{prop-betaequation} for the second line:

    \begin{align*}
        d(\frac{\partial \beta}{\partial t}) \, 
        &= \, \frac{\partial}{\partial t} \lambda_T |_{L_t} \, = \, \mathcal{L}_{H} \lambda_T|_{L_t} \, = \, (d \iota_H \lambda_T + \iota_H \omega_0)|_{L_t} \\
        &= (d \iota_{H_0} \lambda_T + \iota_{H} \omega_0 + d\iota_{H - H_0} \lambda_T)|_{L_t}
    \end{align*}
        Now, note that since $L_t \subset \mu^{-1}_A(0) \subset \mathcal{T} \times\{0\} \times V$, by \eqref{eq-symplecticsliceform} we have $\iota_H \omega_0|_{TL_t} = \iota_H \widetilde \omega|_{TL_t} = -d\theta$. Furthermore, by Proposition \ref{prop-betaequation}, we have $\iota_{H_0}\lambda_T = \Delta_0 \beta$. Therefore:
    \begin{align*}
        d(\frac{\partial \beta}{\partial t}) \, &= \, d(\Delta_0\beta - \theta_0 - (\theta-\theta_0) + \lambda_T(H - H_0))|_{L_t}.
    \end{align*}
    The result follows after altering $\beta$ by a time-dependent constant.
\end{proof}

\begin{theorem}\label{thm-theoremB}
Assume we are in the setting of Theorem \ref{thm-theoremA}. Consider a connected component $\Gamma$ of the flow as in Proposition \ref{prop-timewiseconnectedcomponents} that forms a singularity at $(z,T)$, and its $G_{z}$-orbit $\overline \Gamma := G_{z} \cdot \Gamma$.  Consider a sequence $\widetilde \Gamma^i \subset T_{z} M$ of parabolic rescalings of $\overline \Gamma$ around $(z, T)$  with scaling factors $\lambda_i \to \infty$, as defined in \eqref{eq-intrinsicrescalings}. Denote by $\gamma^i = \widetilde \Gamma^i \cap P_v$ the corresponding time-dependent profile curve. Define $\widetilde c_{l,\overline\theta},\,\Sigma_{l,\overline\theta}$ as in Proposition \ref{prop-splagsinTzM}.

Then after passing to a subsequence, there exists $\overline \theta \in \mathbb{R}$ and  $l \in \{1,\ldots,2k\}$ such that:
\begin{itemize}
        \item $\gamma^i$ converges smoothly on compact subsets away from the origin to $C_m \cdot (\widetilde c_{l-1,\overline\theta} \cup \widetilde c_{l,\overline\theta})$,
        \item $\widetilde \Gamma^i$ converges smoothly away from $\mathcal{T}$ to $\Sigma_{l-1,\overline\theta} \cup \Sigma_{l,\overline\theta}$.
\end{itemize}
Here, $\Sigma_{l,\ov{\theta}}$, $\widetilde{c}_{l, \ov{\theta}}$ are as in Proposition \ref{prop-splagsinTzM}.
\end{theorem}
\begin{proof}
    By Proposition \ref{prop-componentisprincipal}, $\Gamma$ is of principal type. We now prove the result in stages.
    \begin{itemize}
        \item[1.] Applying Theorems \ref{thm-theoremA} and \ref{thm-theoremAreduced}, we have already shown that $\widetilde \Gamma^i_t$ smoothly locally graphically converges to a finite number of (potentially non unit multiplicity) $A$-invariant special Lagrangian cones away from the singular set $\mathcal{T} \times \{0\}$, and $\gamma^i_t \subset P_v$ converges to a union of half-lines away from $\{0\}$. The Lagrangian angle $(\theta_0)^i_t$ of $\widetilde \Gamma^i_t$ with respect to the flat Calabi--Yau structure is $A$-invariant, and $\widetilde \Gamma^i_t$ is uniformly almost-calibrated with respect to $\Omega_0$. The Lagrangian angle is given by Lemma \ref{lem-lagangleformula} on $\gamma^i_t$ by $(\theta_0)^i_t \equiv  \text{arg}((\gamma^i_t)') + (k-1)\text{arg}(\gamma^i_t) \quad (\mathrm{mod} \,\,\pi)$.
        \item[2.] We first show that the number of limiting half-lines must be precisely two, when we restrict to a connected component $(\gamma_0)^i $ of the profile curve. Firstly, Lemma \ref{lem-wedge} implies that for sufficiently large $i$, the connected component $(\gamma_0)^i_{-1}$ lies within a wedge $\mathcal{W}\subset P_v$ of angle $\frac{\pi}{k} < \alpha^i < \frac{2\pi}{k}$.
        
        Now the map $g_k: z \mapsto z^k$ is one-to-one when restricted to the wedge $\mathcal{W}$. Therefore as in Remark \ref{rem-graphicality} the image $\eta^i_{-1}$ of $(\gamma_0)^i_{-1}$ under the map $g_k$ is graphical inside the ball $B_r$ with bounded gradient, and $\eta^i_{-1}$ converges smoothly on any annulus $B_r \setminus B_\varepsilon$ to the same number of half-lines as $(\gamma_0)^i_{-1}$. Since the half-lines cannot be vertical by the gradient bound, it follows that the number of limiting half-lines must be two and the convergence is multiplicity one. For convenience, we label the limiting half-lines $l_a$ and $l_b$, in anticlockwise order. Denote the limiting Lagrangian angle function on $l_a \cup l_b$ by $\overline\theta$, and note that it is constant on $l_a$ and $l_b$.
        
        \item[3.] We now consider functions $\beta^i$ on $\widetilde \Gamma^i$ as defined in Lemma \ref{lem-betaevolution}, and show that for each $t<0$ they converge smoothly to a constant on $l_1 \cup l_2$. Fix $t < 0$, and choose a sequence of connected components $\widetilde \gamma_0^i$ of $(\gamma_0)^i_{t} \cap B_r$. Since we have smooth convergence of $(\gamma_0)^i_{t}$ to $l_a \cup l_b$, for sufficiently large $i$ we have $\widetilde\gamma_0^i = (\gamma_0)^i_{t} \cap B_r$.
        
        Define the endpoints $  \{a^i, b^i\} = \widetilde \gamma_0^i \cap \partial B_r = \partial \widetilde\gamma_0^i$. Relabelling if necessary, we may assume that $a^i \to l_a \cap \partial B_r$, $b^i \to l_b \cap \partial B_r$. By passing to a subsequence and altering $\beta^i_{t}$ by a constant if necessary, we can ensure $\beta^i(a^i) \to \overline \beta \in \mathbb{R}$.
        
        Since $\beta^i$ is $A$-invariant, we have $\nabla \beta^i_t = \frac{\partial \beta^i}{\partial s} \frac{\partial}{\partial s}$. Now for any ball $B_\varepsilon$ for $0 < \varepsilon < R$ and any time $t < 0$, using \eqref{eq-standardliouvilleidentity} for the first line and Lemma \ref{lem-lengthbound} for the last line we have:

        \begin{align*}
             |\beta^i_{t}(b^i) - \beta^i_{t}(a^i)| \, &= \, \left|\int_{\widetilde\gamma_0^i} \frac{\partial \beta^i_{t}}{\partial s} \, ds\right| \, \leq \, \frac{1}{2}\int_{\widetilde\gamma_0^i} |Jx^\perp|\, ds\\
             &\leq \, \frac{1}{2}\int_{\widetilde\gamma_0^i \cap B_r \setminus B_\varepsilon} |Jx^\perp| \, ds \, + \, \frac{1}{2}\int_{\widetilde\gamma_0^i \cap B_\varepsilon} |Jx^\perp| \, ds\\
             &\leq  \frac{1}{2}\int_{\widetilde\gamma_0^i \cap B_r \setminus B_\varepsilon} |Jx^\perp| \, ds + C(n, \epsilon)\varepsilon^2.
        \end{align*}

        Since $\gamma^i \to l_a \cup l_b$ on $B_r \setminus B_\varepsilon$ and since $\varepsilon$ was arbitrary, we conclude that $\beta^i_{t}(b^i) \to \overline \beta$ as $i \to \infty$. From this and the definition of $\beta^i$, it follows that for each $t<0$, $\beta^i_{t}$ converges smoothly to the constant $\overline \beta_t$ on any annulus $B_r \setminus B_\varepsilon$.

    \item[4.] We now show that $\overline \theta$ is globally constant. By the evolution equation in Lemma \ref{lem-betaevolution} and smooth convergence of $\gamma^i_t$, it follows that $\beta^i$ converges smoothly to a limiting function $\overline \beta_t$ on $[(l_a \cup l_b)\cap \overline B_r \setminus B_\varepsilon] \times [-1, 0]$. By Step 3, $\overline\beta$ is globally constant on each time slice. By limiting \eqref{eq-betaevolution} and using Proposition \ref{prop-curveestimates} to estimate $H - H_0$ and $\theta - \theta_0$, $\overline\beta_t$ satisfies the evolution equation $\frac{\partial \overline\beta_t}{\partial t} = -\overline\theta$. It therefore follows that $\overline\theta$ is also globally constant.
        
    \item[5.] 
    Finally, $\mathcal{W}$ contains only two half-lines with $\theta_0 = \overline \theta$; in particular $l_b = e^{\frac{\pi i}{k}} l_a$. We have proven the result.
    \end{itemize}
\end{proof}

\subsection{Uniqueness and the Type II Blowup}

We now prove the following theorem describing more precisely the geometry of the singularity. As a corollary, we get uniqueness of the Type I blowup model; indeed we get the stronger statement that \textit{any} sequence of rescalings converges locally smoothly to the same singular model, without the need to pass to a subsequence. We will require the following lemma, which gives a lower bound on the blowup rate of the second fundamental form:

\begin{lemma}[Type II Blowup Rate]\label{lem-typeIIblowuprate}
    Assume we are in the setting of Theorem \ref{thm-theoremA}. Consider a connected component $\Gamma$ of the flow as in Proposition \ref{prop-timewiseconnectedcomponents} that forms a singularity at $(z,T)$.

    Then the second fundamental form of $\Gamma$ satisfies
    $|A|\sqrt{T-t} \to \infty$ as $t \to T$.
\end{lemma}
\begin{proof}
    This follows by localising the argument of \cite[Remark 5.1]{Wang2001} and applying to $\Gamma \subset \widetilde U_R$. Alternatively, if there was a sequence of times $t_i$ along which $|A|\sqrt{T-t}$ was bounded, then choosing the rescaling sequence $\lambda_i = \frac{1}{\sqrt{T-t_i}}$, the sequence $\widetilde L_{-1}^i$ would have bounded curvature and would subsequentially converge to a union of smooth limiting submanifolds. Since the subsequential limit of this sequence given by Theorem \ref{thm-theoremB} is singular at time $-1$, this gives a contradiction. 
\end{proof}

\begin{theorem}[Uniqueness and the Type II Blowup Model]\label{thm:TypeIIuniqueness}
    Assume we are in the setting of Theorem \ref{thm-theoremA}. Consider a connected component $\Gamma$ of the flow as in Proposition \ref{prop-timewiseconnectedcomponents} that forms a singularity at $(z,T)$, and its $G_{z}$-orbit $\overline \Gamma := G_{z} \cdot \Gamma$. Define the special Lagrangians $\Sigma_{l,\overline\theta}$ and $\Lambda_{l,\overline\theta}$ as in Proposition \ref{prop-splagsinTzM}.
    
    Then, defining $\zeta(t)$ to be the distance of $\Gamma_t$ from $z$ in $(M,g)$, there exist $\overline\theta$, $l\in \{1, \ldots, 2k\}$ such that:
    \begin{itemize}
        \item[a)] The continuously rescaled flow $\sigma_{\zeta(t)^{-1}}^{-1}(\overline\Gamma_t) = \zeta(t)^{-1}\cdot \Phi_{r_0}^{-1}(\overline\Gamma_t) \subset T_z M$ converges as $t \to T$ in $C^{\infty}_{loc}$ to $\Lambda_{l, \overline\theta}$. 
        \item[b)] For \textit{any} sequence $\lambda_i \to \infty$, the sequence of parabolic rescalings $\widetilde \Gamma^i_t \subset T_z M$ as defined in \eqref{eq-intrinsicrescalings} converge smoothly away from $\mathcal{T}$ to the special Lagrangian cone $\Sigma_{l-1,\overline\theta} \cup \Sigma_{l,\overline\theta}$.
    \end{itemize}
\end{theorem}
\begin{proof}

    In this proof, we will utilise the profile curves of $\overline\Gamma_t$. We will denote the intersection $\Phi^{-1}(\overline\Gamma_t)$ with $P_v$ by $\gamma_t$, and we fix a timewise connected component of $\gamma_t$  which we label $(\gamma_0)_t$. The curve $(\gamma_0)_t$ lies in a fixed wedge $\mathcal{W}$, as given in Lemma \ref{lem-wedge}.

    Throughout, we will denote the rescaled flow and corresponding profile curves by 
    \begin{equation}
        \widetilde \Gamma^\zeta_t := \sigma_{\zeta(t)^{-1}}^{-1}(\overline\Gamma_t) \subset \widetilde U_{\zeta(t)^{-1} r} \subset T_z M, \quad (\gamma^\zeta_0)_t := \zeta(t)^{-1} (\gamma_0)_t \subset \widetilde \Gamma^{\zeta}_t\cap P_v.
    \end{equation}
    Note that by Lemma \ref{lem-typeIIblowuprate}, $\zeta(t)$ satisfies $\zeta(t) < \sqrt{T-t}$ for $t \in [t_0, T)$.

    We will also work with the Nash-embedded flows $\iota(\overline\Gamma_t) \subset \mathbb{R}^N$; for ease of notation we will suppress the map $\iota$. By smoothness of the embedding, we may fix $r'> 0$ such that $B^{\mathbb{R}^N}_{r'}\cap \iota(M) \subset U'_r$; this ensures in particular that $\partial \overline\Gamma_t \cap B_{r'}^{\mathbb{R}^N} = \emptyset$. By reducing $r'$ further if necessary, assume that the normal exponential map on $\mathcal{O}_z$ is injective up to $g_{\mathbb{R}^N}$-distance $r'$.
    
    \begin{itemize}        
        \item[1.] We first establish a particular Type I rescaling sequence, and use it to define $\overline\theta$.
    
        Consider the monotonic scaling function $\lambda(t) = (T-t)^{-\frac{1}{8}}$; note that $\lambda(t) \to\infty$ as $t \to T$. Choose a sequence $t_i \to T$, and define the sequence of rescalings $\lambda_i := \lambda(t_i)$; clearly $\lambda_i \to \infty$ as $i \to \infty$. By Theorem \ref{thm-theoremB}, we may pass to a subsequence such that the corresponding rescalings $\widetilde \Gamma^i_t := \sigma_{\lambda_i}^{-1}(\overline\Gamma_{T + \lambda^{-2}_i t})$ converge smoothly away from $\mathcal{T}$ on compact spacetime subsets to a static special Lagrangian cone $\Sigma_{l-1,\overline\theta}\cup \Sigma_{l,\overline\theta}$, for some integer $l \in \mathbb{Z}$ and some constant Lagrangian angle $\overline\theta$. 
        We choose $l$ so that the profile curve $\widetilde c_{l-1,\overline\theta}\cup \widetilde c_{l,\overline\theta}$ lies in $\mathcal{W}$.
        
        \item[2.] We now use the monotonicity formula to give a pointwise bound on the Lagrangian angle of the rescaled flow $\sigma_{\zeta(t)^{-1}}^{-1}(\overline\Gamma_t)$ in terms of an integral over the rescaling $\widetilde\Gamma^i_{-1}$.

        We will require the following quantities. For each $t \in (t_0,T)$, let $i(t)$ be the unique integer such that $t_{i(t)} \leq t < t_{i(t)+1}$, so that $\lambda_{i(t)} \leq \lambda(t)$; note that $\lambda_{i(t)} \to \infty$ as $t \to T$. Define $\delta(t) := t - T + \lambda_{i(t)}^{-2}$, so that $\lambda_{i(t)}^2(t - \delta(t) - T) = -1$. We may choose $t_1 \in (t_0, T)$ so that for $t \in (t_1,T)$, $\min\{\delta(t),t-\delta(t)\} > 0$. Note that the time $t-\delta(t)$ corresponds to the time $-1$ for the rescaled flow $\widetilde \Gamma^{i(t)}$,  so relating the Lagrangian angle at times $t-\delta(t)$ and $t$ will allow us to compare the Lagrangian angles of $\widetilde \Gamma^{i(t)}_{-1}$ and $\overline\Gamma_{t}$.

        Now fix $R > 0$. Since $\zeta(t) \to 0$ by assumption, we may fix $t_2 > t_1$ sufficiently large such that $U'_{\zeta(t)R} \subset B^{\mathbb{R}^N}_{{r'}/{2}}$. Consider $t \in (t_2,T)$ and a point $x \in \sigma_{\zeta(t)^{-1}}^{-1}(\overline\Gamma_t) \cap \widetilde U_R$, so that $w(t) := \sigma_{\zeta(t)^{-1}}(x) = \Phi_r(\zeta(t) x) \in \overline\Gamma_t \cap U'_{\zeta(t)R} 
        \subset B^{\mathbb{R}^N}_{{r'}/{2}}$. We will apply the monotonicity formula with kernel $\Phi_{(w(t),t)}$ to the connected component $\overline\Gamma$ with the Lagrangian angle test function \eqref{eq-lagangletestfn}; for ease of notation, we denote $f(y,s) := |\theta_s(y) - \overline\theta|^2$ for $y \in L_s$. Note that by the almost calibrated condition,
        \begin{equation}
            |f(y,s)| < \pi^2, \quad |\nabla f(y,s)| = | 2\mb{H}(\theta_s - \overline\theta)| \leq 2\pi|\mb{H}|, \quad (\partial_s - \Delta)f = -2|\mb H|^2. \label{eq-typeIIfestimate}
        \end{equation}
        We also require a localisation function supported on $B_{r'}\subset \mathbb{R}^N$. Explicitly, choose a smooth cutoff function $\eta:[0,\infty) \to [0,1]$ which is 0 for $t\leq\frac{1}{2}$ and 1 for $t\geq 1$. Then define 
        \begin{equation}\label{eq-localisationdefinition}
            \varphi_{r'}:M \to [0,1]\subset\mathbb{R}, \quad \varphi_{r'}(y) := \eta\left(\frac{3}{2} - \frac{\mathrm{dist}_{\mathbb{R}^N}(y,z)}{r'}\right). 
        \end{equation}
        We note that this function satisfies
        \begin{equation}
            |\varphi_{r'}|= \begin{cases}
                1 &\text{ on }B_{{r'}/{2}}\\
                0 &\text{ on }B_r^M \setminus B_{r'}
            \end{cases} \quad |\ov{\nabla} \varphi_{r'}| \leq C(M)(r')^{-1}, \quad |\ov\n^2\varphi_{r'}|\leq C(M)(r')^{-2}. \label{eq-localisationestimates}
        \end{equation}
        
        Now, using Proposition \ref{prop-monotonicity} and \eqref{eq-typeIIfestimate} for the first line, \eqref{eq-localisationestimates} for the second line, Young's inequality and equation \eqref{eq:evolgenambient} for the third line and Proposition \ref{prop:CurvatureEstimate} for the fourth line.
        \begin{align*}
            \frac{d}{ds}e^{-\Lambda s}&\int_{\overline\Gamma_s}\Phi_{(w(t),t)}\ f\,\varphi_{(w(t),t)}\,d\mathcal{H}^n \\
            &\leq -2e^{-\Lambda s}\int_{\overline \Gamma_s} \Phi_{(w(t),t)}\left( 2|\mb H|^2\varphi_{r'}-\ho \varphi_{r'}+2\nabla f \cdot \nabla \varphi_{r'}\right)\,d\mathcal{H}^n\\
            &\leq \, 2e^{-\Lambda s} \int_{\overline\Gamma_s\cap B_{r'}} \Phi_{(w(t),t)} (C(M)(r')^{-2} + C(M)|\mb H|(r')^{-1} -2|\mb H|^2\varphi)d\mathcal{H}^n \\
            &\leq  \, 2e^{-\Lambda s} \int_{\overline\Gamma_s\cap B_{r'}} \Phi_{(w(t),t)}\left( C(M)(r')^{-2} + 2(1-\varphi)|\mb H|^2 \right)d \mathcal{H}^n \\
            &\leq  e^{-\Lambda s} \int_{\overline\Gamma_s\cap B_{r'}} \Phi_{(w(t),t)}C_2\cdot(r')^{-2} \, d \mathcal{H}^n\\
            \implies e^{-\Lambda t}&\int_{\overline\Gamma_t} \Phi_{(w(t),t)} \, f \, \varphi_{r'} \\
            \quad &\leq \, e^{-\Lambda(t - \delta(t))}\int_{\overline\Gamma_{t-\delta(t)}}\Phi_{(w(t),t)} \, f \, \varphi_{r'} \, d\mathcal{H}^n \,+\, \int_{t - \delta(t)}^t e^{-\Lambda s}\int_{\overline\Gamma_s \cap B_{r'}} \Phi_{(w(t),t)}C_2\cdot (r')^{-2} \, d\mathcal{H}^n,
        \end{align*}
        where $C_2 = C_2(M,\mu,\epsilon_0,K,\widehat{K})$. The final integral can be estimated by Corollary \ref{cor-boundedmonotonicityintegral}, giving the estimate:
        \begin{equation}
            \int_{\overline\Gamma_t}\Phi_{(w(t),t)}|\theta_t - \overline\theta|^2\varphi_{r'} \, d\mathcal{H}^n \, \leq \, e^{\Lambda\delta(t)}\int_{\overline\Gamma_{t-\delta(t)}}\Phi_{(w(t),t)}|\theta_{t-\delta(t)} - \overline\theta|^2\varphi_{r'} \, d\mathcal{H}^n \, + \, C_3\delta(t). \label{eq-typeIIintegralestimate}
        \end{equation}
        for $C_3= C_3(M,\mu,\iota,L_0,R_0,t_1,T,x_0,r',K,\widehat{K})$ not depending on $x$ or $t$.

        For sufficiently large $t$, $\varphi_{r'}(w) = 1$; therefore the left hand side of this estimate is precisely $|\theta_t - \overline \theta|^2$. Finally, we relate the right hand side to an integral on $\widetilde \Gamma^{\lambda_i}_{-1}$:
        \begin{align*}
            |\theta_t(w) - \overline\theta|^2 \,
            &\leq \, e^{\Lambda\delta(t)}\int_{\overline\Gamma_{t - \delta(t)}} \Phi_{(w,t)}|\theta_{t-\delta(t)} - \overline\theta|^2\varphi_{r'} \, d\mathcal{H}^n \, + \, C_3 \delta(t)\\
            &= e^{\Lambda\delta(t)} \underbrace{\int_{\widetilde\Gamma^{\lambda_{i(t)}}_{-1}} \Phi_{(\lambda_{i(t)}(w-z),\,\lambda_{i(t)}^2(t-T))}|\theta^{i(t)}_{-1} - \overline\theta|^2\varphi_{\lambda_{i(t)} r'}  \, d\mathcal{H}^n}_{I} \, + \,C_3 \delta(t) &&\text{by \eqref{eq-huiskenrescaling}.}
        \end{align*}

        \item[3.] We now estimate the integral $I$ to produce a uniform bound on the Lagrangian angle of the rescaled flow.
        
        In this section, we will abuse notation and write $w = w(t)$, $i = i(t)$. By the choice of $w$, and defining $w_i := \lambda_i w$, we have the following bounds:
        \begin{gather}
            \lambda_i = (T-t_i)^{-\frac{1}{8}} \leq (T-t)^{-\frac{1}{8}} =\lambda(t),\notag\\
            |w_i| = \lambda_i|w| < \lambda(t)\zeta(t) R < C(n,R)(T-t)^{\frac{3}{8}}, \label{eq-typeiilambdaibounds}\\
            \lambda_i^2(T-t) < \lambda(t)^2(T-t) < (T-t)^{\frac{3}{4}}.\notag
        \end{gather}
        Consider the integral $I$, and split into two integrals as follows:
        \begin{align*}
            I \, &\leq \, \underbrace{\int_{\widetilde \Gamma^{\lambda_i}_{-1}} \left| \Phi_{(w_i,\,\lambda_i^2(t-T))}-\Phi_{(0,0)} \right|\pi^2 \varphi_{\lambda_i r'} \, d\mathcal{H}^n}_{I_1} \, + \, \underbrace{\int_{\widetilde \Gamma^{\lambda_i}_{-1}} \Phi_{(0,0)}|\theta^i_{-1} - \overline\theta|^2\varphi_{\lambda_i r'}\, d\mathcal{H}^n}_{I_2}.
        \end{align*}
        To estimate $I_1$, we need to estimate the difference in the monotonicity kernels. Firstly, note that for sufficiently large $i$, we have $(1-\lambda_i^2(T-t))^{\frac{n}{2}}>\frac{1}{2}$. Furthermore, by Taylor's theorem there exists $\varepsilon$ for which if $|x| < \varepsilon$ then $|e^{x}-1|<2|x|$, $|(1+x)^{-\frac{n}{2}}-1|<n|x|$, etcetera. Therefore, taking $t$ sufficiently close to $T$, we have the following estimate on $B_{\lambda_i r'}$:
        \begin{align*}
            \left| \Phi_{(w_i,\,\lambda_i^2(t-T))}-\Phi_{(0,0)} \right| \, &\leq\, \frac{2e^{-\frac{|x|^2}{4}}}{(4\pi)^{\frac{n}{2}}}\left| e^{\frac{|x|^2}{4}-\frac{|w_i - x|^2}{4(1-\lambda^2_i(T-t))}}-1 \right| \, + \, \frac{e^{-\frac{|x|^2}{4}}}{(4\pi)^{\frac{n}{2}}}\left| \frac{1}{(1-\lambda^2_i(T-t))^{\frac{n}{2}}}-1 \right|\\
            &\leq C(n) e^{-\frac{|x|^2}{4}}\left(\left| |x|^2 - \frac{|w_i-x|^2}{1-\lambda_i^2(T-t)}\right| + \lambda_i^2(T-t) \right)\\ 
            &\leq C(n)e^{-\frac{|x|^2}{4}}\left(\left|x - \frac{x-w_i}{\sqrt{1 - \lambda_i^2(T-t)}} \right|\left(3|x| + 2|w_i|\right) + \lambda_i^2(T-t) \right)\\
            &\leq  C(n)e^{-\frac{|x|^2}{4}}\left(\left(|x|\lambda_i^2(T-t) + 2|w_i|\right)\left(3|x| + 2|w_i|\right) + \lambda_i^2(T-t) \right)\\
            &\leq C(n,r',R)e^{-\frac{|x|^2}{4}}(T-t)^{\frac{1}{4}},
        \end{align*}
        where the final line uses \eqref{eq-typeiilambdaibounds}. Using Corollary \ref{cor-boundedmonotonicityintegral}, we conclude that $I_1$ converges to $0$ as $t \to T$ uniformly in $x \in \sigma_{\zeta(t)^{-1}}^{-1}(\overline\Gamma_t)\cap \widetilde U_R$.
        
        For $I_2$, note that $\theta^i_{-1}$ converges uniformly to $\overline\theta$ on any compact set. We may estimate $I_2$ on annuli (analogously to the proof of Corollary \ref{cor-boundedmonotonicityintegral}) and use a diagonal argument to show that $I_2 \to 0$ as $t \to T$, uniformly in $x \in \sigma_{\zeta(t)^{-1}}^{-1}(\overline\Gamma_t)\cap \widetilde U_R$. The same is therefore true for $I$, and therefore also for $|\theta_t(w) - \overline\theta|^2$ by part 2. 

        Finally, we relate this back to the Lagrangian angle of the rescaled submanifold, which we denote $\widetilde \Gamma^\zeta_t := \sigma_{\zeta(t)^{-1}}^{-1}(\overline\Gamma_t)$ for convenience. Denote the Lagrangian angle of $\widetilde \Gamma^\zeta_t$ with respect to the pullback form $\widetilde \Omega_{\zeta(t)^{-1}}$ by $\widetilde \theta^\zeta_t$, and with respect to the static form $\Omega_0$ by $(\theta_0^\zeta)_t$. In total, we have shown in parts $2$ and $3$ that for all $R>0$ there is a function $\tau:(t_1,T) \to \mathbb{R}_{>0}$ 
        that converges to zero as $t \to T$ such that for $x \in \widetilde \Gamma^\zeta_t \cap \widetilde U_R$, $|\widetilde \theta^\zeta_t(x) - \overline\theta| < \tau(t)$. Furthermore, by Proposition \ref{prop-curveestimates}, we have that for $x \in \widetilde \Gamma^\zeta_t \cap \widetilde U_R$,
        \begin{equation}\label{eq-typeiianglebound}
            |(\theta^\zeta_0)_t - \overline\theta| \, \leq \, |(\theta^\zeta_0)_t - \widetilde \theta^\zeta_t| + |\widetilde\theta^\zeta_t - \overline\theta| \leq C(R)\zeta(t) \, + \, \tau(t) =: \tau_0(t) \to_{t \to T} 0.
        \end{equation}

        \item[4.] We now use the Lagrangian angle convergence to deduce $C^0$-closeness of our continuously rescaled Lagrangian to the special Lagrangian $\Lambda_{l,\overline\theta}$.

        Consider a fixed $R > 1$. Consider the rescaled curve $(\gamma^\zeta_0)_t := \zeta(t)^{-1} \cdot (\gamma_0)_t$ which lies in the ball $ B_{\zeta(t)^{-1}r}$ and the wedge $\mathcal{W}$. Define $\eta^\zeta_t$ to be the image of $(\gamma^\zeta_0)_t$ under the map $g_{\overline\theta,k}(z) := e^{-i\overline\theta}z^k$. By part 3 and \eqref{eq-etaangle}, inside the ball $B_{R^k} \subset P_v$, we have the bound $|\arg((\eta^\zeta_t)')| = |(\theta^\zeta_0)_t - \overline\theta| < \tau_0(t)$; therefore there exists $t_2 \in (t_1,T)$ such that for $t \in (t_2,T)$, $B_R \subset B_{\zeta(t)^{-1}r}$ and there exists $f:[-R^k,R^k] \to \mathbb{R}$ such that $\eta^\zeta_t \cap B_R = \{(x,f_t(x))\,:\,x \in [-R^k,R^k]\}\cap B_R$.
        
        Now, by definition of $\zeta(t)$, $\eta^\zeta_t$ is tangent to the unit circle $S^1 \subset P_v$ at some point with angle $\alpha(t)$ with the $y$-axis: by the angle bound \eqref{eq-typeiianglebound} this angle satisfies $|\alpha(t)-\frac{\pi}{2}| < \tau_0(t)$. By this bound and the above gradient bound, $f_t$ converges on the subdomain $(-\sqrt{R^{2k} + 1},\sqrt{R^{2k} + 1})$ as $t \to T$ to either $1$ or $-1$. Without loss of generality, say that $f_t \to 1$; the other case is analogous.

        This convergence of $f_t$ to $1$ corresponds to $C^0$-convergence of $(\gamma^\zeta_0)_t$ to $\widetilde l_{l,\overline\theta}$ on $B_R$ via the function $g_{\overline\theta,k}$. This in turn corresponds to $C^0$-convergence of $\widetilde \Gamma^\zeta_t$ to $\Lambda_{1,l,\overline\theta}$ on $\widetilde U_R$.

        \item[5.]
         We now observe that the convergence of $\widetilde \Gamma^\zeta_t$ is in fact smooth. We denote the second fundamental form of $\widetilde \Gamma^\zeta_t$ with respect to the rescaled ambient metric $\widetilde{g}_{\zeta(t)^{-1}}$ by $A^\zeta$. Due to the choice of rescaling and Propositions \ref{prop:CurvatureEstimate} and \ref{prop:HigherEstimates}, for all $k\in \mathbb{Z}_{\geq 0}$
        \[|\n^k_{\widetilde{g}_{\zeta(t)^{-1}}}A^\zeta|_{\widetilde{g}_{\zeta(t){-1}}}\leq \widetilde{C}_k\ .\]
        The rescaled metrics $\widetilde{g}_{\zeta(t)^{-1}}\ra g_0$ smoothly on $\widetilde U_R$, so there is a $t_3>t_2$ such that 
        \[|\n^k_{g_0}A^\zeta|_{g_0}\leq C_k\ .\]
        As $\sigma_{\zeta(t)^{-1}}^{-1}(\overline\Gamma_t)$ converges to $\Lambda_{1,l,\overline\theta}$ on $\widetilde U_R$ in $C^0$, the above estimates and H\"older interpolation inequalities (see e.g. \cite[Theorem 8.8.1]{KrylovHoelderBook}),  imply that $\sigma_{\zeta(t)^{-1}}^{-1}(\overline\Gamma_t)$ converges to $\Lambda_{1,l,\overline\theta}$ on $\widetilde U_R$ in $C^k$ for any $k$.

        \item[6.] Finally, we deduce convergence of any sequence of parabolic rescalings to $\Sigma_{l-1,\overline\theta} \cup \Sigma_{l,\overline\theta}$.

        Redefine $\lambda_i$ to be \textit{any} sequence of rescaling factors, $\lambda_i \to \infty$, and fix a time $t < T$ and $R > 0$. 

        Then:
        \begin{align*}
            (\gamma^{\lambda_i}_0)_s &:= \lambda_i \cdot (\gamma_0)_{T+\lambda_i^{-2}s} = \lambda_i\cdot \zeta(T + \lambda_i^{-2}s) \cdot (\gamma_0^\zeta)_{T+\lambda_i^{-2}s}\\
            \implies \eta^{\lambda_i}_s &:= g_{\overline\theta,k}((\gamma^{\lambda_i}_0)_s) \, = \, (\lambda_i \cdot \zeta(T + \lambda_i^{-2}s))^{k} \cdot \eta^\zeta_s.
        \end{align*}
        We already know that as $i \to \infty$, $\eta^\zeta_t \to 1$. Furthermore, since $\zeta(t)^{-1}\sqrt{T-t} \to \infty$ as $t \to T$, setting $t_i(s) :=T + \lambda_i^{-2}(s)$ we have $\lambda_i \cdot \zeta(T + \lambda_i^{-2}s) = \frac{\zeta(t_i(s))}{\sqrt{T-t_i(s)}}\sqrt{-s} \to 0$ for all $s<0$.

        It follows that $\eta^{\lambda_i}_s \to 0$ (from above the origin) for all $s >0$. This corresponds to smooth convergence locally away from the origin of $\widetilde \gamma^{\lambda_i}_0$ to $\widetilde c_{l-1,\overline\theta}\cup \widetilde c_{l,\overline\theta}$, which in turn corresponds to smooth convergence away from $\mathcal{T}$ locally of $\widetilde \Gamma^{\lambda_i}$ to $\Sigma_{l-1,\overline\theta}\cup \Sigma_{l,\overline\theta}$. This finishes the proof of b).
    \end{itemize}
\end{proof}

\subsection {Proof of Main Theorems 2 and 3}

Finally, we see that Theorem \ref{thm:TypeIIuniqueness} directly implies Main Theorems 2 and 3.

\begin{proof}[Proof of Main Theorem \ref{thm-maintypei}]

Assume that $L_t$ forms a singularity at $(z,T)$. Near $(z,T)$, by Proposition \ref{prop-timewiseconnectedcomponents} we may represent the flow as a union $\bigcup_{t \in [t_0,T)} (L_t \cap U_{r_0}') \times \{t\} \, = \, \bigcup_{j=1}^{J''} \overline \Gamma_j$, for suitable $t_0, r_0$. By embeddedness, either zero or one of the $\overline \Gamma_j$ are of non-principal type (depending on whether $z \in L_0$); we denote it $\overline \Gamma_*$ so that after reordering, $\bigcup_{t \in [t_0,T)} (L_t \cap U_{r_0}') \times \{t\} \, = \, \chi\overline \Gamma_* \cup \bigcup_{j=1}^{J'} \overline \Gamma_j$ for $\chi = 0$ or $1$ and $J' := J'' - \chi$. It then follows that the rescaled flows $\widetilde L^i_t$ (as defined in \eqref{eq-intrinsicrescalings}) satisfy $\widetilde L^i_t = \chi (\widetilde \Gamma_*^i)_t \cup \bigcup_{j=1}^{J'} (\widetilde \Gamma^i_j)_t$. 

Now by Theorem \ref{thm:TypeIIuniqueness}, we see that if $\overline \Gamma_j$ forms a singularity at $(z,T)$, then $\widetilde \Gamma^i_j$ converges locally smoothly away from $\mathcal{T}$ to $\Sigma_{l_j-1, \overline \theta_j}\cup \Sigma_{l_j, \overline\theta_j}$ for some $l_j \in \{1, \ldots, 2k\}$, $\overline\theta_j \in \mathbb{R}$. If $\overline\Gamma_j$ is a component of principal type which does not form a singularity at $(z,T)$, then the rescaling $\widetilde \Gamma^i_j$ escapes every compact set and does not contribute to the limit. Indeed if $\overline \Gamma_j$ approached $z$ as $t \to T$, then the curvature would become unbounded by Proposition \ref{prop-sfflowerbound}, and so a singularity would form. If $\overline\Gamma_*$ is present (i.e. $\chi = 1$), then Proposition \ref{prop-componentisprincipal} implies that its curvature is uniformly bounded up to time $T$. The rescalings $\widetilde \Gamma_*^i$ therefore converge locally smoothly to the flat tangent plane $\Sigma_{l_*, \overline \theta_*}$. Altogether, after reordering, it follows that $\widetilde L^i$ converges locally smoothly away from $\mathcal{T}$ in the smooth sheeted sense to the Lagrangian cone $\chi\Sigma_{l_*, \overline\theta_*} + \sum_{j=1}^J\left(\Sigma_{l_j-1, \overline \theta_j}\cup \Sigma_{l_j, \overline\theta_j}\right)$ for some $J \leq J'$.

Finally, since $D_0\Phi_{r_0} = \mathrm{Id}$, it follows from Lemma \ref{lem-changingconvergencemappings} that any sequence of Type I rescalings as defined in Definition \ref{def-typeiblowup} converges to the above Lagrangian cone, as claimed.
\end{proof}

\begin{proof}[Proof of Main Theorem \ref{thm-maintypeii}]

The claimed decomposition into timewise connected components is provided by Proposition \ref{prop-timewiseconnectedcomponents}. Then, for any $\Gamma$ forming a singularity at $(z,T)$, Theorem \ref{thm:TypeIIuniqueness} gives that 
\begin{equation}
    \zeta(t)^{-1}\Phi_{r_0}^{-1}(\overline\Gamma_t)
    \longrightarrow \Lambda_{l,\theta} \label{eq-proofofmt3convergence}
\end{equation}
locally smoothly as $t\to T$.

Since $D_0\Phi_{r_0} = D_0 \exp_z = \mathrm{Id}$ and $\zeta(t) \to 0$, Lemma \ref{lem-changingconvergencemappings} implies that the map $\zeta(t)^{-1} \circ \exp_z^{-1} \circ \Phi_{r_0} \circ \zeta(t)$ converges locally smoothly to the identity. Therefore, the convergence of \eqref{eq-proofofmt3convergence} holds also for $\zeta(t)^{-1}\exp^{-1}_z(\overline\Gamma_t) = \zeta(t)^{-1}\exp^{-1}_z(G_z \cdot \Gamma_t)$, as required.
\end{proof}

\section{Examples}
\label{sec:examples}
We now illustrate our theory in three particular cases; $\mathbb{C}^n$ equipped with a linear action of $G \leq \SU(n)$, the hyperKähler Gibbons--Hawking Ansatz $(X^4,g,\omega_1,\omega_2,\omega_3)$ equipped with its $S^1$-action, and the Stenzel metric $(T^*S^n,g,J,\omega,\Omega)$ with an $\SO(p) \times \SO(q)$-action. Throughout, applications of the main theorems are assumed to satisfy their additional hypotheses.

Two important special Lagrangians recur throughout our examples, so we define them here for convenience; they are the symmetric Lawlor neck \cite{Lawlor1989} and the desingularisation of a pair of Harvey--Lawson $T^{k-1}$-cones \cite{Harvey1982}.
\begin{definition}[The $\SO(k)$-invariant Lawlor Neck]
Consider the diagonal $\SO(k)$ action on $\mathbb{C}^k \cong \mathbb{R}^k \oplus \mathbb{R}^k$,given by $A \cdot (x,y) := (Ax, Ay)$. The $\SO(k)$-invariant \textit{Lawlor neck} of angle $\overline\theta$ is defined by
\[ \Lambda_{\mathrm{Law}, \overline\theta} := \SO(k)\cdot \left\{(\widetilde l_{1,\overline\theta}(\alpha), 0, \ldots,0)\, : \, \alpha \in \left( -\tfrac{\pi}{2k},\, \tfrac{\pi}{2k}\right)\right\} \subset \mathbb{C}^k,\]
where $\widetilde l_{l,\overline\theta}$ is given by \eqref{eq-lawlorprofile}. The special Lagrangian $\Lambda_{\mathrm{Law},\overline\theta}$ is asymptotic to two $\SO(k)$-invariant planes, and indeed up to scaling and for $k \geq 3$ it is the unique closed, exact, embedded, asympototically conical special Lagrangian with these prescribed asymptotes by work of Imagi--Joyce--Dos Santos \cite{Imagi2016}.
\end{definition}

\begin{definition}[The Harvey--Lawson $T^{k-1}$-cone]\label{def-HL}
Consider the $T^{k-1}$ action on $\mathbb{C}^k$, where $T^{k-1} \leq \SU(k)$ is the standard diagonal maximal torus. The \textit{Harvey--Lawson} $T^{k-1}$-cone of angle $\overline\theta$ is defined by
\[ \Sigma_{\mathrm{HL}, \overline\theta} := T^{k-1}\cdot \left\{(\widetilde c_{0,\overline\theta}(r), \ldots,\widetilde c_{0,\overline\theta}(r))\, : \, r>0\right\} \subset \mathbb{C}^k,\]
where $\widetilde c_{l,\overline\theta}$ is the ray defined by \eqref{eq-rayprofile}. The pair of cones $\Sigma_{\mathrm{HL},\overline\theta} \cup e^{\frac{i\pi}{k}}\Sigma_{\mathrm{HL},\overline\theta}$ admits a special Lagrangian desingularisation, given by
\[ \Lambda_{\mathrm{HL}, \overline\theta} := T^{k-1}\cdot \left\{\tfrac{1}{\sqrt{k}}(\widetilde l_{1,\overline\theta}(\alpha), \ldots,\widetilde l_{1,\overline\theta}(\alpha))\, : \, \alpha \in \left( -\tfrac{\pi}{2k},\, \tfrac{\pi}{2k}\right)\right\} \subset \mathbb{C}^k,\]
where $\widetilde l_{l,\overline\theta}$ is given by \eqref{eq-lawlorprofile}.    
\end{definition}

\subsection{Linear Actions on $\mathbb{C}^n$}\label{sec-linear}

We first consider Lagrangian MCF in $\mathbb{C}^n$ which is cohomogeneity-one with respect to a \textit{linear} group action $G \leq \SU(n)$. We will denote by $\mu:\mathbb{C}^n \to \mathfrak{g}^*$ the standard moment map for this action (see \eqref{eq-standardmomentmap} for the explicit expression). This setting was the focus of \cite{Wood2022}; however in that work, the extra simplifying assumption that $L_t \subset \mu^{-1}(0)$ was made. We start by reviewing that special case.

\subsubsection{Semisimple Group Actions and the Zero Level Set Case}\label{sec-zerolevelsetexamples}

Consider a linear group action of $G \leq \SU(n)$ on $\mathbb{C}^n$, and assume that $F_0:L \to \mathbb{C}^n$ is an almost-calibrated cohomogeneity-one $G$-equivariant Lagrangian embedding such that $F_0(L) \subset \mu^{-1}(0)$. By Main Theorem \ref{thm-main}, the mean curvature flow $F_t$ of $F_0$ remains in the level set $\mu^{-1}(0)$. We remark that this containment condition occurs naturally in certain cases:
\begin{itemize}
    \item If $G$ is compact and semisimple, then $F_0(L) \subset \mu^{-1}(0)$.
    \item If $F_0:L \to \mathbb{C}^n$ is an \textit{exact} immersion, then $F_0(L) \subset \mu^{-1}(0)$ (see \cite[Proposition 4.10]{Wood2022}).
\end{itemize}
 
This situation is especially simple since $\mathbb{C}^n$ is its own symplectic slice neighbourhood around $0$; indeed comparing with Proposition \ref{prop-structurecohom1}, taking $v \in \mu^{-1}(0)\setminus \{0\}$ and denoting by $P_v$ the plane through $v$, we have $\mu^{-1}(0) = G \cdot P_v$. It follows that $\mu^{-1}(0)\setminus\{0\}$ consists entirely of principal orbits for the $G$ action on $\mu^{-1}(0)$, and $\{0\}$ is the unique singular orbit. Therefore, if $F_t$ forms a finite-time singularity at the spacetime point $(z,T)$, Main Theorem \ref{thm-main} states that $z$ must be the origin, and this is the only point at which $F_t$ forms a singularity.

From the Kähler quotient perspective, $Q := \mu^{-1}(0)/G$ is topologically $\mathbb{R}^2$, and the singular stratum descends to a point $Q_{sing} = \{\mathrm{pt}\}$. The flow of $L_t := F_t(L)$ descends to the flow of a curve $l_t := L_t / G$, and $L_t$ forms a singularity at time $T$ precisely if $l_t$ reaches $\{\mathrm{pt}\}$ at time $T$.

Now recalling the definitions of Proposition \ref{prop-splagsinTzM}, Main Theorem \ref{thm-maintypei} states that each singular local spacetime component of the flow contributes the $G$-orbit of a curve $\widetilde c_{l-1, \overline\theta}\cup \widetilde c_{l,\overline\theta}\subset P_v$ to the Type I blowup, and Main Theorem \ref{thm-maintypeii} states that, given a connected component $\Gamma$ of the flow (as in the statement), a continuous rescaling of the $\Gamma$ at the origin converges to the $G$-orbit of a curve $\widetilde l_{l,\overline\theta} \subset P_v$. Overall, in the case where $0 \notin L_0$ we recover the result of Madnick and the second author on singularity formation for cohomogeneity-one flows, namely \cite[Thm 1.2]{Wood2022}. 

The case $0 \in L_0$ was not considered in \cite{Wood2022}, as there the Lagrangians were assumed to consist solely of principal orbits. In this case, if a singularity occurs, Main Theorem \ref{thm-main} part 2 (see also Remark \ref{rem-thm-main}) implies that a spacetime connected component of the flow in a neighbourhood of the origin (\textit{not} including the origin) reaches the origin in finite time. This contradicts the almost-calibrated assumption, showing no singularity may occur in this case.

As a specific example, we may consider the case $G = \SO(n)$, in which case (up to a complex rotation) the Type I singularity model is a pair of flat Lagrangian $n$-planes through the origin $\Sigma_{0,\overline\theta} \cup \Sigma_{1,\overline\theta} = \SO(n) \cdot (\widetilde c_{0,\overline\theta} \cup \widetilde c_{1,\overline\theta})$, and the singularity model of Theorem \ref{thm-maintypeii} is the $\SO(n)$-invariant Lawlor neck $\Lambda_{\mathrm{Law}, \overline\theta}$. The case of $\SO(n)$-invariant Lagrangian MCF was previously studied in detail in work of the second author \cite{wood_singularities_2024}. There are many other examples of semisimple groups admitting cohomogeneity-one Lagrangians - for a full classification in the case of $G$ simple, see \cite[Fig. 3]{Wood2022}.

\subsubsection{Linear Abelian Group Actions}
We now consider a case where the singular orbits are nontrivial; such cases were not considered in \cite{Wood2022}. Consider the diagonal action of the torus $T^{n-1}\leq \SU(n)$ on $\mathbb{C}^n$. The standard moment map for this action is given by
\begin{align}
    \mu&:\mathbb{C}^n \to (\mathfrak{t}^{n-1})^* \cong i\mathbb{R}^{n-1}, \quad 
    \mu(z) := \frac{-i}{2n}(n|z_1|^2-|z|^2,\ldots,\,n|z_n|^2-|z|^2),\label{eq-abelianmomentmap}
\end{align}
so that the moment map level set at $\xi = (\xi_1,\ldots,\xi_n)$ where $\sum_{i=1}^n\xi_i = 0$ may be expressed as 
\begin{equation*}
    \mu^{-1}(\xi)  = \{ z \in \mathbb{C}^n \, : \, |z_i|^2 - |z_1|^2 \, = \, -2i(\xi_1 - \xi_i)\}.
\end{equation*}
For a full description of the orbit types of this action, see \cite[Ex. 3.8]{Wood2022}. In particular, recall that for $z \in \mathbb{C}^n$, $\mathcal{O}_z$ is singular for the action if and only if $|z_i|=|z_j|=0$ for some $i,j \in \{1,\ldots,n\}$, $i \neq j$. The dimension of a singular orbit is $(n-k)$, where $k$ is the number of vanishing coordinate functions, and the dimension of the principal orbits is $(n-1)$.

Fix $\xi \in i\mathbb{R}^{n-1}$, and assume for simplicity by permuting the coordinates that $(-i)\xi_1 \geq (-i)\xi_2 \geq \ldots \geq (-i)\xi_n$. The level set $\mu^{-1}(\xi)$ may then be parametrised as
\[ \mu^{-1}(\xi) \, = \, \big\{(re^{i\varphi_1}, \sqrt{r^2 - 2i(\xi_1 - \xi_2)}e^{i\varphi_2}, \ldots, \sqrt{r^2 - 2i(\xi_1 - \xi_n)}e^{i\varphi_n}) \, : \, r \in [0,\infty), \varphi_i \in [0,2\pi) \big\}. \]
From this expression, it is clear that the level sets $\mu^{-1}(\xi)$ are connected and of dimension $(n+1)$, and that there is at most one singular orbit for each level set, with all other orbits principal and of dimension $(n-1)$. Furthermore, there is a singular orbit if and only if $\xi_1 = \xi_2 = \ldots = \xi_l (\neq \xi_{l+1})$ for some $2 \leq l \leq n$, in which case the singular orbit is
\begin{equation}
    \mu^{-1}(\xi)_{sing} = \mu^{-1}(\xi) \cap \{z_1 = z_2 = 0\} \, = \, \mathcal{O}_{(0,\ldots,0,\sqrt{-2i(\xi_1 - \xi_{l+1})}, \ldots, \sqrt{-2i(\xi_1 - \xi_n)})}.\label{eq-abeliansingularorbit}
\end{equation} 
Main Theorem \ref{thm-main} describes the behaviour of a Lagrangian mean curvature flow invariant with respect to this group action. Explicitly, if $F_t:L \times [0,T)$ is a $T^{n-1}$-invariant almost-calibrated Lagrangian mean curvature flow forming a singularity at the spacetime point $(z,T)$, then:
\begin{itemize}
    \item There exists $\xi \in i\mathbb{R}^{n-1}$ for which $L_t \subset Z := \mu^{-1}(\xi)$
    \item The singularity occurs along the unique singular orbit of $Z$, given by \eqref{eq-abeliansingularorbit} after a coordinate permutation.
    \end{itemize}

We now consider the structure of the tangent space $T_z M$ at the singular orbit. Assume as before that $(-i)\xi_1 \geq \ldots \geq (-i)\xi_n$ so that the unique singular orbit in $\mu^{-1}(\xi)$ is given by \eqref{eq-abeliansingularorbit}; we denote it $\mathcal{O}_{sing}$. At $z := (0,\ldots,0,\sqrt{-2i(\xi_1 - \xi_{l+1})}e^{i\varphi_{l+1}}, \ldots, \sqrt{-2i(\xi_1 - \xi_n)}e^{i\varphi_{n}}) \in \mathcal{O}_{sing}$, the tangent space $T_z \mathbb{C}^n$ admits a natural action of $G_z \ltimes \mathcal{T}$, where in our case:
\begin{equation}\label{eq-abelianorbittangent}
     \mathcal{T} \, = \, T_z \mathcal{O}_z \, = \, \{0\}^{l} \oplus ie^{i\varphi_{l+1}}\mathbb{R}\oplus \ldots \oplus ie^{i\varphi_n}\mathbb{R}, \quad G_z \, = \, T^{l-1},
\end{equation}
where $T^{l-1} \leq \SU(l)$ acts diagonally on the first $l$ coordinates. We then have the $G_z$-invariant linear decomposition:
\begin{equation}
    T_z M \, = \, \mathcal{T} \oplus W \oplus V, \quad W = J\mathcal{T}, \quad V = \mathbb{C}^l \oplus \{0\}^{n-l}.
\end{equation}
Main Theorems \ref{thm-maintypei} and \ref{thm-maintypeii} now describe the blowups of the LMCF singularity. Explicitly, given a connected component $\Gamma$ as in Proposition \ref{prop-timewiseconnectedcomponents}/Theorem \ref{thm-maintypeii} and defining $\zeta(t):[t_0,T) \to \mathbb{R}_{\geq 0}$ to be the ambient distance of $\Gamma_t$ to $z$, then there exist $l\in \mathbb{Z}$, $\overline\theta \in \mathbb{R}$ such that
\[ \zeta(t)^{-1} \cdot \exp_z^{-1}(\Gamma_t) \to_{t \to T} \Lambda_{l, \overline\theta},\]
where
\[\Lambda_{l,\overline\theta} = \left\{(\widetilde l_{l,\overline\theta}(\alpha)\cdot \sigma, t) \, : \, t \in \mathcal{T},\, \alpha \in (-\tfrac{\pi}{2k},\tfrac{\pi}{2k}), \, \sigma \in T^{l-1}\cdot\sum_{i=1}^l\mathbf{e}_i\right\} \, = \, \Lambda^{\mathbb{C}^l}_{\mathrm{HL},\overline\theta} \times \mathcal{T} \subset \mathbb{C}^n,\]
for $\Lambda^{\mathbb{C}^l}_{\mathrm{HL},\overline\theta}$ the desingularisation of the Harvey-Lawson cone as in Definition \ref{def-HL}.

\subsection{The Gibbons--Hawking Ansatz}\label{sec-GH}

We now consider the Gibbons--Hawking Ansatz, which describes hyper-K\"ahler $4$-manifolds admitting a tri-Hamiltonian $S^1$-action by work of Bielawski \cite{Bielawski1999}. Since hyper-Kähler $4$-manifolds are also Calabi--Yau, these manifolds provide us with a testing ground for cohomogeneity-one Lagrangian mean curvature flow in a non-flat ambient space. This case has been extensively studied in prior work of Lotay--Oliveira \cite{Lotay2020,Lotay2023}.

\subsubsection*{The Construction}

We briefly recall the construction. Let $Y \subset \mathbb{R}^3$ be an open set with coordinates $(\mu_1,\mu_2,\mu_3)$, and let $S = \{p_1,\ldots,p_N\} \subset Y$ be a finite set of points. Let $\widehat\mu:\widehat X \to Y\setminus S$ be a principal $S^1$ bundle, with Chern number 1 on a small sphere $\partial B_{p_i}(\varepsilon)$ around each point $p_i \in S$ (i.e. the bundle locally has the topology of the Hopf fibration near each $p_i$).

Let $\phi : Y \setminus S \to \mathbb{R}_{>0}$ be a positive harmonic function, and let $\eta$ be a connection one-form on $\widehat X$ satisfying the monopole equation:
\[
*_{\mathbb{R}^3} d\eta = - d\phi.
\]
Then the \textit{Gibbons--Hawking metric} on $\widehat X$ is defined by
\[
g = \phi^{-1}\eta^2 + \phi(d\mu_1^2+d\mu_2^2+d\mu_3^2).
\]
It is a hyper-Kähler metric, where the associated hyper-K\"ahler forms are
\begin{align*}
\omega_1 &= \eta \wedge d\mu_1 + \phi\, d\mu_2 \wedge d\mu_3,\quad \omega_2 &= \eta \wedge d\mu_2 + \phi\, d\mu_3 \wedge d\mu_1,\quad \omega_3 &= \eta \wedge d\mu_3 + \phi\, d\mu_1 \wedge d\mu_2,
\end{align*}
with corresponding almost-complex structures $J_i:T\widehat X \to T\widehat X$ given by $\omega_i(\cdot,\,\cdot) = g(J_i\cdot,\,\cdot)$. 

Our topological assumptions imply that there exists a smooth completion $X \supset \widehat X$ with a projection $\mu: X \to Y$ compatible with $\widehat \mu$, obtained by adding $N$ points $\{x_1,\ldots,x_N\}$ satisfying $\mu(x_i) = p_i$. The circle action on the principal bundle $\widehat X$ and hyperKähler structures $\omega_1,  \omega_2, \omega_3$ may be seen to smoothly extend to $X$, furthermore the circle action preserves the hyper-K\"ahler structure and the map $\mu = (\mu_1,\mu_2,\mu_3):X \to \mathbb{R}^3$ is the hyper-K\"ahler moment map of the action. The $S^1$-orbits in $\widehat X$ are the principal orbits for the action, and the points $\{x_1,\ldots,\,x_N\}$ are the singular orbits.

We now fix an $S^1$-invariant Calabi--Yau structure on the hyperKähler manifold $X$. For instance, we may define $\Omega_3 := \omega_1 + i\omega_2$ \footnote{There are many other choices of Calabi--Yau structure on $(X,g)$. Up to a change of coordinates on $\mathbb{R}^3$ there is no loss of generality in choosing $(J_3,\omega_3, \Omega_3)$; see \cite{Lotay2020} for further details.} This structure is parallel with respect to $g$ and satisfies the complex volume form condition (see \eqref{eq-complexvolumeform}), and so $(X,g,J_3,\omega_3,\Omega_3)$ is a Calabi--Yau structure. The $S^1$-action is Hamiltonian Calabi--Yau with scalar moment map $\mu_3 : X \to \mathbb{R}$.

\begin{example}\label{ex-eguchihanson}
    If $Y = \mathbb{R}^3$, $S = \{p,-p\}$ for $p \in \mathbb{R}^3 \setminus \{0\}$ and $\phi(x) = \frac{1}{2|x - p|} + \frac{1}{2|x+p|}$ for $x \in \mathbb{R}^3\setminus\{p,-p\}$, then the total space $X$ is topologically $T^*S^2$, and the resulting complete hyperKähler manifold is known as the \textit{Eguchi--Hanson space}. It is asymptotic to the flat metric $\mathbb{R}^4 / \{\pm 1\}$. More generally, one may choose any configuration for $S$, and define $\phi(x) = \sum_{i=1}^N \frac{1}{2|x-p_i|}$; the resulting manifold is referred to as the \textit{multi-Eguchi--Hanson space}.

    For other examples, including those of differing asymptotic volume growth or infinite topology, see \cite[\S 2.2]{Lotay2020}.
\end{example}

\subsubsection*{$S^1$-invariant Lagrangian MCF in the GH Ansatz}

Let $F_0:L \to X$ be an $S^1$-invariant complete Lagrangian submanifold. Then there exists $c \in \mathbb{R}$ such that $L \subset \mu_3^{-1}(c)$, where here the level set $\mu_3^{-1}(c)$ of the moment map $\mu_3$ is simply the preimage by the projection $\mu$ of a plane $P_c$ in $\mathbb{R}^3$:
\begin{equation}
    Z := \mu_3^{-1}(c) = \mu^{-1}(\{(x,y,c) \, : \, x,y \in \mathbb{R}\}) =: \mu^{-1}(P_c).
\end{equation}
Our embedded $S^1$-invariant Lagrangian $F_0 : L \to \mu^{-1}(c) \subset X$ is then given by the lift of an embedded curve $\gamma_0: \gamma \to P_c$, the ends of which must diverge to infinity or converge to points in the set $S$. The mean curvature flow $F:L \times[0,T) \to X$ of $F_0$ may be described by the flow $\frac{d \gamma_t}{dt} \, = \, \frac{1}{\phi}\kappa_t$ (see \cite[(6.1)]{Lotay2020}).

The principal orbits in $\mu^{-1}(c)$ are the circle fibres over points of $P_c \setminus S$, while the singular orbits are the isolated points in the preimage of $P_c \cap S$. Therefore:
\begin{itemize}
    \item $Z_{\mathrm{prin}} = \mu^{-1}(P_c \setminus S)$ is a smooth $3$-manifold foliated by $1$-dimensional principal orbits,
    \item $Z_{\mathrm{sing}} = \mu^{-1}(P_c \cap S) = \mu_3^{-1}(c) \cap \{x_1,\ldots,\,x_N\}$ is a union of isolated fixed points.
\end{itemize}
We note that unlike the examples of Section \ref{sec-linear}, there may be \textit{multiple} singular orbits $x_i = \mathcal{O}_{x_i}$ in the moment map level set $\mu_3^{-1}(c)$. By Main Theorem \ref{thm-main}, the flow $F_t$ forms a finite-time singularity precisely when the principal part $F(L_\mathrm{prin})$ reaches one of these singular orbits, or equivalently when the interior of the corresponding flow of curves $\gamma_t$ reaches $P_c \cap S$.

We now consider blowup models. Assume that we are in the setting of Main Theorem \ref{thm-main}, and that $L_t$ forms a singularity at $(x_i,T)$. Near the point $x_i \in X$, the fibration has the geometry of the Hopf fibration, so we can choose $\omega_3$-Darboux coordinates\footnote{For more details on the definition of $\Phi$ in the general case, recall Section \ref{sec-symplecticslice}. Indeed in this case the orbit $\mathcal{O}_{x_i}$ and the spaces $\mathcal{T}, W$ are trivial, so we may choose $\Phi = \phi_r: U \to B_r(\mathbb{C}^2)$ where $\phi_r$ is as in Theorem \ref{thm-symplecticslice}.} $\Phi: U \to \mathbb{C}^2$ on an open $S^1$-invariant neighbourhood $U \ni x_i$ such that:
\begin{itemize}
    \item $\Phi(x_i) = (0,0)$, $D\Phi_{x_i} = \mathrm{Id}$,
    \item $\Phi$ is a symplectomorphism, i.e. $\Phi^*\omega_0 = \omega_3$,
    \item $\Phi$ is $S^1$-equivariant with respect to the diagonal action on $C^2$, $e^{i\theta}\cdot (z_1,z_2) := (e^{i\theta}z_1,\,e^{-i\theta}z_2)$.
\end{itemize}
It follows that $(\mu_3 \circ \Phi^{-1}) = c + \frac{1}{2}(|z_2|^2 - |z_1|^2)$, where $\mu$ is the standard moment map for the $S^1$-action on $C^2$.

For the blowup models, we note that as in Section \ref{sec-zerolevelsetexamples}, the stabiliser at the singular points is the entire group, $S^1$, and the orbit at those points is trivial. Therefore, the blowup models are $S^1$-invariant special Lagrangians in $\mathbb{C}^2$. More precisely, Main Theorems \ref{thm-maintypei} and \ref{thm-maintypeii} give that a Type I blowup of a connected component $\Gamma$ of the flow at a singular point $x_i$ is a pair of flat $2$-planes $\Sigma_{l-1,\overline\theta}\cup \Sigma_{l,\overline\theta}$, and the continuous rescaling $\zeta(t)^{-1}\cdot \exp_{x_i}^{-1}(\Gamma_t)$ converges to a Lawlor neck $\Lambda_{\mathrm{Law}, \overline\theta}$ in $\mathbb{C}^2$.

In fact more can be said - the almost-calibrated condition implies that the curve $l_t := \mu(L_t)$ satisfies \textit{global graphicality}. Using this it can be shown that only one connected component of the flow reaches the singular point $(p_i,T)$. Therefore there exists $l\in\mathbb{Z}$ and $\overline\theta \in \mathbb{R}$ for which any Type I blowup is $\Sigma_{l-1,\overline\theta}\cup \Sigma_{l,\overline\theta}$ and the continuous rescaling of the entire flow converges to $\Lambda_{l,\overline\theta}$. In particular, we recover the prior result of Lotay--Oliveira on blowup models for singularities of $S^1$-invariant Lagrangian mean curvature flow in the Gibbons--Hawking Ansatz \cite[Theorem 1.1 (a)]{Lotay2023}.

\subsection{The Stenzel Metric: Calabi--Yau Metrics on $T^*S^n$ and $T^*\mathbb{RP}^n$}\label{sec-Stenzel}

We provide two further non-flat examples in general dimension; a Calabi--Yau metric on $T^*S^n$ known as the \textit{Stenzel metric} generalising the Eguchi--Hanson space of Example \ref{ex-eguchihanson}, as well as (for $n$ odd) its $\mathbb{Z}_2$-quotient, a Calabi--Yau metric on $T^*\mathbb{RP}^n$. The latter gives an example of a group action with an \textit{exceptional orbit} (see Section \ref{sec-principalorbitthm} for the definition).

Calabi--Yau metrics on $T^*S^n$ and $T^*\mathbb{RP}^n$ were first studied in work of Candelas--de la Ossa \cite{candelas_comments_1990} and Stenzel \cite{stenzel_ricci-flat_1993}. In these manifolds, special Lagrangians have been studied by Anciaux \cite{anciaux_special_2007} and Hashimoto--Sakai \cite{hashimoto_cohomogeneity_2012} and mean curvature flow has been studied by Tsai--Wang \cite{tsai_mean_2018}.

\subsubsection*{Definition of the Metric}

There are two natural coordinate representations of the manifold on which the Stenzel metric is defined; as the cotangent bundle of the sphere, and as the complex sphere in $\mathbb{C}^{n+1}$:
\begin{align}
T^* S^n &:= \{(x,\xi) \in \mathbb{R}^{n+1}\times \mathbb{R}^{n+1} \, : \, |x|=1, \langle x, \xi\rangle = 0\}, \notag\\
M &:= \{z = (z_1,\ldots,z_{n+1}) \in \mathbb{C}^{n+1}\, : \, \sum_{i=1}^{n+1} z_i^2 \, = \, 1\}. \label{eq-stenzel}
\end{align}
There is a natural $\SO(n+1)$-action on both sets induced by the ambient diagonal action on $\mathbb{C}^{n+1}$, and an $\SO(n+1)$-equivariant diffeomorphism between them defined as a smooth extension of:
\[ \Phi:T^*S^n \to M, \quad \Phi(x,\xi) := x \cosh(|\xi|) \, + \, i \frac{\xi}{|\xi|}\sinh(|\xi|). \]
This space has a natural complex structure induced from $\mathbb{C}^{n+1}$, and a natural holomorphic volume form induced from that of $\mathbb{C}^{n+1}$ as follows:
\begin{equation}
    (\Omega_{\st})_z(\bm{V}_1,\ldots,\bm{V}_n) := (\Omega_0)_z(z,\bm{V}_1,\ldots,\bm{V}_n). \label{eq-StenzelOmega}
\end{equation} 
By work of Stenzel \cite{stenzel_ricci-flat_1993}, there exists a Ricci-flat metric on the space $M$, given by
\[ \omega_{\st} := i\partial\overline\partial (u(|z|)), \quad \text{where }u \text{ satisfies }\,\,  \frac{d}{dt}\left(\frac{d}{dt}(u(\cosh t) \right)^n \, = \, cn(\sinh t)^{n-1}\]
(see \cite[\S 2.2]{hashimoto_cohomogeneity_2012} for more details). This symplectic form is exact, with Liouville form $\lambda_{\st}$ satisfying $\omega_{\st} = d\lambda_{\st}$ defined by
\begin{equation}\label{eq-stenzelliouville}
    \lambda_{\st}(\bm{V}) \, := \, 2u'(r^2)\lambda_0(\bm{V}) \, = \, u'(r^2) \langle iz,\,\bm{V}\rangle.
\end{equation}

As in \cite{hashimoto_cohomogeneity_2012}, we consider the action of $G := \SO(p)\times\SO(q) \leq \SO(n+1)$ on $M \subset \mathbb{C}^{n+1}$, where $p+q = n+1$. The Lie algebra is spanned by the basis 
\[ \mathcal{B} := \{X_{ij} = E_{ji}-E_{ij}\,:\,1 \leq i<j\leq p \text{ or }p+1 \leq i < j \leq n+1\}, \]
where $E_{ij}$ is the matrix with zeros everywhere except a 1 in the $(i,j)$th position. Denote the elements of the dual basis of $\mathfrak{g}^*$ by $\theta_{ij}$. By Lemma \ref{lem-momentliouville}, a moment map $\mu:M \to \mathfrak{g}^*$ for the action is given by:
\begin{equation}\label{eq-stenzelmomentmap}
    \mu(z) \, = \, \lambda_{\st}\circ \rho_z \, = \, -\sum_{X_{ij} \in \mathcal{B}} 2 u'(r^2) \, \mathrm{Im}(z_i \overline z_j) \theta_{ij}.
\end{equation}

\subsubsection*{$G$-invariant Lagrangian MCF in the Stenzel Metric}

Now we consider the flow of a $G$-equivariant Lagrangian embedding $F_0:L \to M$. By Proposition \ref{prop-levelsetcontainment}, the image of $F$ lies in a level set $\mu^{-1}(\xi)$ at a central value $\xi \in Z(\mathfrak{g}^*)$. The set $Z(\mathfrak{g}^*)$ fixed by the coadjoint action depends on the values of $p$ and $q$, since if $p=1$ or $p\geq 3$ then $\SO(p)$ is semisimple. Here, we will focus on the case where $p,q \geq 3$ so that $Z(\mathfrak{g}^*) = \{0\}$; similar analyses apply for other cases as in \cite{hashimoto_cohomogeneity_2012}.

We therefore assume $p, q \geq 3$, and define $Z := \mu^{-1}(0)$. By \cite[\S 3.1]{hashimoto_cohomogeneity_2012}, $Z$ is defined by a profile surface:
\begin{equation}
    \mu^{-1}(0) \, = \, G \cdot \Pi \, := \, G\cdot \{\cos(\tau)\bm{e}_1 + \sin(\tau)\bm{e}_{p+1} \, : \, \tau = t + i\xi, \quad t, \xi \in \mathbb{R}\},
\end{equation}
in particular $Z$ is connected. The quotient $Q := Z/G$ has the geometry of an orbifold homeomorphic to $\mathbb{R}^2$, with two orbifold points $\{p_1 = \pi(\bm{e}_1), p_2 = \pi(\bm{e}_{p+1})\}$. Principal orbits of the $G$-action on $Z$ are diffeomorphic to $S^{p-1}\times S^{q-1}$ and therefore of dimension $n-1$, and there are precisely two singular orbits:
\begin{equation}\label{eq-stenzelsingularorbits}
    \sing \, = \, \mathcal{O}_{\bm{e}_1} \cup \mathcal{O}_{\bm{e}_{p+1}}, \quad \mathcal{O}_{\bm{e}_1} \cong S^{p-1}, \quad \mathcal{O}_{\bm{e}_{p+1}} \cong S^{q-1}.
\end{equation}
$G$-invariant Lagrangians in $\prin$ are cohomogeneity-one, and there are several possible topological types for such Lagrangians depending on the curve $l := L/G \subset Q$. For example, if $l$ contains \textit{both} orbifold points $\{p_1, p_2\}$ (as in the case of the special Lagrangian zero section $S^n \subset T^*S^n$) then $L$ is compact and $L \cong S^n$.

Main Theorem \ref{thm-main} gives that the $G$-invariant Lagrangian mean curvature flow $F:L \times [0,T) \to Z$ forms a singularity at a spacetime point $(z,T)$ only if $z$ is in one of the singular orbits of \eqref{eq-stenzelsingularorbits}. For the blowup analysis, assume for simplicity that $z = \bm{e}_1$. By \eqref{eq-stenzel}, the tangent space at $\bm{e}_1$ is given by $T_{\bm{e}_1}M = \mathrm{span}_\mathbb{C}(\bm{e}_2,\ldots\bm{e}_{n+1})$. Then the decomposition of $T_z Q$ as in \eqref{eq-introtangentspacedecomposition} is given by
\[ T_{\bm{e}_1} M = \mathcal{T} \oplus W \oplus V, \quad \mathcal{T} = T_{\bm{e}_1} \mathcal{O}_{\bm{e}_1} = \mathrm{span}_\mathbb{R}(\bm{e}_2,\ldots\bm{e}_p), \,\, W = J\mathcal{T}, \,\, V = \textrm{span}_\mathbb{C}(\bm{e}_{p+1},\ldots,\bm{e}_{n+1}).\]
Main Theorems \ref{thm-maintypei} and \ref{thm-maintypeii} now state that any Type I blowup of a connected, timewise connected component $\Gamma$ of the flow near $(\bm{e}_1,T)$ reaching $(\bm{e}_1,T)$ is given by a pair of $n$-planes, and the continuous rescaling converges to $\mathcal{T} \times \check \Lambda_{l,\overline\theta}$, where here $\check \Lambda_{l,\overline\theta} \cong \Lambda^{\mathbb{C}^q}_{\mathrm{Law}, \overline\theta}$ is an $\SO(q)$-invariant Lawlor neck in $V \cong \mathbb{C}^{q}$.

\subsubsection*{$\SO (n)$-invariant Lagrangian MCF in $T^*\mathbb{RP}^n$}

Now assume $n$ is odd, take $p=n$, $q=1$ in the above example, and consider the $\mathbb{Z}_2 = \{e, \iota\}$-action on $M$ given by $\iota(z) := -z$. Then $\overline M := M / \mathbb{Z}_2 \cong T^*\mathbb{RP}^n$ is smooth, and the $\SO (n)$-invariant structures $\{\Omega_{\text{St}}, \omega_{\text{St}}, \lambda_{\text{St}}, J\}$ descend to $\SO (n)$-invariant structures $\{\overline \Omega, \overline \omega, \overline\lambda, \overline J\}$ on $\overline M$, which give $\overline M$ the structure of a Calabi--Yau manifold. The map $\overline \mu := \overline \lambda \circ \rho$ is a moment map for the $\SO (n)$-action on $\overline M$. Denote the $\mathbb{Z}_2$-quotient map by $q : M \to \overline M$.

By a calculation we find that 
\begin{equation}
    \overline Z := \overline \mu^{-1}(0) = q(\mu^{-1}(0)) = q\left( \{ (w\alpha;\,z_{n+1}) \, : \, w, z_{n+1} \in \mathbb{C}, \, w^2 + z_{n+1}^2 = 1, \, \alpha \in S^{n-1}\}\right).
\end{equation}
This set is connected, with orbit and stabiliser types given in the following table:
\begin{center}
\begin{tabular}{ |c| c|c| }
\hline 
 Point & Stabiliser & Orbit \\ 
 \hline
 Generic point & $\SO(n-1)$ & $S^{n-1}$ \\  
 $q(e_{n+1})$ & $\SO(n)$ & $\{pt\}$ \\
 $q(e_1)$ & $\mathrm{O}(n-1)$ & $\mathbb{RP}^{n-1}$\\
 \hline 
\end{tabular}
\end{center}
Note that this is an example of where the stabiliser of a point may be disconnected, as mentioned in Remark \ref{rem-disconnectedstab}.

Now if $F:L \to \overline M$ is a $G$-invariant Lagrangian embedding, we must have $F(L) \subset \overline Z$. Main Theorem \ref{thm-main} states that the singularity must occur at $\mathcal{O}_{q(0, \ldots, 0;1)}$, and that no point in the principal part of $L$ can reach the exceptional orbit $\mathcal{O}_{q(1, 0, \ldots, 0; 0)}$. Note that it could be the case that $F_t(L)$ includes the exceptional orbit, in which case it must do so for all $t \in [0,T)$, as in the case of the special Lagrangian zero section $\mathbb{RP}^n$. The blowup analysis is exactly as for the $T^*S^n$ case.

\begin{appendices}

\section{Affine-Invariant Lagrangian Submanifolds in $\mathbb{C}^n$} \label{app-affine}

In this work we study Lagrangians in a Calabi--Yau manifold which are cohomogeneity-one with respect to a Hamiltonian group action. By the symplectic slice theorem (Theorem \ref{thm-symplecticslice}) the `local picture' of such a Lagrangian is an affine invariant Lagrangian in $\mathbb{C}^n$, contained in the zero level set of a canonical moment map. In this appendix, we study such Lagrangians.

\subsection*{Liouville Forms on $\mathbb{C}^n$}

We recall that a one-form $\lambda \in \Omega^1(\mathbb{C}^n)$ is a \textit{Liouville form} if $d\lambda = \omega_0$, where $\omega_0$ is the standard symplectic form on $\mathbb{C}^n$. Two common choices are given by

\begin{equation}\label{eq-liouvilleform}
\lambda_0 \, :=\, \frac{1}{2} \sum_{j=1}^n (x^j dy^j - y^j dx^j), \quad \lambda_n \,:=\, -\sum_{j=1}^n y^j dx^j.
\end{equation}

The forms $\lambda_0, \lambda_n$ satisfy different group invariance properties; $\lambda_0$ is invariant under $\U(n)$-rotations, and $\lambda_n$ is invariant under real translations. Note also the identity
\begin{equation}\label{eq-standardliouvilleidentity}
    (\lambda_0)_z(\mathbf{X}) \, = \, \langle \tfrac{1}{2} iz,\,\mathbf{X}\rangle_{g_0},
\end{equation}
equivalently $(\lambda_0)^\sharp \, = \, \frac{1}{2}Jz$. We wish to consider affine actions $A \leq \text{U}(n) \ltimes \mathbb{C}^n$ given by a semidirect product of an isotropic translational subgroup $\mathcal{T} \leq \mathbb{C}^n$ and a linear subgroup $G \leq \text{U}(n)$ preserving $\mathcal{T}$. For this purpose, we define an `interpolating' form for $0 \leq m \leq n$:
\begin{equation}\label{eq-liouvillem}
    \lambda_m := -\sum_{i=1}^m y^i dx^i \, + \, \frac{1}{2}\sum_{i=m+1}^n (x^idy^i - y^idx^i).
\end{equation}
This Liouville form satisfies a hybrid invariance. Explicitly, writing $e_i=\frac{\partial}{\partial x^i}$ and denoting the span of $\{e_1,\ldots,e_m\}$ by $T_m$, for $x \in G$ satisfying $x \cdot T_m = T_m$ and $t \in T_m$, we have:
\begin{equation}\label{eq-liouvilleminvariance} (L_x)^*\lambda_m = \lambda_m, \quad (L_t)^*\lambda_m = \lambda_m.
\end{equation}
Using a $\U(n)$-rotation, we may produce a Liouville form which is invariant under more general affine groups:
\begin{proposition}\label{prop-lambdatliouville}
Consider a subgroup $G \leq \U(n)$ and an $m$-dimensional isotropic subspace $\mathcal{T} \leq \mathbb{C}^n$ satisfying $G \cdot \mathcal{T} = \mathcal{T}$. Let $\lambda_m$ be the Liouville form defined in (\ref{eq-liouvillem}). Finally, choose $B \in \U(n)$ mapping $\mathcal{T}$ to $T_m := \emph{span}(e_1,\ldots,e_m)$, and define $\lambda_\mathcal{T} := B^*\lambda_m$. Then:\\
(a) $\lambda_\mathcal{T}$ depends only on $\mathcal{T}$ and is independent of the choice of transformation $B$.\\
(b) $\lambda_\mathcal{T}$ is a Liouville form, i.e. $d\lambda_\mathcal{T} = \omega_0$.\\
(c) For $x \in G$ and $t \in \mathcal{T}$,  $(L_x)^*\lambda_\mathcal{T} = (L_t)^*\lambda_\mathcal{T} = \lambda_\mathcal{T}$.
\end{proposition}

\subsection*{Affine Actions on $\mathbb{C}^n$}

Let $G\leq \text{U}(n)$ be a compact Lie group, and $\mathcal{T} \leq \mathbb{C}^n$ an isotropic subspace, satisfying $G \cdot \mathcal{T} = \mathcal{T}$. We define the semidirect product $A := G \ltimes \mathcal{T} := (\{(x,t)\,:\,x\in G,\,t \in \mathcal{T}\}, \cdot)$, where
\[ (x_1,t_1)\cdot(x_2,t_2) = (x_1x_2, x_1t_2 + t_1).\]
We denote the Lie algebra of $A$ by $\mathfrak{a} = \mathfrak{g}\oplus \mathcal{T}$. 
% The Lie bracket of the algebra is given by
% \begin{equation}
%     [(X_1,Y_1),(X_2,Y_2)] = (X_1X_2 - X_2X_1,\, X_1Y_2 - X_2 Y_1),
% \end{equation}
% and the adjoint action of the group $A$ on the Lie algebra $\mathfrak{a}$ is given by 
% \begin{equation}
%      \text{Ad}_{(x,t)}(X,Y) = (xXx^{-1}, xY - xXx^{-1}t). \label{eq-affineadjointaction}
% \end{equation}
% The Lie algebra $\mathfrak{a}$ has a natural inner product built from the inner products of $G$ and $\mathbb{C}^n$:
% \[\langle(X_1,Y_1),(X_2,Y_2)\rangle_\mathfrak{a} := -\text{tr}(X_1X_2) + \langle Y_1,Y_2 \rangle_{\mathbb{C}^n}. \]
The action and infinitesimal action of $G \ltimes \mathcal{T}$ on $\mathbb{C}^n$ are given by
\begin{equation}
    (x,t)\cdot_A z := xz + t, \quad (\rho_\mathfrak{a})_z(X,Y) = -Xz - Y.
\end{equation}
The orthogonal splitting $\mathbb{C}^n = \mathcal{T} \oplus W \oplus V$, where $W := J\mathcal{T}$, $V = (\mathcal{T} \oplus J\mathcal{T})^\perp$, is preserved by the linear $G$-action. Using the Liouville forms of the previous section, we can show that the action of $A$ on $\mathbb{C}^n$ is a Hamiltonian K\"ahler action:

\begin{proposition}\label{prop-affinemomentmap}
Let $G\leq \U(n)$ be a compact Lie subgroup, and let $\mathcal{T} \leq \mathbb{C}^n$ be an isotropic subspace such that $G$ preserves $\mathcal{T}$. Then the natural action of $A := G \ltimes \mathcal{T}$ on $\mathbb{C}^n$ is a Hamiltonian K\"ahler action, with moment map
\[ \mu_A^{(X,Y)}(z)\, = \, (\lambda_\mathcal{T})_z \circ (\rho_\mathfrak{a})_z\,(X,Y) \,  = \,\langle -iz, Y\rangle + \frac{i}{2}\overline z^T X z.\]
Furthermore, splitting $z \in \mathbb{C}^n$ as $z = (t,w,v)$ with respect to the orthogonal $G$-invariant splitting $\mathbb{C}^n = \mathcal{T} \oplus W \oplus V$, the moment map may be expressed as
\begin{equation}
    \mu_A^{(X,Y)}(t, w, v) :=  \langle -iw, Y\rangle + \frac{i}{2}\left(\overline v^T X v + \overline w^T X t + \overline t^T X w\right). \label{eq-affinemomentmap}
\end{equation}
\end{proposition}
\begin{proof}
Let $B \in \U(n)$ satisfy $B_*\mathcal{T} = \mathbb{R}^m \subset\mathbb{C}^n$ (this is possible since $\mathcal{T}$ is isotropic). Then by Proposition \ref{prop-lambdatliouville}, $\lambda_\mathcal{T}:= B^* \lambda_m$ is a Liouville form invariant under the action of $G\ltimes \mathcal{T}$, and so by Lemma \ref{lem-momentliouville}, a moment map for the action is given by
\[ \mu_A := \lambda_\mathcal{T} \circ \rho_\mathfrak{a} : \mathbb{C}^n \rightarrow (\mathfrak{g} \oplus \mathcal{T})^*.\] 
The explicit form of $\mu_A$ then follows by a calculation. \end{proof}

Since $G$ preserves the subspace $V$, we may consider the standard moment map $\mu_V:V \to \mathfrak{g}^*$ as in \eqref{eq-standardmomentmap}. Given $v \in V$, we denote the $G$-orbit of $v$ by $\mathcal{O}_v^G$. The moment maps level sets and orbits of the actions $G \circlearrowright V$ and $A \circlearrowright \mathbb{C}^n$ are related as follows:

\begin{lemma}\label{lem-affinezerolevelset}
    The zero level sets of $\mu_A$ and $\mu_V$ are related by
    \[ \mu_A^{-1}(0) = \{(t,0,v) \,:\, t \in \mathcal{T},\,v \in \mu_V^{-1}(0)\}. \]
    Moreover, if $z = (t,0,v) \in \mu^{-1}_A(0)$, then the $A$-orbit of $z$ and $G$-orbit of $v$ are related by
    \[ \mathcal{O}^A_z = \{(t,0,v) \, : \, t \in \mathcal{T},\,v \in \mathcal{O}^G_v \}. \]
\end{lemma}
\begin{proof}
    Using the explicit formula for the moment map $\mu_A$ in Proposition \ref{prop-affinemomentmap}, 
    \begin{align*}
        (t, w, v) \in \mu^{-1}_A(0) &\iff w=0, \quad \mu_V^X(v) = \frac{i}{2}\overline v^T X v = 0 \text{ for all }X \in \mathfrak{g}.
    \end{align*}
    For the second claim, $(0,0,v) = (\text{Id}, -t)\cdot z \in \mathcal{O}_z^A$. We then have
    \[ \mathcal{O}_z^A \, = \, \{ (x, s)\cdot (0,0,v) \,:\, x \in G, \, s \in \mathcal{T} \} \, = \, \{ (s, 0, xv) \,:\, x \in G,\, s \in \mathcal{T} \}.\]
\end{proof} 

We note that the Liouville forms $\lambda_0$ and $\lambda_\mathcal{T}$ are equal on this zero level set:

\begin{proposition}\label{prop-equivalentliouvilles}
    When restricted to the subspace $S := \mathcal{T} \times \{0\} \times V$, we have $\lambda_\mathcal{T}|_S = \lambda_0|_S$. In particular, if $L$ is a smooth Lagrangian in $\mu^{-1}_A(0)$, then $\lambda_0|_L = \lambda_\mathcal{T}|_L$.
\end{proposition}
\begin{proof}
    Choose $z = (t,0,v) \in S$, and consider a vector $(Y,0,X) \in T_{(t,0,v)}S$. Recall that $T_m := \text{span}\big\{\frac{\partial}{\partial x^1} ,\ldots,\frac{\partial}{\partial x^m}\big\}$ and $B \in U(n)$ maps $\mathcal{T}$ to $T_m$, so that 
    \[B(V) = (T_m \oplus JT_m)^\perp = \text{span}\Big\{\frac{\partial}{\partial x^{m+1}},\frac{\partial}{\partial y^{m+1}},\ldots,\frac{\partial}{\partial x^{n}},\frac{\partial}{\partial y^{n}}\Big\}.\]
    Defining $Y' := B(Y) \in T_m$, $X' := B(X) \in B(V)$, $(t',0,v') := B(t,0,v) \in T_m \oplus JT_m \oplus B(V)$,
    \begin{align*}
        (\lambda_0)_z(Y) \, = \, (\lambda_0)_z(B^{-1}(Y')) \, = \, ((B^{-1})^*\lambda_0)_{(t',0,v')}(Y') \, = \, (\lambda_0)_{(t',0,v')}(Y') \, = \, 0,
    \end{align*}
    where the final equality follows from $y^i(t,0,v)$ = 0 for $i \in \{1,\ldots,m\}$ and $dy^i(Y') = 0$. Similarly, $\lambda_\mathcal{T}(Y) = 0$, so $\lambda_\mathcal{T}(Y) = \lambda_0(Y)$. Finally, since $\lambda_m = \lambda_0$ on vectors in $B(V)$:
    \[ (\lambda_\mathcal{T})_z(X) = (\lambda_\mathcal{T})_z((B^{-1})X') = (\lambda_m)_{B(z)}(X')=(\lambda_0)_{B(z)}(X') \, = \, (\lambda_0)_z(X).\]
    By linearity, we may conclude that $\lambda_0(Y,0,X) \, = \, \lambda_\mathcal{T}(Y,0,X)$ as required.
\end{proof}

\subsection*{Affine-Invariant Lagrangians and Special Lagrangians}

We now consider embedded Lagrangians invariant under the action of $A := G \ltimes \mathcal{T}$ on $\mathbb{C}^n$. We know from Proposition \ref{prop-levelsetcontainment} that such Lagrangians must lie in a level set of the moment map - as in \cite{Wood2022} we restrict to the case $L \subset \mu^{-1}(0)$ as it is most relevant for our work. Using Lemma \ref{lem-affinezerolevelset}, we obtain a correspondence between invariant Lagrangians in $\mu^{-1}_A(0)$ and $\mu^{-1}_V(0)$:

\begin{corollary}\label{cor-affinelinearcorrespondence}
    There is a one-to-one correspondence:
    \begin{align*}
    \{A\text{-invariant Lagrangians in }\mu_A^{-1}(0) \subset \mathbb{C}^n\} & \longleftrightarrow \{G\text{-invariant Lagrangians in }\mu^{-1}_V(0) \subset V\}\\
    L &\longmapsto L \cap V\\
    \mathcal{T} \times\{0\} \times  \check L &\longmapsfrom \check L
\end{align*}
\end{corollary}

\noindent We also have an analogue of Proposition \ref{prop-lagissymmetric}. Note that since $A$ isn't assumed to be connected, we are required to consider the connected component $A^\circ$ of the identity.

\begin{corollary}\label{cor-affineinvariancecondition}
    Let $L \subset \mu_A^{-1}(0)$ be a complete, embedded Lagrangian submanifold. Then $L$ is $A^\circ$-invariant.
\end{corollary}
\begin{proof}
    By the definition of the moment map, $\ker(d\mu_z) = (J(T
_z\mathcal{O}_z^A))^\perp$, which implies that for $z \in L$, $T_z L \subseteq (J(T
_z\mathcal{O}_z^A))^\perp \, \implies \, T_z \mathcal{O}^A_z \subseteq T_z L$. It now follows by completeness that for any $(X,Y) \in \mathfrak{a}$, the flow of $-\rho_\mathfrak{a}(X,Y)$ preserves $L$, and the results follows.
\end{proof}

Note that for open Lagrangians without the completeness assumption, we still have invariance of $L$ under the action of some neighbourhood of the identity in $A$.

We will require \textit{exactness} of the affine invariant Lagrangians $L \subset \mu^{-1}_A(0)$. If $\lambda$ is a Liouville form for $\omega_0$, then we say a Lagrangian $L \subset \mathbb{C}^n$ is \textit{exact with respect to $\lambda$} if there exists a function $\beta:L \to \mathbb{R}$ such that $d\beta = \lambda|_L$. We have the following exactness result:

\begin{proposition}\label{prop-betaexistence}
    Let $L  = \mathcal{T} \times \{0\} \times \check L\subset \mu_A^{-1}(0)$, where $\check L$ is a connected, almost-calibrated, $G^\circ$-invariant cohomogeneity-one Lagrangian submanifold of fixed orbit type. 
    
    Then $L$ is exact with respect to the Liouville form $\lambda_\mathcal{T}$ of Proposition \ref{prop-lambdatliouville}, and any primitive $\beta$ satisfying $d\beta = \lambda_\mathcal{T}|_L$ is $A^\circ$-invariant. Furthermore, if $L$ is $A$-invariant, then $\beta$ can be chosen to be $A$-invariant.
\end{proposition}

\begin{proof}
    Note that $G^\circ$ is a compact, connected Lie group. 
    We may therefore apply \cite[Prop. 4.10]{Wood2022} to conclude that $\check L$ is exact, i.e. for any loop $\check \gamma\subset \check L$, we have $[\lambda_\mathcal{T}][\check \gamma] = 0$. The exactness of $L$ follows by noting that, since $\mathcal{T}$ is contractible, any loop in $L$ is homotopic to a loop in $\check L$, and so $[\lambda_\mathcal{T}][\gamma] = 0$.

    We now prove $A^\circ$-invariance. Choose a primitive $\beta$ satisfying $d\beta = \lambda_\mathcal{T}|_L$. Since by Proposition \ref{prop-lambdatliouville} $\lambda_\mathcal{T}$ is $A$-invariant, we have that
    \begin{align*}
        0 \, = \, \mu_A^{(X,Y)} \, = \, \lambda_\mathcal{T} ( \rho_\mathfrak{a}\,(X,Y)),
    \end{align*}
    i.e. $\lambda_\mathcal{T} = d\beta$ vanishes on the orbit directions. This implies that $\beta$ is constant on the $A^\circ$ orbit. Furthermore, in the case that $L$ is $A$-invariant, we may take an average to produce an $A$-invariant primitive $\widetilde \beta$:
    \[ \widetilde \beta(z) := \frac{1}{|G / G^\circ|}\sum_{[g]\in G/G^\circ} \beta(g\cdot z). \]
\end{proof}

The quantity $\beta$ satisfies a useful elliptic equation:

\begin{proposition}\label{prop-betaequation}
    If $L \subset \mu^{-1}_A(0)$ is a Lagrangian submanifold, and $\beta:L \to \mathbb{R}$ satisfies $d\beta = \lambda_\mathcal{T}|_L$, then $\Delta \beta = \lambda_\mathcal{T}(H)$, where $H$ is the mean curvature of $L$ with respect to the flat metric $g_0$.
\end{proposition}
\begin{proof}
    By Proposition \ref{prop-equivalentliouvilles} and \eqref{eq-standardliouvilleidentity}, we have $d\beta \, = \, \lambda_0|_L \implies \nabla\beta \, = \, \tfrac{1}{2}(iz)^\top$. The result is now given by \cite[Lemma 6.2]{Neves2007}.
\end{proof}

Finally, we classify $A$-invariant special Lagrangians. The product structure reduces this classification to that of $G$-invariant special Lagrangians. In the cohomogeneity-one case, this was carried out in \cite{Wood2022}, with the extra assumptions that the group $G$ was assumed to be connected and in $\text{SU}(n)$; for this reason we work with $G^\circ$ and $A^\circ$ and assume $G^\circ \leq \text{SU(n)}$.

\begin{proposition} Assume that $G^\circ \leq \SU(n)$.

There is a one-to-one correspondence between $A^\circ$-invariant special Lagrangians in $\mu^{-1}(0) \subset \mathbb{C}^n$ and $G^\circ$-invariant special Lagrangians in $\mu^{-1}_V(0) \subset V$.

Therefore, the classifications of $A^\circ$-invariant cohomogeneity-one special Lagrangians in $\mu^{-1}(0)$ are given by \cite[Thm. 1.1]{Wood2022}, namely the products of those submanifolds in $V$ with the flat isotropic factor $\mathcal{T}$.
\end{proposition}

We remark that a similar statement also holds for Lagrangian mean curvature flow solitons. The special Lagrangian cones and smooth special Lagrangians play an important role in this work, so we make explicit the geometry of these objects. For further details, see \cite{Wood2022}.

\begin{proposition}\label{prop-AinvariantSL}
    Assume that $\mu_A^{-1}(0) = \mathcal{T} \times \mu_V^{-1}(0)$ admits cohomogeneity-one $A$-invariant Lagrangian submanifolds, and choose $v \in \mu^{-1}_V(0) \setminus \{0\}$. Denote by $P_v$ the complex line through $v$, and define $k \in \mathbb{N}$ so that $\text{dim}(V) = 2k$.
    
    Then there exists a complex linear isomorphism $\Psi_v : P_v \to \mathbb{C}$ such that:

    \begin{itemize}
        \item $L \subset \mu_A^{-1}(0)$ is a complete $A$-invariant connected special Lagrangian cone with angle $\overline\theta$ if and only if for some $l \in  \{1, \ldots, k\}$, $L = \Sigma_{l,\overline\theta} := A \cdot \Psi_v^{-1}(\widetilde c_{l, \overline\theta})$, where $\widetilde c_{l,\overline\theta}$ is defined in \eqref{eq-rayprofile}.
        \item $L \subset \mu_A^{-1}(0)$ is a complete $A$-invariant connected smooth special Lagrangian with angle $\overline\theta$ and distance 1 from the origin if and only if for some $l \in \{1, \ldots, k\}$, $L = \Lambda_{l,\overline\theta} := A \cdot \Psi^{-1}_v(\widetilde l_{l,\overline\theta})$, where $\widetilde l_{l,\overline\theta}$ is defined in \eqref{eq-lawlorprofile}.
    \end{itemize}

\end{proposition}

\section{Comparison Results in Riemannian Geometry}\label{app-comparison}

First, we list some results regarding comparisons of tensors in Riemannian geometry with respect to two different Riemannian metrics. 

\begin{proposition}[Tensor Comparison]\label{prop-tensorcomparison}
Let $N$ be a smooth manifold, and $g_0, \, g_1$ two Riemannian metrics on $N$ such that $|g_0 - g_1|_{g_0} < \frac{1}{2}$. Let $T$ be an $(r,s)$-tensor on $N$. Then
\begin{align*}
    |T|_{g_1}^2 \, &\leq \, (1 + C(n,r,s)|g_1 - g_0|_{g_0}) |T|_{g_0}^2,\\
    |T|_{g_1}^2 \, &\leq \, (1 + C(n,r,s)|g_1 - g_0|_{g_1}) |T|^2_{g_0}.
\end{align*}
\end{proposition}
\begin{proof}
    Pick orthonormal coordinates with respect to $g_0$ diagonalising $g_1$. Defining $\varepsilon := |g_1 - g_0|_{g_0}$, we note that the diagonal elements of $g_1$ in this basis satisfy $\frac{1}{2} \leq 1-\varepsilon \leq g_{ii} \leq 1 + \varepsilon \leq \frac{3}{2}$.
    It then follows that:
    \begin{align*}
        |T|_{g_1}^2 \, &\leq \, (1-\varepsilon)^{-s}(1+\varepsilon)^r|T|_{g_0}^2 \leq (1 + C(r,s)\varepsilon)|T|_{g_0}^2,\quad   |g_1 - g_0|_{g_0} \leq \tfrac{3}{2}|g_1 - g_0|_{g_1},
    \end{align*}
    which imply the inequalities.
\end{proof}

\begin{proposition}[Curvature Comparison]\label{prop-sffcomparison}
    Let $F:N^n \to M^m$ be an immersion, and $g_0, g_1$ be Riemannian metrics on $M$. Let $A_0, A_1$ be the second fundamental forms and $H_0, H_1$ be the mean curvature vectors with of $F$ with respect to $g_0, g_1$ respectively.

    Then if $|g_1 - g_0|_{g_0} < \frac{1}{2}$, then there exists $C(m)$ such that:

    \begin{itemize}
    \item[a)] $|A_1 - A_0|_{g_0} \, \leq \, 
    C(m,n) \left(|g_1 - g_0|_{g_0}|A_0|_{g_0} \, + \, |\nabla^{g_0} g_1 |_{g_0}\right)$
    \item[b)] $|H_1 - H_0|_{g_0} \, \leq \, C(m,n)\left( |g_1 - g_0|_{g_0} |A_0|_{g_0} \, + \, |\nabla^{g_0} g_1 |_{g_0} \right)$
    \end{itemize}
\end{proposition}

\begin{proof}
    For simplicity of notation we will write $g_0=\ov{g}$ and $g_1=\tilde{g}$. A standard computation implies that
    \[\tilde{\Gamma}_{ij}^k-\ov{\Gamma}_{ij}^k = \frac{1}{2}\tilde{g}^{kl}(\ov{\n}_j \tilde{g}_{il}+\ov{\n}_i \tilde{g}_{jl}-\ov{\n}_l \tilde{g}_{ij}), \qquad |\tilde{g}^{ij}-g^{ij}|_{\ov{g}}\leq C |\tilde{g}-\ov{g}|_{\ov{g}}\]
    so for any vector fields $W,V$ on $N$
    \[|\tilde{\n}_W V-\ov{\n}_W V|_{\ov{g}}\leq |V^iW^j(\tilde{\Gamma}_{ij}^k-\ov{\Gamma}_{ij}^k)\pard{}{x^k}|_{\ov{g}}\leq C|V|_{\ov{g}}|W|_{\ov{g}}|\ov\n \tilde{g}|_{\ov{g}}\]
    Note that for the induced metrics on the submanifold, $\tilde{g}^\on{ind}$, $\ov{g}^\on{ind}$, we have that $|\tilde{g}^\on{ind}-\ov{g}^\on{ind}|_{g_0}\leq |\tilde{g}-\ov{g}|_{\ov{g}}$ and 
    \[{}^\on{ind}\tilde{\Gamma}_{ij}^k-{}^\on{ind}\ov{\Gamma}_{ij}^k \leq C|\ov\n^\on{ind} \tilde{g}^{\on{ind}}|_{\ov{g}^{\on{ind}}}\]
    Suppose that at a point, the parametrisation is in geodesic coordinates with respect to $\ov{g}$. Then at this point,
    \begin{flalign*}\tilde{A}_{ij}-\ov{A}_{ij}&=\tilde{\n}_{X_i}X_j-\ov{\n}_{X_i}X_j-[\ip{\tilde{\n}_{X_i}X_j}{X_l}_{\tilde{g}}\tilde{g}^{lm}-\ip{\ov{\n}_{X_i}X_j}{X_l}_{\ov{g}}\ov{g}^{lm}]X_m\\
    &=\tilde{\n}_{X_i}X_j-\ov{\n}_{X_i}X_j-[\ip{\tilde{\n}_{X_i}X_j-\ov{\n}_{X_i}X_j}{X_l}_{\tilde{g}}\tilde{g}^{lm}+\ip{\ov{\n}_{X_i}X_j}{X_l}_{\tilde{g}}\tilde{g}^{lm}]X_m\\
    &=\tilde{\n}_{X_i}X_j-\ov{\n}_{X_i}X_j-[\ip{\tilde{\n}_{X_i}X_j-\ov{\n}_{X_i}X_j}{X_l}_{\tilde{g}}\tilde{g}^{lm}+\ip{\ov{A}_{ij}}{X_l}_{\tilde{g}}\tilde{g}^{lm}]X_m
    \end{flalign*}
    where we note that due to orthogonality in the $\ov{g}$ metric,
    \[\ip{\ov{A}_{ij}}{X_l}_{\tilde{g}}=A^\alpha_{ij} \tilde{g}_{\alpha\beta}X^\beta_l=A^\alpha_{ij} (\tilde{g}_{\alpha\beta}-\ov{g}_{\alpha\beta})X^\beta_l\ .\]
    Hence
    \[|\tilde{A}-\ov{A}|_{\ov{g}}\leq C|\ov\n \tilde{g}|_{\ov{g}}+C|\tilde{g}-\ov{g}||\ov{A}|\ .\]
    The second identity follows from the first.
\end{proof}

\begin{proposition}[Distance and Volume Comparison]\label{prop-distancevolumecomparison}
    If $N$ is a manifold, and $g_0, g_1$ are Riemannian metrics on $N$ satisfying  $|g_1 - g_0|_{g_0} < \frac{1}{2}$, then there exists $C(n)$ such that:
    \begin{itemize}
        \item $d_0(x,y) \, \leq \, (1 + C(n)|g_1 -g_0|_{C^0(g_0)})\,d_1(x,y)$
        \item $d_0(x,y) \, \leq \, (1 + C(n)|g_1 -g_0|_{C^0(g_1)})\,d_1(x,y)$
        \item $| \vol_{g_0} - \vol_{g_1}|_{g_0} \, \leq \, C(n) |g_1 - g_0|_{g_0}$
    \end{itemize}
\end{proposition}
\begin{proof}
    This follows by similar estimates to the proof of Proposition \ref{prop-tensorcomparison}.
\end{proof}

Next, we include some results regarding the Riemannian geometry of cones. For a submanifold $M \subset (N,g)$, we denote by $A^{L, M}$ the second fundamental form of $L$ in $M$.

\begin{proposition}[Second Fundamental Form of Cones] \label{prop-conesffestimate}
    Let $\Sigma \subset S^{n-1} \subset \mathbb{R}^n$ be a smooth closed submanifold of the unit sphere in $\mathbb{R}^{n}$, and let $C(\Sigma) \subset \mathbb{R}^n$ be the corresponding cone. 
    
    Then $|A^{C(\Sigma) ,\, \mathbb{R}^n}|_{g_{C(\Sigma)}}(x) \, = \, \frac{1}{r} \, | A^{\Sigma ,\, S^{n-1}}|_{g_{\Sigma}}\big(\frac{x}{|x|}\big)$. In particular:
    \begin{itemize}
        \item $\Sigma = S^m_{\text{equator}} \, \implies \, |A^{C(\Sigma)}| \, = \,0,$
        \item $\exists \,c_0 > 0$ \emph{such that} $|A^{\Sigma, S^{n-1}}| \geq c_0 \, \implies \, \exists c_1 = c_1(\Sigma) > 0, \quad c_0\,r^{-1} \leq |A^{C(\Sigma)}| \, \leq \, c_1\,r^{-1}. $
    \end{itemize}
\end{proposition}

Combining this with the above comparison estimate, we obtain the following estimate on the second fundamental form of cones:

\begin{proposition}\label{prop-conesff}
Let $C \subset \mathbb{R}^n$ be a cone with smooth closed link $\Sigma \subset S^{n-1} \subset \mathbb{R}^n$. Let $R > 0$, $g_0$ be the standard Euclidean metric on $\mathbb{R}^n$, and let $g_1$ be a metric on $B_R(0) \subset \mathbb{R}^n$ which is smooth and satisfies $|g_1 - g_0|_{g_0} < \frac{1}{2}$. Let $r_1(x) := d_1(0, x)$, and $A_1$ be the second fundamental form of $C$ with respect to $g_1$. Then for $R$ sufficiently small, there exists $c_1 = c_1(n,g_1,R,\Sigma) > 0$ such that on $B_R(0)$, 
\[|A_1|_{g_1} \, \leq \, c_1r_1^{-1}.\] 

Moreover, if there exists a constant $c_0 > 0 $ such that $|A^{\Sigma, S^{n-1}}| \geq c_0$, then there exists $c_2 = c_2(n,g_1,R,\Sigma) > 0$ such that 
\[ c_2 \, r_1^{-1} \, \leq \, |A_1|_{g_1} \, \leq \, c_1\,r_1^{-1}.\]
\end{proposition}

\section{Estimates for MCF on Non-Compact Manifolds}\label{app-monotonicity}

In this section, we provide a generalisation of Huisken's monotonicity formula valid for mean curvature flows in a non-compact Riemannian manifold $(M,g)$, and give some consequences.

\subsection*{The Nash Embedding}

We will require an embedding of $(M, g)$ into $\bb{R}^N$. For this we will assume that $(M, g)$ has bounded geometry and uniformly polynomial volume growth, as follows.
\begin{definition}\label{def-boundedgeometry}
A non-compact Riemannian manifold $(M, g)$ has \emph{bounded geometry} if:
\begin{enumerate}
    \item $(M, g)$ is connected and complete,
    \item $0<\inf_{p\in M} \on{inj}_p M$, where $\on{inj}_p M$ is the injectivity radius of the exponential map of $M$ at $p$,
    \item for all integers $k\geq 0$ there exists a $C_k>0$ such that $|\n^k \on{Rm}|<C_k$.
\end{enumerate}    
\end{definition}
\begin{definition}\label{def-polyvolgrowth}
    A Riemannian manifold $(M, g)$ has \textit{uniformly polynomial volume growth} if there is a $p\in \bb{N}$, $C>0$ such that for any $x\in B_R$, 
    \[\on{Vol}_g(B_R(x))<C(1+R)^p\ .\]
\end{definition}
Note that in particular, a Calabi--Yau manifold has uniformly polynomial volume growth since it is Ricci flat, by the Bishop--Gromov comparison theorem.

We use a version of Nash's embedding theorem due to Petrunin \cite{Petrunin2024} and M\"uller \cite{OlafMueller2009}.

\begin{proposition}\label{prop:embeddingexists}
    Suppose that $(M, g)$ has bounded geometry and uniformly polynomial volume growth and let $x_0\in M$ be any chosen point. Then there exists an integer $N>0$, constants $C_A, C_d>0$ and an isometric embedding $E:M\ra \bb{R}^N$ such that: 
    \begin{enumerate}
        \item The second fundamental form of $E$, $A^{\bb{R}^N}_M$, satisfies $|A^{\bb{R}^N}_M|<C_A$,
        \item For $x\in M\setminus B_{1}(x_0)$, it holds that
     \[|x-x_0|_{\bb{R}^N}\leq d^g(x_0,x)<C_d|x-x_0|_{\bb{R}^N}\ .\]
    \end{enumerate}
\end{proposition}
\begin{proof}

The bounded geometry allows us to find a uniformly smooth function $f:M\ra \bb{R}$ which is a mollification of $d^{g}(x, x_0)$. To do this, we use a standard smoothing via compact mollifiers which is possible due to the bound on the injectivity radius.  We follow the elegant proof in \cite[Theorem 2]{OlafMueller2009}: For $\phi$ a sufficiently small multiple of $f$, $\tilde{g}=g-d\phi\otimes d\phi$ is a metric of bounded geometry. Given such a metric, \cite[Main theorem and Sections 4, 10, 11]{Petrunin2024} ensures that there exists an isometric embedding $E_1:M\ra \bb{R}^{N_1}$ with bounded second fundamental form for some integer $N_1$.
Hence $E_2:M\ra \bb{R}^{N_1}\times \bb{R}$ given by $x\mapsto (E_1(x), \phi(x))$ is an isometric embedding of $g$ with the claimed properties.
\end{proof}

\subsection*{Huisken's Monotonicity Formula}

We now use the above Nash embedding to state a general version of Huisken's monotonicity formula for flows in $(M,g) \subset \mathbb{R}^N$. In order that our integrals converge, we will require our mean curvature flows to have bounded area ratios, in the following sense.

\begin{definition}\label{def-boundedarearatios}
A submanifold $L^n\subset{M}$ is said to have \emph{bounded area ratios} if there exist $A_0$ and $R_0 > 1$ such that for all $r \geq R_0$,
\begin{equation}\label{eq-boundedarearatios}
    \mathcal{H}^n(L \cap B^M_r(0)) \leq A_0 r^n.
\end{equation}
\end{definition}
\begin{definition}\label{def-polynomialmcgrowth}
A submanifold $L^n\subset{M}$ is said to have \textit{polynomial mean curvature growth} if there exist constants $C>0$, $p \in \mathbb{Z}_{\geq 0}$ such that the mean curvature satisfies
\begin{equation}
    |H_{L}^M|<C(1+r)^p.
\end{equation}
\end{definition}

Now consider a Riemannian manifold $(M,g)$, and let $E:M \to \mathbb{R}^N$ be an isometric embedding as in Proposition \ref{prop:embeddingexists}. Let $L_0 \subset M$ be an immersed submanifold. Then the mean curvature flow starting at $L_0$ in ${M}$ becomes the following equation in $\mathbb{R}^N$:
\[\ddt{X} = H_{L_t}^{M} = H^{\bb{R}^N}_{L_t} - H_{{M}}^{\bb{R}^N}\ ,\]
where $H_{M_1}^{M_2}$ is the mean curvature of the immersed manifold $M_1$ in the manifold $M_2$. Let $\Phi_{(x_0,t_0)}$ be the standard Huisken heat kernel for a manifold of dimension $n$ on $\bb{R}^N$ centred at $(x_0,t_0)$, explicitly
 \begin{equation}\label{eq-monotonicitykernel}
     \Phi_{(x_0, t_0)}(x,t) := \frac{1}{(4\pi(t_0 - t))^{\frac{n}{2}}}\exp\left( -\frac{|x_0 - x|^2}{4(t_0 - t)}\right).
 \end{equation}
The integrated kernel satisfies a scaling identity. Defining for $\lambda > 0$, $x_1 \in \mathbb{R}^N$, $t_1 \in \mathbb{R}$ the rescaled flow $\tilde L_t := \lambda(L_{\lambda^{-2}t - t_1} - x_1)\subset \lambda (M-x_1)$, we have:

\begin{equation}\label{eq-huiskenrescaling}
    \int_{L_t} f(x) \cdot \Phi_{(x_0, t_0)}\, d\mathcal{H}^n \, = \, \int_{\tilde L_{\lambda^2(t - t_1)}}f(\lambda^{-1}x + x_1) \cdot \Phi_{(\lambda(x_0 - x_1), \lambda^2(t_0 - t_1))} \, d\mathcal{H}^n
\end{equation}
 
We then have the following version of Huisken's monotonicity formula. 
\begin{proposition}\label{prop-monotonicity}
Suppose that $(M, g)$ has bounded geometry and polynomial volume growth and is embedded in $\bb{R}^N$ as in Proposition \ref{prop:embeddingexists} with $r=|x-x_0|$. Suppose that for each time $t\in [0,T]$, $L_t$ has bounded area ratios, and that there exist constants $C, p>0$ such that $f\in C^{2;1}_{loc}(L^n\times[0,T)])$ with $|f|+|\n f|+|\pard{f}{t}|+|\n^2 f|\leq C(1+r)^p$. 

Finally, suppose that the flow $L_t$ has polynomial mean curvature growth. Then
\begin{flalign*}
\ddt{}\int_{L_t} \Phi f dV 
&=\int_{L_t} -\frac 1 2 \left|H_{L_t}^{M}+\frac{(x-x_0)^\perp}{t_0-t}\right|^2 f\Phi-\frac 1 2 \left|H_{L_t}^{\bb{R}^N}+\frac{(x-x_0)^\perp}{t_0-t}\right|^2 f\Phi\\
&\qquad + \Phi\ho f  dV +\frac 1 2 \int_M |H_{M}^{\bb{R}^N}|^2f\Phi  dV,
\end{flalign*}
where $H_M^{\bb{R}^N}, H_{L_t}^{\bb{R}^N}$ are the mean curvatures of $M$ and $L_t$  in $\bb{R}^N$ respectively and $H_{L_t}^{M}$ is the mean curvature of $L_t$ in $M$. In particular, for $\Lambda =  \frac 1 2\sup_{M}|H_{M}^{\bb{R}^N}|$,
\[\ddt{}e^{-\Lambda t}\int_{L_t} \Phi f dV \leq -\frac{e^{-\Lambda t}}{2}\int_{L_t}  \left|H_{L_t}^M+\frac{(x-x_0)^\perp}{t_0-t}\right|^2 f\Phi dV+ e^{-\Lambda t}\int_{L_t} \Phi\ho f  dV \ .\]
\end{proposition}
\begin{proof} We compute that 
\[\ddt{}\Phi = \pard{\Phi}{t} + \ip{D \Phi}{H^M_{L_t}}, \qquad \Delta \Phi = g^{ij}D^2_{X_i X_j} \Phi +\ip{D\Phi}{H_{L_t}^{\bb{R}^N}}\]
\[\pard{\Phi}{t}+g^{ij}D^2_{X_i X_j} \Phi +\frac{|D^{\perp_{L_t}} \Phi|^2}{\Phi}=0\ .\]
Setting $r=|x-x_0|$ we note that 
\[\Phi_{(x_0, t_0)}(x, t)=\Phi_{(0, t_0)}(x, t)\exp\left( -\frac{|x_0|^2-2\ip{x}{x_0-x} }{4(t_0 - t)}\right)\leq \tau(t-t_0)\exp\left( -\frac{Cr^2 }{4(t_0 - t)}\right)\]
for some smooth function $\tau$, so we have that for any $a,b,c\geq 0$, $\Phi_{(x_0, t_0)}f^a|\n f|^b|\n^2f|^c$ is integrable while $t<t_0$. Using these estimates and the dominated convergence theorem we see that
\[\int_{L_t} f \Delta \Phi - \Phi \Delta f dV=0, \qquad \ddt{} \int f\Phi dV=\int \pard{}{t}(f\Phi) - f\Phi |H_{L_t}^M|^2dV\ .\]

Hence we may compute,

\begin{flalign*}
\ddt{}\int_{L_t} \Phi f dV &= \int f\left( \ddt{} + \Delta\right) \Phi + \Phi\ho f - |H_{L_t}^{M}|^2 f \Phi dV \\
&=\int_{L_t} f\left(-\frac{|D^{\perp_{L_t}} \Phi|^2}{\Phi}+ \ip{D \Phi}{H_{L_t}^M}+\ip{D\Phi}{H_{L_t}^{\bb{R}^N}}-|H_{L_t}^M|^2 \Phi\right)  + \Phi\ho f  dV \\
&=\int_{L_t} -\frac 1 2 \left|H_{L_t}^{M}+\frac{(x-x_0)^\perp}{t_0-t}\right|^2 f\Phi-\frac 1 2 \left|H_{L_t}^{\bb{R}^N}+\frac{(x-x_0)^\perp}{t_0-t}\right|^2 f\Phi+ \Phi\ho f  dV \\
&\qquad +\frac 1 2 \int_{L_t} |H_{M}^{\bb{R}^N}|^2f\Phi  dV\ .
\end{flalign*}
\end{proof}

If $(M,g)$ is Calabi--Yau and $L$ is Lagrangian, the following is a useful test function for the monotoniciy formula:
    \begin{equation}
        |\theta - \overline\theta|^2, \quad \left( \frac{\partial}{\partial t} - \Delta^{L_t}\right)|\theta - \overline\theta|^2 \, = \, -2|\nabla^{L_t}\theta|^2 = -2|\mb H_{L_t}|^2 \leq 0. \label{eq-lagangletestfn}
    \end{equation}
    Note that to apply this we need to assume that $L_t$ is uniformly smooth, which always happens up to the singular time by the curvature estimates in Proposition \ref{prop:CurvatureEstimate}.

Applying this monotonicity formula in place of the standard one in yields the following uniform monotonicity integral bounds and area ratios on $L_t$:

\begin{corollary}\label{cor-boundedmonotonicityintegral}
    Suppose that $L_0$ has bounded area ratios as in \eqref{eq-boundedarearatios}, and $(L_t)$ is the mean curvature flow starting at $L_0$ in $M \subset \mathbb{R}^N$.
Then for all $0 < \tau \leq t<t_0 \leq T$ and $x_0 \in \mathbb{R}^N$, there is a constant $C_1 = C_1(n,T,\iota,A_0,R_0,\tau,|x_0|)$ such that
\begin{equation}
    \int_{L_t} \Phi_{(x_0, t_0)}(x,t) \,d\mathcal{H}^n \, \leq C_1.
\end{equation}
\end{corollary}
\begin{proof}
    We estimate the monotonicity integral using Proposition \ref{prop-monotonicity} as follows, letting $C_d$ be as in Proposition \ref{prop:embeddingexists}:
    \begin{align*}
        e^{-\Lambda t}\int_{L_t} \Phi_{(x_0,t_0)}\,d\mathcal{H}^n \, &\leq \, \int_{L_0} \Phi_{(x_0,t_0)} \, d\mathcal{H}^n\\
        & \leq \sum_{k=0}^\infty \int_{L_0 \cap (B^M_{(k+1)R_0}(x_0) \setminus B^M_{kR_0}(x_0))} \Phi_{(x_0,t_0)} \, d\mathcal{H}^n\\
        &\leq \, \sum_{k=0}^\infty \mathcal{H}^n(L_0 \cap B^M_{(k+1)R_0}) \frac{1}{(4\pi t_0)^{\frac{n}{2}}}e^{-\frac{-k^2 C_d^{-2}R_0^2}{4t_0}} &&\text{ by Prop. \ref{prop:embeddingexists}}\\
        &\leq \frac{C(n) A_0R_0^n}{(t_0)^{\frac{n}{2}}} \sum_{k=0}^\infty (k+1)^n e^{-\frac{k^2C_d^{-2}R_0^2}{4T}} &&\text { by \eqref{eq-boundedarearatios}}\\
        &\leq C(n,T,C_d,A_0,R_0,\tau) &&\text{ by the Ratio test.}
    \end{align*}
        The result now follows, noting that $\Lambda, C_d$ are properties of the embedding $\iota$.
\end{proof}

\begin{corollary}\label{cor-boundedarearatios}
Suppose that $L_0$ has bounded area ratios as in \eqref{eq-boundedarearatios}, and $(L_t)$ is the mean curvature flow starting at $L_0$ in $M \subset \mathbb{R}^N$.
Then for all $0 < \tau \leq t < T$ and $x_0 \in \mathbb{R}^N$, there is a constant $C_1 = C_1(\iota,T, A_0, R_0,\tau, |x_0|)$ such that for all $r > 0$,
\begin{equation}
    \mathcal{H}^n(L_t \cap B^M_r(x_0)) \leq C_1 r^n.
\end{equation}
\end{corollary}
\begin{proof}
    This follows precisely as in \cite[Lem.\ B.1]{Neves2007}, with modifications as in the proof of Corollary \ref{cor-boundedmonotonicityintegral} to use the monotonicity integral on $\mathbb{R}^N$.
\end{proof}

Conversely, we have the following \textit{lower} bounds on area ratios near any point reached by the flow, which follows precisely as in \cite[Prop.\ 4.23]{ecker_regularity_2004} . This is a \textit{local} estimate, obtained by using a compactly supported localisation function in Proposition \ref{prop-monotonicity}.

\begin{corollary}[The clearing out lemma]\label{cor-lowerareabounds}
Suppose that $(L_t) \subset B_{\rho_0} \times (t_0 - \rho_0^2, t_0)$ is a smooth, properly embedded mean curvature flow for $\rho_0 
>0$. If $(L_t)$ reaches $x_0$ at time $t_0$, then for any $\beta \in (0, \frac{1}{2n})$ there exists $\theta = \theta(n, \beta, \sup_{M}|A^{\bb{R}^N}_M|) \in (0,1)$, $r_0=r_0(n,\beta,\sup_{M}|A^{\bb{R}^N}_M|)$ such that for all  $r \in (0, \min\{\rho_0,r_0\})$, 
\begin{equation}
    \mathcal{H}^n(L_{t_0 - \beta r^2} \cap B_r(x_0)) \, \geq \, \theta r^n,
\end{equation}
where $B_r(x_0)$ is the ball of radius $r$ around $x_0$ in $\mathbb{R}^N$.
\end{corollary}

\section{Blowups in Mean Curvature Flow}\label{app-blowups}

\subsection*{Notions of Convergence}

When taking limits of rescalings of our flows, both the ambient manifold and the flow will converge to a limit. We will use the notion of \textit{Cheeger--Gromov} convergence to describe the limit of the rescaled ambient manifold:

\begin{definition}[Cheeger--Gromov convergence]\label{def-cheegergromov}
A sequence $(M_i,g_i;x_i)$ of pointed Riemannian manifolds \textit{converges to $(M,g;x)$ in the pointed $C^{\infty}$ Cheeger-Gromov sense} if there exists an exhaustion $\Omega_i \subset M$ and smooth embeddings (\textit{convergence maps}) $\sigma_i:\Omega_i \to M_i$ such that:
\begin{itemize}
    \item $\sigma_i(x) = x_i$ and for every $R>0$, $\sigma_i(\Omega_i) \supset B_{R}^{g_i}(x_i)$ for suff. large $i$, 
    \item $\sigma_i^*(g_i) \to g$ in $C^{\infty}_{loc}$.
\end{itemize}
\end{definition}
For example, given any pointed Riemannian manifold $(M,\,g,\,x)$ and a sequence $\lambda_i \to \infty$, the rescaled manifolds $(M,\,\lambda_i^2g;\,x)$ converge in the pointed $C^{\infty}$ Cheeger-Gromov sense to $(T_{x}M,\,g_x;\,0)$, choosing $\Omega_i := B_{\lambda_i \text{inj}_{g}(x)}(0)$ and $\sigma_i(v) := \exp_x(\lambda_i^{-1}v)$.

Our flows will be smooth and embedded, with bounded area and curvature. We will therefore be able to employ the following notion of smooth graphical convergence, which allows for the possiblity of multiple `sheets' coming together. For convenience, we make the definition for an embedded limit with finitely many disjoint components; this is sufficient generality for our purposes.

\begin{definition}[Smooth Sheeted Convergence]\label{def-sheetedconvergence}
    Let $\Omega \subset \mathbb{R}^N$ be an open set,  let $\Sigma = \{\Sigma_1, \ldots, \Sigma_p\}$ be a finite family of connected, disjoint, properly embedded, $n$-submanifolds in $\Omega$, and let $\mb m = \{m_1,\ldots, m_p\} \subset \mathbb{Z}_{>0}$ be a set of multiplicities.
    
    A sequence $L^i \subset \Omega$ of smooth, properly embedded $n$-submanifolds \emph{converges to $\Sigma$ with multiplicity $\mb m$ in the local smooth sheeted sense} if, for every $x \in \Sigma_j \subset  \Sigma$ there exists:
    \begin{itemize}
        \item an open neighbourhood $U \supset x$ in $\Omega$,
        \item smooth normal vector fields $\nu^{i,k} \in \Gamma(T^\perp (\Sigma_j\cap U))$ for each sufficiently large $i \in \mathbb{Z}_{>0}$, $k \in \{1, \ldots, m_j\}$,
    \end{itemize} such that the graphs of $\nu^{i,k}$ are pairwise distinct and disjoint, and:
    \begin{itemize}
        \item $L^i\cap U \, = \, \bigcup_{k =1}^m\mathrm{graph}(\nu^{i,k}) \cap U$,
        \item $\nu^{i,k} \to 0$ smoothly in $C^\infty_{loc}$ as $i \to \infty$,
        \item For compact $K \subset \Omega \setminus \bigcup_{j}\Sigma_j$, $L^i \cap K$ is empty for sufficiently large $i$.
    \end{itemize}
\end{definition}

Note that the above implies convergence in the integer rectifiable varifold sense. In practice, in this paper this definition will be applied to a sequence of embedded Lagrangians intersected with a compact set in which we have uniform curvature and derivative of curvature bounds, indicating subsequential convergence as above via an Arzela--Ascoli argument.

\subsection*{Type I Blowups of Mean Curvature Flow}

\begin{definition}[Type I Rescalings and Type I Blowups]\label{def-typeiblowup}

Consider a smooth mean curvature flow $L_t \subset (M,g)$ defined for $t \in [0,T)$, a point $z \in M$ and a sufficiently small fixed neighbourhood $U \subset M$ of $z$. Given $\lambda > 0$, define the diffeomorphism $\sigma_\lambda:=\exp_z \circ \lambda^{-1}:\sigma_{\lambda}^{-1}(U) \subset T_z M \to M$ and the \textit{parabolic rescaling at $(z,T)$}, $\widetilde L^{\lambda}_t \subset \sigma_{\lambda}^{-1}(U)$, by 
\begin{equation}
    \widetilde L^\lambda_t := \sigma_{\lambda}^{-1}(L_{T + \lambda^{-2} t} \cap U) \quad \text{ for } t \in [-\lambda^2T, 0).\label{eq-appendixrescalings}
\end{equation}

A \textit{Type I Blowup} or \textit{tangent flow at $(z,T)$} corresponding to a rescaling sequence $\lambda_i \to \infty$ is a limit of the flows $\widetilde L^{\lambda_i}_t$ as $i \to \infty$, understood in the Brakke sense.
We note that, defining the rescaled metric $\widetilde g_i := \sigma_{\lambda_i}^*(\lambda_i^2 g)$, the flow $\widetilde L^{\lambda_i}_t$ is a local mean curvature flow in $(T_z M, \widetilde g_i)$. Since $\widetilde g_i$ converges locally smoothly to the Euclidean metric $g_z$ as $i \to \infty$, we see that the Type I blowup is a mean curvature flow in $(T_zM, g_z)$.

\end{definition}

In our work, we will use different convergence maps than the $\sigma_{\lambda_i}$ as defined in the above definition. For that reason, we require the following Lemma:

\begin{lemma}\label{lem-changingconvergencemappings}
    Let $\sigma: (T_z M, 0) \supset \widetilde U \to (M,z)$, $\sigma': (T_z M, 0) \supset \widetilde U' \to (M,z)$ be local, smooth diffeomorphisms satisfying $d\sigma_0 = d\sigma'_0 = \mathrm{Id}.$ For $i \to \infty$, define $\sigma_i := \sigma \circ \lambda_i^{-1}$, $\sigma'_i := \sigma'\circ \lambda_i^{-1}$.

    Then $\sigma_i^{-1} \circ \sigma_i' \to \mathrm{Id}$ locally smoothly on $T_z M$.
\end{lemma}

Applying this Lemma with $\sigma = \exp_z$ and $\sigma'$ any diffeomorphism with $d\sigma' = \mathrm{Id}$, we conclude as a corollary that replacing $\sigma$ in \eqref{eq-appendixrescalings} with $\sigma'$ will give the same limiting Type I blowup.

\end{appendices}

\bibliographystyle{abbrv}

\bibliography{main}

\end{document}